\documentclass[11pt,a4paper]{article}
\usepackage[T1]{fontenc}
\usepackage{lmodern}
\usepackage[margin=26mm,headheight=14pt]{geometry}
\usepackage{amsmath,amssymb,amsthm,mathtools,microtype,fancyhdr,xcolor}
\definecolor{ink}{HTML}{153D54}
\usepackage[colorlinks=true,linkcolor=ink,citecolor=ink,urlcolor=ink,
pdfauthor={Daniel Hug},pdfkeywords={mixed volumes, intrinsic volumes, Cartesian products, reverse Alexandrov--Fenchel inequality, stability, fractional partitions, zonotopes},
pdftitle={The reverse Alexandrov--Fenchel inequality and sharp stability estimates}]{hyperref}
\newtheorem{theorem}{Theorem}
\newtheorem{lemma}[theorem]{Lemma}
\newtheorem{proposition}[theorem]{Proposition}
\newtheorem{corollary}[theorem]{Corollary}
\newcommand{\R}{\mathbb R}
\newcommand{\E}{\mathbb E}
\newcommand{\tr}{\operatorname{tr}}
\newcommand{\lin}{\operatorname{lin}}
\newcommand{\Gr}{\operatorname{Gr}}
\newcommand{\dd}{\,\mathrm d}
\newcommand{\coef}{\operatorname{coeff}}
\newcommand{\conv}{\operatorname{conv}}
\newcommand{\dist}{\operatorname{dist}}
\newcommand{\dir}{\operatorname{dir}}
\allowdisplaybreaks[1]
\author{Daniel Hug\thanks{Institute of Stochastics, Karlsruhe Institute of
Technology (KIT), 76128 Karlsruhe, Germany.\protect\newline
\emph{Use of artificial intelligence.} OpenAI's ChatGPT assisted
in developing and checking mathematical arguments, constructing
examples, comparing the results with the literature, and drafting
and revising the text.}}
\title{The reverse Alexandrov--Fenchel inequality\\and sharp stability estimates}
\begin{document}
\maketitle
\begin{abstract}
For nonempty compact convex sets $K_1,\ldots,K_m$ in $\mathbb R^n$,
put $S=K_1+\cdots+K_m$ and $P=K_1\times\cdots\times K_m$.
We prove that $V_r(S)\le V_r(P)$ for $1\le r\le n$, where $V_r$
is the $r$th intrinsic volume. If each $K_i$ is itself a Minkowski
sum of independently dilated sets, the inequality holds for the
coefficients of each monomial in the dilation factors.

In particular, for positive integers $a_i$ with sum $n$, the
coefficient of $\prod_i t_i^{a_i}$ in the volume of $\sum_i t_iK_i$
is at most $\prod_i V_{a_i}(K_i)$. This proves the reverse
Alexandrov--Fenchel inequality suggested by Betke and Weil and
formulated by Böröczky and Hug. If the upper bound is positive,
equality holds precisely when the sets lie in translates of mutually
orthogonal $a_i$-dimensional subspaces. If the coefficient attains
a fraction $1-\varepsilon$ of its positive upper bound, each $K_i$
lies within distance $25a_i\sqrt{\varepsilon}\,r_i$ of an affine
$a_i$-plane, where $r_i$ is the largest radius of an $a_i$-dimensional
ball in $K_i$. The parallelepiped formed from orthonormal bases
of the directions of these planes has volume at least
$1-768\varepsilon$. The orders in $\varepsilon$ and in the
multiplicities are optimal up to absolute factors.

Suppose only that the volume of $S$ is at least $(1-\delta)V_n(P)$,
where $V_n(P)>0$ and $0\le\delta\le1$. We approximate the summands
by compact convex sets in translates of mutually orthogonal subspaces
whose dimensions we may choose. The sum of the Hausdorff distances
is at most $64\sqrt{\delta}\,V_1(P)$, independently of $n$ and $m$.
If $V_1(K_1)\ge\cdots\ge V_1(K_m)$, then
$\sum_{i>n}V_1(K_i)\le C\delta^{2/3}V_1(P)$ with an absolute
constant $C$. Both exponents are optimal.
\end{abstract}

\section{The geometric problem and the results}

\subsection*{What is gained by adding two sets?}
For a nonempty compact convex set $K$ in the plane, let $|K|_2$
denote its area. For two such sets $K,L$ the area of their
Minkowski sum $K+L=\{x+y:x\in K,\ y\in L\}$ is
\[
 |K+L|_2=|K|_2+2V(K,L)+|L|_2 .
\]
Thus twice the mixed area $V(K,L)$ measures the excess over the sum
of the two areas. The individual areas alone give no upper bound
for this excess. The unit square and an axis-parallel rectangle of
side lengths $t$ and $1/t$ both have area one, while the excess is
$t+1/t$. In terms of the perimeters $p(K),p(L)$, Betke and Weil
\cite{BW} proved the sharp inequality
\[
                2V(K,L)\le \tfrac14 p(K)p(L).
\]
Here the perimeter of a segment is twice its length. Among sets of
positive perimeter, perpendicular segments give equality and are the
only maximizers.

\subsection*{Minkowski sums and Cartesian products}

Why does the product of the perimeters occur here? Place $K$ and $L$
in the two orthogonal coordinate planes of $\R^2\times\R^2$.
Their sum in this position is
\[
           (K\times\{0\})+(\{0\}\times L)=K\times L.
\]
The upper bound $|K|_2+p(K)p(L)/4+|L|_2$ for the area of
$K+L$ is precisely the second intrinsic volume of this product.

Recall that for a nonempty compact convex set
$C\subset\R^d$ the intrinsic volumes $V_j(C)$ are defined by
Steiner's formula
\[
 |C+sB^d|_d=\sum_{j=0}^d\kappa_{d-j}V_j(C)s^{d-j}
 \qquad(s\ge0).
\]
Here $|\cdot|_d$ denotes $d$-dimensional volume, $B^d$ is the closed
Euclidean unit ball in $\R^d$, $\kappa_j=|B^j|_j$ for $j\ge1$ and
$\kappa_0=1$. Intrinsic volumes are unchanged by isometric embeddings.
We have $V_0(C)=1$, $V_j(C)=0$ for $j>\dim C$ and $V_j(C)=|C|_j$
for $j=\dim C$ \cite[Chs.~4 and~5]{Sch}.

Let $K_1,\ldots,K_m$ be nonempty compact convex sets in $\R^n$,
$n\ge2$, $m\ge2$. The product formula for intrinsic volumes gives
\[
 V_r(K_1\times\cdots\times K_m)=
 \sum_{\substack{\alpha_1,\ldots,\alpha_m\ge0\\
                  \alpha_1+\cdots+\alpha_m=r}}
          \prod_{i=1}^m V_{\alpha_i}(K_i)
 \qquad(1\le r\le n).
\]
The indices are integers. The formula follows for polytopes from
the face decomposition in Section~\ref{sec:deform} and in general
by approximation. In the plane Steiner's formula gives
$V_1(K)=p(K)/2$. Thus
\[
 V_2(K\times L)=|K|_2+\tfrac14 p(K)p(L)+|L|_2 .
\]
Consequently, the inequality of Betke and Weil is equivalent to
$V_2(K+L)\le V_2(K\times L)$.

We prove that for $1\le r\le n$,
\[
              V_r(K_1+\cdots+K_m)\le V_r(K_1\times\cdots\times K_m).
\]
On the left we add the sets in the same $\R^n$. If instead we
place each $K_i$ in the $i$th coordinate subspace of $(\R^n)^m$,
their Minkowski sum is the Cartesian product on the right.
The addition map $(x_1,\ldots,x_m)\mapsto x_1+\cdots+x_m$
has norm $\sqrt m$, so its norm alone would give a substantially
weaker estimate.

The first intrinsic volume is unchanged. Indeed, writing $\iota_i$
for the isometric embedding into the $i$th coordinate space,
we have $P=K_1\times\cdots\times K_m=\sum_i\iota_i K_i$. Minkowski
additivity and invariance under isometric embeddings give
\[
 V_1(P)=\sum_i V_1(\iota_i K_i)=\sum_i V_1(K_i)
       =V_1(K_1+\cdots+K_m).
\]
This common length will be the scale in our stability estimate for
the volume of the sum.

Replacing each $K_i$ by $t_i K_i$ turns both sides of the comparison
for $V_r$ into polynomials
in the nonnegative dilation factors $t_i$. Theorem~\ref{th:main}
compares the coefficients of each monomial separately.
Theorem~\ref{th:groups} goes further. If each $K_i$ is itself
a Minkowski sum, we may dilate its summands independently and
still compare every coefficient.

\subsection*{The coefficients of the two polynomials}

On the product side, $V_k(tK)=t^k V_k(K)$ for $k\ge1$ gives
the coefficient of $t_1^{\alpha_1}\cdots t_m^{\alpha_m}$ directly
as $\prod_i V_{\alpha_i}(K_i)$ whenever $\sum_i\alpha_i=r$.
On the side of the Minkowski sum we use mixed volumes.

For nonnegative $t_1,\ldots,t_m$, the Minkowski linear combination
$\sum_i t_iK_i$ consists of the points $\sum_i t_i x_i$ with
$x_i\in K_i$. Its $n$-dimensional volume is a homogeneous polynomial
of degree $n$ in the $t_i$, possibly identically zero. The
coefficients define the mixed volumes by the expansion
\[
 \left|\sum_{i=1}^m t_i K_i\right|_n
 =\sum_{\substack{\alpha_1,\ldots,\alpha_m\ge0\\
                    \alpha_1+\cdots+\alpha_m=n}}
 \frac{n!}{\alpha_1!\cdots\alpha_m!}
 V(K_1[\alpha_1],\ldots,K_m[\alpha_m])
 t_1^{\alpha_1}\cdots t_m^{\alpha_m}.
\]
The indices in the sum are integers. The notation $K[a]$ indicates
$a$ occurrences of $K$, with $K[0]$ omitted. In particular,
$V(K[n])=|K|_n$. The mixed volume is symmetric, Minkowski linear
in each argument, invariant under separate translations, continuous
in the Hausdorff metric and monotone under inclusion in each argument.
See Schneider \cite[Ch.~5]{Sch} and Hug and Weil
\cite[Theorem~3.9 and (3.13)]{HW}.

We write $\langle\cdot,\cdot\rangle$ and $\|\cdot\|$ for the
Euclidean scalar product and norm, $I$ for the identity and $T^*$
for the adjoint of a linear map $T$. Put $B=B^n$ and $S^{n-1}=\partial B$.
Comparing the coefficients of $s^{n-k}$ in the two expansions
of $|K+sB|_n$ gives
$\kappa_{n-k}V_k(K)=\binom nk V(K[k],B[n-k])$.
We therefore define the mixed intrinsic volumes by
\[
 V_k(C_1,\ldots,C_k)=
 \frac{\binom nk}{\kappa_{n-k}}V(C_1,\ldots,C_k,B[n-k])
 \qquad(1\le k\le n).
\]
Thus $V_k(K[k])=V_k(K)$. By multilinearity the coefficient of
$t_1\cdots t_k$ in $V_k(\sum_{j=1}^k t_j C_j)$ is
$k!V_k(C_1,\ldots,C_k)$, since each permutation contributes the
same mixed intrinsic volume.

For an empty list we set $V_0(\varnothing)=1$. Write
$\dir K=\lin\{x-y:x,y\in K\}$ for the direction space of the
affine hull of $K$, with $\lin$ denoting linear span.

\subsection*{One dilation factor for each set}
Betke and Weil \cite{BW} suggested a higher-dimensional
extension of their planar inequality. Böröczky and Hug formulated
the conjecture for arbitrary multiplicities in \cite{BH}. The normalization
is forced by a simple configuration. If $K_i$ lies in a linear
space of dimension $\alpha_i$ and these spaces are mutually
orthogonal, then $\sum_i t_i K_i$ is isometric to the Cartesian
product of the $t_i K_i$. For $r=\sum_i\alpha_i\le n$, its
$r$-dimensional volume is $\prod_i t_i^{\alpha_i}V_{\alpha_i}(K_i)$.

\begin{theorem}\label{th:main}
Let $m\ge2$ and let $\alpha_1,\ldots,\alpha_m$ be positive integers
with sum $r\le n$. For nonempty compact convex sets $K_i\subset\R^n$,
\begin{equation}\label{eq:main}
 \frac{r!}{\prod_i\alpha_i!}\,
 V_r(K_1[\alpha_1],\ldots,K_m[\alpha_m])
 \le \prod_{i=1}^m V_{\alpha_i}(K_i).
\end{equation}
The left side is the coefficient of $\prod_i t_i^{\alpha_i}$ in
$V_r(\sum_i t_iK_i)$. If $\dim K_i\ge\alpha_i$ for all $i$,
equality holds if and only if the spaces $\dir K_i$ are pairwise
orthogonal. If $\dim K_i<\alpha_i$ for some $i$, both sides vanish.
\end{theorem}

For $r=n$ this is the conjectured inequality. In the case of
positive factors equality then requires $\dim K_i=\alpha_i$ for all
$i$. For $r<n$ an orthogonal family can have larger dimensions.
The assertion about zero factors follows from the positivity
criterion for mixed volumes \cite[Theorem~5.1.8]{Sch}.

The proof of \eqref{eq:main} and of its extension in
Theorem~\ref{th:groups} occupies Sections~\ref{sec:angles}
and~\ref{sec:deform}. Section~\ref{sec:equality} settles the
equality cases of both theorems.

If some $\alpha_i$ are zero, we omit the corresponding sets.
With just one positive exponent the two coefficients coincide.
Thus Theorem~\ref{th:main} compares all coefficients of degree
$r$. Setting every $t_i=1$ gives the comparison of the sum and
the product.

For $r=1$ the first intrinsic volumes agree, and for
$r>\sum_i\dim K_i$ both intrinsic volumes vanish. In the remaining
range equality in the comparison of sum and product holds
precisely when the direction spaces are pairwise orthogonal.
Indeed, equality of the sums of the coefficients implies equality
term by term. For any two sets of positive dimension choose
multiplicities of total degree $r$ that are positive for both sets
and satisfy $\alpha_i\le\dim K_i$ for all $i$. This is possible
by assigning one place to each of the chosen sets and distributing
the remaining $r-2$ places among the unused dimensions.
Theorem~\ref{th:main} then gives orthogonality of their direction
spaces. Conversely, if the direction spaces are pairwise orthogonal,
translate each set into its direction space. Addition now maps the
product isometrically onto the sum. In the case $r=n$,
Theorem~\ref{th:cartesian-volume} quantifies this conclusion
using only the difference between the two volumes relative to
$V_n(P)$.

For example, let $K,L\subset\R^n$ be nonempty compact convex
sets. Consider the translations $x$ for which $K$ meets $x+L$.
They form the set $K+(-L)$, since the intersection is
nonempty precisely when $x=y-z$ for some $y\in K$ and $z\in L$.
Taking $r=n$ and using $V_j(-L)=V_j(L)$ gives
\[
 |\{x:K\cap(x+L)\ne\varnothing\}|_n
       \le \sum_{j=0}^n V_j(K)V_{n-j}(L).
\]

\subsection*{Independent dilations within each group}

Let $p_1,\ldots,p_m$ be positive integers. For each $i$ form
a Minkowski sum
\[
 C_i=\sum_{j=1}^{p_i} t_{ij}K_{ij},
\]
where the $K_{ij}$ are nonempty compact convex sets in $\R^n$
and the $t_{ij}$ are independent nonnegative variables. Our general
assertion is that
\begin{equation}\label{eq:cart}
 V_r(C_1+\cdots+C_m)\le V_r(C_1\times\cdots\times C_m)
 \qquad(1\le r\le n)
\end{equation}
holds \emph{coefficient by coefficient} in the $t_{ij}$.
The comparison of the values of the two polynomials follows
already from Theorem~\ref{th:main} applied to the $C_i$. This
alone would not justify comparing coefficients. For instance,
$2st\le s^2+t^2$ for all $s,t\ge0$, although the coefficient of
$st$ is larger on the left.

The coefficientwise assertion in \eqref{eq:cart} is equivalent
to the inequality in Theorem~\ref{th:groups} below.
First take $p_i=\alpha_i$ with $\sum_i\alpha_i=r$ and consider
the product of all $r$ variables. Write
$\mathcal K_i=(K_{i1},\ldots,K_{i\alpha_i})$. Lists within a mixed
volume are concatenated, and entries may coincide. On the left of
\eqref{eq:cart} the coefficient of $\prod_{i,j}t_{ij}$ is
\[
                  r!\,V_r(\mathcal K_1,\ldots,\mathcal K_m).
\]
On the right the product formula gives a sum of terms
$\prod_i V_{k_i}(C_i)$ with $\sum_i k_i=r$. Each term is homogeneous
of degree $k_i$ in the variables of group $i$. Hence only the term
with $k_i=\alpha_i$ for all $i$ can contribute. The groups have
disjoint sets of variables. The required coefficient is therefore
\[
                 \prod_i\bigl(\alpha_i!\,V_{\alpha_i}(\mathcal K_i)\bigr).
\]
Dividing the comparison of these coefficients by $\prod_i\alpha_i!$
gives exactly the inequality in the following theorem.

\begin{theorem}\label{th:groups}
With $m,\alpha_i,r$ as in Theorem~\ref{th:main},
\begin{equation}\label{eq:groups}
 \frac{r!}{\prod_i\alpha_i!}\,
 V_r(\mathcal K_1,\ldots,\mathcal K_m)
 \le \prod_{i=1}^m V_{\alpha_i}(\mathcal K_i).
\end{equation}
If all factors on the right are positive, equality holds precisely
when the spaces $\sum_{j=1}^{\alpha_i}\dir K_{ij}$, $1\le i\le m$,
are pairwise orthogonal.
\end{theorem}

If a factor on the right vanishes, both sides vanish. Indeed, the
mixed volume positivity criterion requires an independent segment
from each entry, and any such selection restricts to each group.

\smallskip\noindent
\emph{Arbitrary monomials.}
Conversely, Theorem~\ref{th:groups} gives every coefficient
comparison in \eqref{eq:cart}. Consider a monomial
$\prod_{i,j}t_{ij}^{b_{ij}}$ of total degree $r$, put
$\alpha_i=\sum_j b_{ij}$ and form the list $\mathcal L_i$
by taking $b_{ij}$ copies of $K_{ij}$ for each $j$. Groups with
$\alpha_i=0$ contribute the factor $V_0(C_i)=1$ on the right and
are omitted from the list on the left. By multilinearity and
symmetry the coefficients
on the left and right, respectively, are
\[
 \frac{r!}{\prod_{i,j}b_{ij}!}\,V_r(\mathcal L_1,\ldots,\mathcal L_m)
 \quad\text{and}\quad
 \frac{\prod_i\alpha_i!}{\prod_{i,j}b_{ij}!}\,
                   \prod_i V_{\alpha_i}(\mathcal L_i).
\]
Indeed, on the left there are $r!/\prod_{i,j}b_{ij}!$ ways to
assign the indicated arguments to the $r$ places. On the right
the choices are made separately in the $\alpha_i$ places of each
group. Multiplying both coefficients by
$(\prod_{i,j}b_{ij}!)/(\prod_i\alpha_i!)$ reduces the comparison
to \eqref{eq:groups} for the nonempty lists $\mathcal L_i$. If
only one list is nonempty the coefficients agree. When the
coefficient on the right is positive, equality holds precisely
when the spaces
$\sum_{j:\,b_{ij}>0}\dir K_{ij}$ of the nonempty groups are
pairwise orthogonal. If it is zero, both coefficients vanish.

\smallskip\noindent
\emph{Recovery of Theorem~\ref{th:main}.}
Take $C_i=t_iK_i$ and compare the coefficients of
$\prod_i t_i^{\alpha_i}$ in \eqref{eq:cart}. This amounts to
setting $K_{ij}=K_i$ for $1\le j\le\alpha_i$ in
Theorem~\ref{th:groups}. The left side of \eqref{eq:groups}
then contains $\alpha_i$ copies of each $K_i$, and on the right
$V_{\alpha_i}(K_i[\alpha_i])=V_{\alpha_i}(K_i)$. This gives
\eqref{eq:main}. Since $\sum_{j=1}^{\alpha_i}\dir K_{ij}=\dir K_i$,
we recover the equality criterion as well.

\subsection*{Relation to the Alexandrov--Fenchel inequality}

The term \emph{reverse} refers to the two bounds
\[
 \prod_{i=1}^m V_r(K_i)^{\alpha_i/r}
 \le V_r(K_1[\alpha_1],\ldots,K_m[\alpha_m])
 \le \frac{\prod_i\alpha_i!}{r!}\prod_i V_{\alpha_i}(K_i).
\]
The lower bound is the generalized Alexandrov--Fenchel inequality
with $n-r$ unit balls held fixed \cite[Section~7.3]{Sch}.
Indeed, apply it to the $r$ arguments obtained by repeating each
$K_i$ exactly $\alpha_i$ times. The normalization factor
$\binom nr/\kappa_{n-r}$ is the same on both sides.
Theorem~\ref{th:main} bounds the same quantity from above using
intrinsic volumes of lower orders. For instance, in $\R^4$,
\[
 \sqrt{|K|_4|L|_4}\le V(K[2],L[2])\le\tfrac16 V_2(K)V_2(L).
\]
For two planar sets of positive area in orthogonal planes the
lower bound vanishes and the upper bound is attained.

Section~\ref{sec:products} compares Theorem~\ref{th:groups}
with reverse Khovanskii--Teissier inequalities. There we also
prove that for every full-dimensional ellipsoid $D\subset\R^n$
and compact convex sets $K,L$,
\[
             |D|_n\,|D+K+L|_n\le |D+K|_n\,|D+L|_n .
\]
After replacing $K,L$ by $sK,tL$, the inequality holds coefficient
by coefficient, as envisaged by Fradelizi, Madiman and Zvavitch
\cite{FMZ}.

\subsection*{Stability for a prescribed coefficient}
Suppose from now until the end of the introduction that $r=n$,
except where otherwise specified. Equality in Theorem~\ref{th:main}
then determines both the dimensions of the affine hulls and their
relative positions. Near equality raises two questions. How closely
can the sets be approximated by affine planes of the prescribed
dimensions? How close to orthogonal can the directions of these
same planes be taken? Since the relative deficit of a single
coefficient is unchanged by dilating each set independently, we
measure the first distance on the scale of the individual set.

For a linear subspace $L$ let
$P_L$ denote orthogonal projection. Let $\Gr(n,k)$ be the set
of $k$-dimensional linear subspaces of $\R^n$. For
$L_i\in\Gr(n,\alpha_i)$ define the bracket $[L_1,\ldots,L_m]$
as the absolute determinant of the matrix formed by adjoining
orthonormal bases of the $L_i$. Its value is independent of these
bases. By Hadamard's inequality it is at most one, with equality
precisely for mutually orthogonal spaces. Write $r_k(K)$ for
the largest radius of a $k$-dimensional Euclidean ball contained in $K$.

\begin{theorem}\label{th:stability}
Suppose $\sum_i\alpha_i=n$ and $\dim K_i\ge\alpha_i$. Define
the relative deficit in \eqref{eq:main} by
\[
 \delta=1-
 \frac{\binom{n}{\alpha_1,\ldots,\alpha_m}
 V(K_1[\alpha_1],\ldots,K_m[\alpha_m])}
 {\prod_i V_{\alpha_i}(K_i)} .
\]
There are $L_i\in\Gr(n,\alpha_i)$ such that
\begin{align}
 K_i-x_i&\subseteq L_i+25\alpha_i\sqrt{\delta}\,r_{\alpha_i}(K_i) B
             \qquad(x_i\in K_i),\label{eq:tube}\\
 1-[L_1,\ldots,L_m]&\le 768\delta .\label{eq:br}
\end{align}
Both powers of $\delta$ and the orders of the factors $\alpha_i$
and $1$, respectively, are optimal up to absolute constants, even
for finite sums of segments.
\end{theorem}

We do not claim that the numerical constants are best possible.
The estimate holds for every choice of base points in the sets,
with the same direction spaces. The distinction between an
inscribed radius and a diameter matters. An arbitrarily small
rotation of a plane can move the endpoint of a long thin rectangle
by many times its smaller side length. In fact, requiring the
planes in \eqref{eq:tube} to be exactly orthogonal is impossible
with any fixed coefficient, already for two rectangles in $\R^4$.
Section~\ref{sec:sharp} gives the example. The assumption $r=n$
also has a geometric purpose. For $r<n$ equality can hold when
some $K_i$ has dimension greater than $\alpha_i$.

For different entries in a group we measure the size of one member
relative to the others. If $\mathcal C=(C_1,\ldots,C_k)$ and
$V_k(\mathcal C)>0$, let $\mathcal C^{(j)}$ be the list with
$C_j$ omitted and put
\[
 s_j(\mathcal C)=\frac{k V_k(\mathcal C)}{V_{k-1}(\mathcal C^{(j)})}.
\]
The denominator is positive by the mixed volume positivity criterion.
This quantity has the dimension of length. It scales linearly with
$C_j$ and is unchanged by dilating any other entry. Applying
Theorem~\ref{th:groups} within the group for $k\ge2$ gives
$s_j(\mathcal C)\le V_1(C_j)$. For $k=1$ this is an identity.

\begin{theorem}\label{th:mixedstab}
Let $\sum_i\alpha_i=n$, assume $V_{\alpha_i}(\mathcal K_i)>0$
for all $i$, and put
\[
 \Delta=1-\frac{n!\, V(\mathcal K_1,\ldots,\mathcal K_m)}
                    {\prod_i\big(\alpha_i! V_{\alpha_i}(\mathcal K_i)\big)}.
\]
If $\Delta\le 1/100$, there exist $L_i\in\Gr(n,\alpha_i)$ such that
\[
 \|P_{L_i^\perp}(x-y)\|\le12\sqrt\Delta\,s_j(\mathcal K_i)
 \quad(x,y\in K_{ij}),\qquad 1-[L_1,\ldots,L_m]\le768\Delta .
\]

For every $\Delta$ there are mutually orthogonal
$H_i\in\Gr(n,\alpha_i)$ such that for $1\le i\le m$,
$1\le j\le\alpha_i$ and $x,y\in K_{ij}$,
\begin{equation}\label{eq:orthodist}
 \|P_{H_i^\perp}(x-y)\|\le\sqrt\Delta\,
        \min\{21V_1(K_{ij}),38\operatorname{diam}K_{ij}\}.
\end{equation}
For these same spaces the relative losses of mixed intrinsic volume
under projection satisfy
\begin{equation}\label{eq:projectall}
 0\le \eta_i:=1-
 \frac{V_{\alpha_i}(P_{H_i}\mathcal K_i)}
      {V_{\alpha_i}(\mathcal K_i)}
 \le100\Delta\qquad (1\le i\le m).
\end{equation}
Here $P_{H_i}\mathcal K_i$ denotes the list of the projections and
$\operatorname{diam}K=\max_{x,y\in K}\|x-y\|$.
In particular $\sum_i\eta_i\le100m\Delta$. If $\Delta\le1/768$,
we also have $\sum_i\eta_i\le(704+16m)\Delta$.
\end{theorem}

The estimate for each $\eta_i$ is independent of the number of
groups and of the ambient dimension. The distance bound involving
$s_j$ can be useful even for segments. For a group of two unit
segments making an angle $\theta\in(0,\pi)$, both $s_j$ equal
$\sin\theta$. Thus the estimate on the distance to $L_i$ takes
account of the angle between the two segments.

\subsection*{Stability for the volume of the sum}

Suppose that we are given the volume of $S=K_1+\cdots+K_m$ and
the intrinsic volumes of the summands. We can then compare
$|S|_n$ with $V_n(P)$ for $P=K_1\times\cdots\times K_m$, but in
general we cannot determine the individual mixed volumes.
What does near equality in this single comparison imply?

Let $V_n(P)>0$ and put $\delta_n=1-|S|_n/V_n(P)$. We allow any
number of summands. Theorem~\ref{th:cartesian-volume} gives
mutually orthogonal subspaces $H_i$ of $\R^n$ such that
\[
  \sum_i\operatorname{diam}(P_{H_i^\perp}K_i)
                    \le64\sqrt{\delta_n}\,V_1(P).
\]
Here the dimensions of the $H_i$ are part of the conclusion.
Some may be zero. Indeed, take the three segments
$[0,e_1],[0,e_2],[0,t e_1]$ in the plane, with $e_1,e_2$ orthonormal.
Then $|S|_2=1+t$ and $V_2(P)=1+2t$. As $t\downarrow0$, the deficit
tends to zero, although at least one of the three segments must be
replaced by a point in any approximation by sets with mutually
orthogonal direction spaces. Its Hausdorff distance from that
point is at least half its length. This explains the choice of the common scale
$V_1(P)=\sum_i V_1(K_i)$.

For example, the estimate applies to the set of translations for
which $K$ meets $x+L$, considered after Theorem~\ref{th:main}.
Indeed, take $K,-L$ and observe that reflection preserves all
intrinsic volumes and the diameter of every projection.

The proof selects a monomial of degree $n$ whose coefficient has
relative deficit at most $10\delta_n$. The sets with positive
multiplicities admit the individual estimates
of Theorem~\ref{th:mixedstab}. The essential point is to control the
total first intrinsic volume of the omitted sets. We compare
coefficients that differ by replacing a single argument and average
with the weights in the product formula. This also yields a sharper
conclusion about the sizes of the summands alone. After ordering
them by decreasing $V_1$, the sum of their first intrinsic volumes
beyond the first $n$ is at most $C\delta_n^{2/3}V_1(P)$ for an
absolute constant $C$. If every summand has empty interior, the
power improves to one
(Corollary~\ref{cor:carttail}). Both powers are best possible.

For $2\le r<n$ put $\delta_r=1-V_r(S)/V_r(P)$, assuming $V_r(P)>0$.
For comparison, the corresponding bound for
$\sum_i\operatorname{diam}(P_{H_i^\perp}K_i)$ is
$C_n\delta_r^{1/(n-r+3)}V_1(P)$ for suitable mutually orthogonal
subspaces. The exponent is optimal and $C_n$ depends only on $n$.
We reserve the proof for a separate treatment. The example at the end of
Section~\ref{sec:geom} shows why a square-root estimate fails
already for $r=2$ in $\R^3$.

\subsection*{Previous results and the method of proof}
A zonotope is a finite Minkowski sum of segments. A zonoid is a
Hausdorff limit of zonotopes. Böröczky and Hug proved the case of
multiplicities $1,n-1$ in \cite{BH20}. In
\cite{BH} they allowed one arbitrary body
and otherwise zonoids, and also two arbitrary bodies if one occurs
once and the remaining bodies are zonoids. In their stability results for
zonoids and for one arbitrary body with zonoids, the hypothesis
with factor $1+\varepsilon$ amounts to
$\delta\le\varepsilon/(1+\varepsilon)$.

There is an earlier comparison of sums and products in Mourtada's
work on the Wills functional \cite{Mou}. For a compact convex set
$K$ this functional is $\mathcal W(K)=\sum_{j\ge0}V_j(K)$.
Mourtada's inequality $\mathcal W(K+L)\le\mathcal W(K)\mathcal W(L)$,
iterated after a common dilation by $s>0$, gives
$\mathcal W(sS)\le\mathcal W(sP)$ by the product formula.
The constant terms agree, as do the linear terms since
$V_1(S)=V_1(P)$. Dividing the difference by $s^2$ and
letting $s\downarrow0$ gives $V_2(S)\le V_2(P)$ in every dimension.
Comparison at all positive scales alone does not determine the
signs of the intermediate coefficients.

The upper bound in Theorem~\ref{th:groups} is attained when the
groups are placed in orthogonal copies of $\R^n$. We continuously change the scalar
products between the copies until corresponding vectors in all
copies coincide. For polytopes we can follow the volumes of the
faces in this deformation. The contributions from varying the
external angles cancel. The remaining terms have the required
sign. In passing to arbitrary compact convex sets we must still
exclude new cases of equality. For this purpose we express the
second derivative at the initial position in terms of mixed area
measures. For every $r\le n$, Section~\ref{sec:quant} gives a quantitative
remainder in Theorem~\ref{th:groups}.

The central step of the stability proof is an estimate for two
lists whose lengths add to $n$. For deficit $\Delta\le1/100$ we
find complementary orthogonal subspaces such that projecting each
list onto its subspace decreases its mixed intrinsic volume by at
most a fraction $16\Delta$, independently of the two lengths.
We apply this estimate to every division of the
groups into two classes. Averaging over these divisions controls
the bracket without a factor depending on the number of groups.
The conversion to distances uses a linear deformation of each list
and a sharp lower bound for the effect of adjoining a ball in a
subspace. These arguments occupy Sections~\ref{sec:complement}
and~\ref{sec:geom}.

For a full-dimensional zonotope $Z$ of multiplicity $n-1$
paired with a nondegenerate segment, we ask how close $Z$ lies
to an affine hyperplane. If $Z$ is generated by at most $n+\ell$
segments, the least factor multiplying $r_{n-1}(Z)\sqrt{\delta}$
in the bound for this distance has order
\[
                         n^{\,1-2^{-\ell-1}} .
\]
Section~\ref{sec:sharp} gives matching bounds with absolute constants.
In particular, one additional generator changes the exponent from
$1/2$ to $3/4$. Section~\ref{sec:products} compares the results
with product inequalities for mixed volumes and applies them to
Minkowski sums with an ellipsoid. The last two sections treat
overlapping groups and chords relative to a prescribed plane.

\subsection*{Comparison with Ma's results}

Theorem~1 of Ma Yicen \cite{Ma} coincides with
Theorem~\ref{th:groups}, including the characterization of equality.
For a group of $k$ sets Ma uses the coefficient of the product of
their $k$ dilation factors, which is $k!$ times our mixed intrinsic
volume. Both proofs deform a Cartesian product into a Minkowski sum
and use the cancellation of the terms arising from variations of the
external angles. Ma also derives the first variation from the Wills
functional and represents the mean of the face projections by a
Gaussian integral involving the nearest-point projection
\cite[Sections~2 and~4]{Ma}. We express the same operator by a
mixed area measure in Section~\ref{sec:equality}. The flux identity
in Lemma~\ref{le:flux} serves both for the first variation and for
the variance estimate in Lemma~\ref{le:variance}.

In total degree $n$, Ma's Theorems~2 and~3 give stability
estimates for projections and distances. We improve the dependence
on dimension and multiplicities and obtain distance estimates
also for different members of a group. Ma's Theorem~4 extends
the inequality to certain overlapping groups. We give its equality
conditions in Section~\ref{sec:fractional}.

\smallskip\noindent
\emph{Stability for repeated arguments.}
Let $r=n$. Ma \cite[Theorem~3 and Section~7.1]{Ma} obtains the
optimal powers $\sqrt\delta$ for distance and $\delta$ for the loss
in the bracket. We also determine the optimal orders of the
coefficients as the multiplicities and the dimension vary.
To compare the two formulations, observe that for $x_i\in K_i$
the Hausdorff distance satisfies
\[
 d_H(K_i-x_i,P_{L_i}(K_i-x_i))
       =\max_{x\in K_i}\|P_{L_i^\perp}(x-x_i)\|.
\]
Pairing each point with its projection gives the upper bound, and
distance to $L_i$ gives the reverse bound. Both estimates hold for
every $x_i\in K_i$ with the same subspaces.

Write $a=\alpha_i$ and $b=m(n+1)(m(n+1)+1)$.
\[
\begingroup
\renewcommand{\arraystretch}{1.25}
\begin{array}{@{}lcc@{}}
 &\text{Ma \cite[Theorem~3]{Ma}}&
   \text{Theorem~\ref{th:stability} here}\\ \hline
 \text{Range of the deficit}
     &0\le\delta\le1/(16b)&0\le\delta\le1\\
 \text{Upper bound for }d_H/r_a(K_i)
     &2(a+1)a^2\sqrt{48b\delta}&25a\sqrt\delta\\
 \text{Upper bound for }1-[L_1,\ldots,L_m]
     &192n^3b\delta&768\delta
\end{array}
\endgroup
\]
In particular, if the multiplicities remain bounded, $\delta\to0$
alone forces all the relative distances to tend to zero uniformly
and the bracket to tend to one, even if $m$ and $n$ tend to infinity.

Consider two sets of multiplicities $n-2$ and $2$. In Ma's theorem
the coefficient of $\sqrt\delta$ for the first set grows as $n^4$
and that of $\delta$ for the bracket as $n^5$. Take $\delta=n^{-4}$,
admissible in both theorems for all sufficiently large $n$. We get
$d_H/r_{n-2}(K_1)\le25/n$ and $1-[L_1,L_2]\le768/n^4$.
The corresponding upper bounds in the middle column grow as $n^2$
and $n$, respectively.

The linear dependence on $a$ is necessary. For these same
multiplicities, Proposition~\ref{pr:joint} shows that any fixed
coefficient in the bracket estimate forces a distance coefficient
of at least linear order in $n$ if both estimates are to hold for
the same planes, even for two parallelepipeds. For multiplicities
$n-1$ and $1$, Theorem~\ref{pr:recursive} shows that linear growth
can be necessary for distance alone, even for a zonotope and a
segment.

\smallskip\noindent
\emph{Stability for different arguments in a group.}
For the relative projection losses $\eta_i$ in \eqref{eq:projectall},
Ma \cite[Theorem~2]{Ma} obtains mutually orthogonal subspaces with
$\sum_i\eta_i\le8b\Delta$. Since all losses are nonnegative, this
also bounds each $\eta_i$ by $8b\Delta$. Theorem~\ref{th:mixedstab}
gives
\[
       \max_i\eta_i\le100\Delta,\qquad
       \sum_i\eta_i\le100m\Delta .
\]
Since $8b/m=8(n+1)(m(n+1)+1)\ge168$ for $n\ge m\ge2$,
the bound for the sum improves for every admissible $m,n$.
The bound for a single group has no dependence on either parameter.
Thus as $\Delta\to0$ the fraction retained by projection tends to
one uniformly over all groups, even if $m$ and $n$ vary.

The distinction can be seen in the choice of subspaces. For
polytopes Ma \cite[Section~5]{Ma} samples a face of the Minkowski
sum in each group and estimates the total change needed to make
their direction spaces mutually orthogonal. We compare each list with the list
formed by concatenating all the others. This lets us estimate the change
in each subspace separately in the orthogonalization.
Ma's proof also bounds the total loss directly in terms of the
mutual positions of the face directions. At the end of
Section~\ref{sec:geom} we give a variant of this argument which
halves the constant in that estimate.

The same orthogonal subspaces $H_i$ also give information about the
individual sets. By \eqref{eq:orthodist}, the component perpendicular
to $H_i$ of every chord of $K_{ij}$ has length at most
$38\sqrt\Delta\,\operatorname{diam}K_{ij}$. For repeated arguments Ma's Theorem~3 gives the corresponding
estimate for orthogonal subspaces with coefficient
$a\sqrt{48b}\ge\sqrt{2016}>38$. Although stated for the range
in the table, this last estimate is trivial outside that range.

For $\Delta\le1/100$ the first part of Theorem~\ref{th:mixedstab}
gives a second choice of subspaces $L_i$ with bracket at least
$1-768\Delta$. The corresponding chord bound
$12\sqrt\Delta\,s_j(\mathcal K_i)$ takes account of the other members
of the group. As the example following the theorem shows, the
ratio of $s_j(\mathcal K_i)$ to the diameter can be arbitrarily
small.

\smallskip\noindent
\emph{The volume of the sum.}
Summing Ma's coefficient inequalities gives $|S|_n\le V_n(P)$.
For $V_n(P)>0$ the argument following Theorem~\ref{th:main}
also gives the equality characterization. His stability estimates
concern a specified coefficient. Together with the averaging
argument of Section~\ref{sec:geom}, his Lemma~2 and Theorem~3
yield a square-root estimate for the volume comparison with a
constant depending on $n$. We give the deduction after
Corollary~\ref{cor:carttail}. The constant in
Theorem~\ref{th:cartesian-volume} is independent of both $n$ and $m$.
For this we use two estimates from the proof of
Theorem~\ref{th:mixedstab}. The auxiliary subspace for a set is
chosen from the set and its multiplicity alone. We can therefore
keep it fixed as other multiplicities change.

\smallskip\noindent
\emph{Overlapping groups and prescribed subspaces.}
In Ma's Theorem~4 a label may occur in several groups, with the
weights of the groups containing it adding up to one. For example,
put $\Phi(ij)=2V_2(K_i,K_j)$ and $\Phi(123)=6V_3(K_1,K_2,K_3)$.
If at least one of the three sets is a zonoid, Ma obtains
\[
               \Phi(123)^2\le\Phi(12)\Phi(13)\Phi(23).
\]
The three pairs with weights $1/2$ cannot arise by averaging ordinary
partitions, since a partition contains at most one pair.
In Section~\ref{sec:fractional} we give an induction proof of Ma's
inequality for the full class considered there. We determine all
cases of equality and give an extension by central symmetrization.

Lemma~\ref{le:tensor} uses Ma's two bounds for a finite stretch
\cite[Section~4]{Ma}.
Ma \cite[Lemma~3]{Ma} also starts with a \emph{prescribed} plane
and bounds chords in terms of the volume lost under projection
onto that plane. In Section~\ref{sec:chords} we obtain sharp
inequalities for this problem with different sets as arguments.
For a set repeated $k$ times, the coefficient in the bound for
chords perpendicular to the plane decreases from $2k^2$ to $2k$.
The linear order in $k$ is optimal.

\section{External angles and first variation}\label{sec:angles}

In this section $P$ is a full-dimensional polytope in $\R^d$.
For a face $F$ let $E_F=\dir F$ and let $N_F$ be its outer normal
cone, consisting of the vectors $z$ for which the functional
$x\mapsto\langle x,z\rangle$ on $P$ attains its maximum everywhere
on $F$. For a $k$-face this cone spans $E_F^\perp$, of dimension
$q=d-k$. Its external angle is
\[
 \gamma(F,P)=(2\pi)^{-q/2}\int_{N_F}e^{-\|z\|^2/2}\dd z,
\]
where the measure is $q$-dimensional Lebesgue measure in $E_F^\perp$.
By polar coordinates this is the fraction of the unit ball of that
space occupied by the cone. The angle of $P$ itself is one.
With $\mathcal F_k(P)$ denoting the set of its $k$-faces,
\begin{equation}\label{eq:face}
 V_k(P)=\sum_{F\in\mathcal F_k(P)}|F|_k\gamma(F,P).
\end{equation}
Indeed, points of $P+sB$ with nearest point in the relative interior
of $F$ form the orthogonal sum of this relative interior and
$N_F\cap sB$. Their volume is $|F|_k\gamma(F,P)\kappa_qs^q$.
Summing and comparing coefficients proves \eqref{eq:face}.

We shall differentiate \eqref{eq:face}. A cancellation makes the
result sensitive only to the changes of the volumes of the faces.
It is the Euclidean case of the higher Schläfli formulas of
Schlenker and Souam \cite[Theorem~2, $(E_p)$]{SS}, with $p=q-2$
for $q\ge3$. Their curvature is the spherical measure of the normal
cone on the unit sphere of its span, a common multiple of $\gamma$
for fixed $q$. For $q=2$ this is the classical Schläfli formula
$(E_0)$, and for $q=1$ the angles are constant. We give a proof
for linear deformations since the same integration by parts will
also be needed in Section~\ref{sec:quant}.

\begin{lemma}\label{le:flux}
Let $0\le k<d$. Let $X$ be a continuously differentiable vector
field on $\R^d$ whose norm and first derivatives are bounded by
a polynomial times a decaying Gaussian. Then
\begin{equation}\label{eq:flux}
 \sum_{F\in\mathcal F_k(P)} |F|_k
 \int_{N_F}\operatorname{div}_{E_F^\perp}(P_{E_F^\perp}X)(z)\dd z=0 .
\end{equation}
The divergence is taken within the indicated subspace.
\end{lemma}

\begin{proof}
Apply the divergence theorem in $E_F^\perp$ to the cone truncated
by a ball, then let its radius tend to infinity. The flux on the
round part tends to zero. The facets of $N_F$ are $N_G$ for
$(k+1)$-faces $G$ containing $F$, by the inclusion-reversing
correspondence between faces and normal cones. This includes
$G=P$ and $N_P=\{0\}$ when $k=d-1$.

Write $\nu_{F,G}$ for the outward unit normal to $F$ as a facet of
$G$, taken in $E_G$. The outward conormal of $N_F$ at $N_G$
is $-\nu_{F,G}$. In fact, for $x$ in the relative interior of
$F$, $y$ in the relative interior of $G$ and $z\in N_F$ one has
$\langle z,y-x\rangle\le0$. The projection of $y-x$ onto
$E_F^\perp$ is a negative multiple of $\nu_{F,G}$, giving the
asserted sign. Since this conormal lies in $E_F^\perp$, its scalar
product with the projected field equals its scalar product with $X$.
Grouping the fluxes on $N_G$ now gives zero by
\[
 \sum_{F\text{ facet of }G}|F|_k\,\nu_{F,G}=0 .
\]
This last identity is the divergence theorem for constant vector
fields in the affine hull of $G$.
\end{proof}

\begin{lemma}\label{le:schlafli}
Let $T_t$ be a differentiable family of invertible linear maps of
$\R^d$. For $0\le k\le d$ one has
\begin{equation}\label{eq:schlafli}
 \frac{\mathrm d}{\mathrm dt}V_k(T_tP)
 =\sum_{F\in\mathcal F_k(P)}
 \gamma(T_tF,T_tP)\frac{\mathrm d}{\mathrm dt}|T_tF|_k .
\end{equation}
\end{lemma}

\begin{proof}
It suffices to prove that the sum of the angular derivatives weighted
by the current face volumes vanishes. We may fix the time, use the
current polytope as $P$, and write the incremental map as
$I+hD+o(h)$. Its inverse transpose $R_h=I-hD^*+o(h)$ transports
the normal cones. Write $N=E_F^\perp$. The $q$-dimensional volume
factor of $R_h$ on $N$ is
$1-h\tr(P_ND^*)+o(h)$, by differentiation of the square root
of the Gram determinant. Changing variables in the Gaussian integral
over $R_h N_F$ gives the angular derivative
\[
 (2\pi)^{-q/2}\int_{N_F}
 \bigl(\langle D^*z,z\rangle-\tr(P_ND^*)\bigr)e^{-\|z\|^2/2}\dd z.
\]
Differentiation under the integral follows from uniform Gaussian
decay for small $h$. The integrand is the divergence in $N$ of the
projection of $-D^*z\,e^{-\|z\|^2/2}$. Apply Lemma~\ref{le:flux}
and differentiate \eqref{eq:face}. For $k=d$ the sole angle is one.
\end{proof}

\section{Deforming a product into a sum}\label{sec:deform}

\subsection*{The two end configurations}
We compare two placements of the same sets. In one placement the
groups lie in mutually orthogonal copies of $\R^n$. In the other
they all lie in the same copy. We change the scalar products between
the copies continuously and show that the coefficient of interest
decreases along the way.

First take the $K_{ij}$ to be full-dimensional polytopes. With
independent positive variables $\lambda_{ij}$ set
\[
 P_i(\lambda)=\sum_{j=1}^{\alpha_i}\lambda_{ij}K_{ij},
 \qquad P(\lambda)=P_1(\lambda)\times\cdots\times P_m(\lambda)
 \subset(\R^n)^m .
\]
The product space has its usual orthogonal sum metric. Write
$\Sigma:(\R^n)^m\to\R^n$ for addition, $\Sigma(x_1,\ldots,x_m)=\sum_i x_i$.
For $0\le t\le1$ let
\begin{equation}\label{eq:metric}
 G_t=(1-t)I+t\Sigma^*\Sigma,\qquad T_t=G_t^{1/2}.
\end{equation}
For $t<1$ the maps $T_t$ are invertible. They preserve lengths
within each coordinate space. The scalar product of vectors $x,y$
from distinct coordinate spaces becomes $t\langle x,y\rangle$,
where $x,y$ on the right are identified with vectors in $\R^n$.
At $t=0$ we have the original product. At $t=1$ we have
$T_1x=(\Sigma x,\ldots,\Sigma x)/\sqrt m$, so the image of
$P(\lambda)$ is isometric to $\sum_i P_i(\lambda)$.

Let $\iota_i:\R^n\to(\R^n)^m$ be inclusion into the $i$th factor.
Each $T_t\iota_i$ is an isometry, even at $t=1$. By Minkowski
additivity of $V_1$ we therefore have
\[
   V_1(T_tP(\lambda))=\sum_i V_1(P_i(\lambda))=V_1(P(\lambda))
                         \qquad(0\le t\le1).
\]
For two sets the same scalar products occur in the Gaussian
interpolation in \cite{Mou}, with the parameter reversed.
Indeed, $(\sqrt{1-s}(x+y),\sqrt{s}\,x,\sqrt{s}\,y)$ has squared
norm $\|T_{1-s}(x,y)\|^2$.

Since $T_tP(\lambda)=\sum_{i,j}\lambda_{ij}T_t\iota_i K_{ij}$,
the function $V_r(T_tP(\lambda))$ is a polynomial in $\lambda$.
Let $c(t)$ be its coefficient of $\prod_{i,j}\lambda_{ij}$ divided
by $\prod_i\alpha_i!$. This coefficient is continuous up to $t=1$
by continuity of the mixed intrinsic volume of these images. We have
\begin{equation}\label{eq:endpoints}
 c(0)=\prod_i V_{\alpha_i}(\mathcal K_i),\qquad
 c(1)=\frac{r!}{\prod_i\alpha_i!} V_r(\mathcal K_1,\ldots,\mathcal K_m).
\end{equation}
For the first equality use
$V_r(P_1\times\cdots\times P_m)=\sum_{k_1+\cdots+k_m=r}\prod_i V_{k_i}(P_i)$,
which follows from \eqref{eq:face} since faces and normal cones
are products and the Gaussian factors. Only $k_i=\alpha_i$ for
all $i$ contribute to the coefficient.

\subsection*{The coefficient of the derivative}
For positive $\lambda_{ij}$ the faces of $P_i(\lambda)$ have a
fixed indexing. In a direction $u$ the exposed face is the sum
of the exposed faces of the summands in direction $u$, scaled by
$\lambda_{ij}$. The normal cone of the sum face is the intersection of their normal
cones, since equality in the sum of the support inequalities requires
equality in each. Thus the normal cones, face dimensions and direction
spaces are independent of all the positive parameters.

Write $\coef_M f$ for the coefficient of a monomial $M$ in a
polynomial $f$. For an $\alpha_i$-face $F_i$ of $P_i(\lambda)$ put
\[
 w_i(F_i)=\frac{1}{\alpha_i!}
 \coef_{\lambda_{i1}\cdots\lambda_{i\alpha_i}}|F_i|_{\alpha_i}.
\]
This is nonnegative. Translate the summand faces separately into
$E_{F_i}$ and expand their volume there. The coefficient divided by
$\alpha_i!$ is their mixed volume in that space. In particular
\begin{equation}\label{eq:wi}
 \sum_{F_i} w_i(F_i)\gamma(F_i,P_i)=V_{\alpha_i}(\mathcal K_i).
\end{equation}
For identical summands $K_{ij}=K_i$ the weights are simply the
volumes of the corresponding faces of $K_i$.

For a tuple of such faces put $F=\prod_i F_i$, $E=\bigoplus_i E_{F_i}$
in the product space, and set
\[
 J_E(t)=\sqrt{\det(G_t|_E)},\qquad
 \gamma_t(F)=\gamma(T_tF,T_tP).
\]
Here and below the restriction of a symmetric form denotes its
compression to the indicated subspace, computed in an orthonormal
basis. Then $|T_t F|_r=J_E(t)\prod_i |F_i|_{\alpha_i}$ and
$\gamma_t(F)$ is independent of $\lambda$ because the normal cone is
$T_t^{-*}\prod_i N_{F_i}$, where $T_t^{-*}=(T_t^{-1})^*$. Formula \eqref{eq:face}
and Lemma~\ref{le:schlafli} give
\begin{align}
 c(t)&=\sum_F\Big(\prod_i w_i(F_i)\Big)J_E(t)\gamma_t(F),
       \label{eq:ct}\\
 c'(t)&=\sum_F\Big(\prod_i w_i(F_i)\Big)J_E'(t)\gamma_t(F).
       \label{eq:ctprime}
\end{align}
Indeed, the identities before coefficient extraction hold on the
whole positive orthant. A product face of dimensions $k_i$ contributes
a polynomial homogeneous of degree $k_i$ in the $i$th group, so only
the indicated tuples remain. In particular the cancellation of
angular terms takes place separately for the coefficient in question.

\subsection*{The sign of each remaining term}
Choose orthonormal bases in $E_{F_i}$ and regard them together
as a list of $r$ unit vectors in $\R^n$. If $C$ is their Gram matrix,
then $G_t|_E=(1-t)I_r+tC$. Let $\beta_1,\ldots,\beta_r$ be the
eigenvalues of $C-I_r$. Their sum is zero, and $-1\le\beta_a\le m-1$
because $\|\Sigma\|^2=m$. Hence for $0\le t<1$,
\begin{equation}\label{eq:log}
 -\frac{J_E'(t)}{J_E(t)}
 =-\frac12\sum_{a=1}^r\frac{\beta_a}{1+t\beta_a}
 =\frac{t}{2}\sum_{a=1}^r\frac{\beta_a^2}{1+t\beta_a}\ge0 .
\end{equation}
The second equality uses $\sum_a\beta_a=0$.
Moreover, writing $E_i=E_{F_i}$ as subspaces of $\R^n$,
\begin{equation}\label{eq:omega}
 \sum_a\beta_a^2=\tr((C-I_r)^2)
 =\sum_{i\ne j}\tr(P_{E_i}P_{E_j}).
\end{equation}
Indeed the diagonal blocks of $C-I_r$ vanish, and the sum of the
squared scalar products in the $(i,j)$ block is the displayed trace.
The sum uses ordered pairs.

Equations \eqref{eq:ctprime} and \eqref{eq:log} give $c'(t)\le0$.
By \eqref{eq:endpoints} and continuity at $1$ this proves
\eqref{eq:groups}. Approximate every compact convex set in the
Hausdorff metric by full-dimensional polytopes, using continuity of
mixed volumes. This proves both inequalities in full generality.
Their equality assertions require a further argument, since strict
inequality for approximating polytopes need not persist in the limit.

\section{The equality cases}\label{sec:equality}

\subsection*{A second moment associated with a list}
Given a list $\mathcal C=(C_1,\ldots,C_k)$ with $1\le k<n$
and $V_k(\mathcal C)>0$, define a symmetric operator $A(\mathcal C)$
on $\R^n$ by
\begin{equation}\label{eq:tensor}
 A(\mathcal C)=I-(n-k)\int_{S^{n-1}}u\otimes u\dd\mu(u),\qquad
 \mu=\mu_{\mathcal C}=\frac{S(\mathcal C,B[n-k-1];\cdot)}{nV(\mathcal C,B[n-k])}.
\end{equation}
Here $(u\otimes u)v=\langle u,v\rangle u$. For a compact convex
set $D$ write $h_D(u)=\max_{x\in D}\langle x,u\rangle$. We use the
mixed area measure characterized by
\[
 V(D,\mathcal C,B[n-k-1])
 =\frac1n\int_{S^{n-1}}h_D(u)\,S(\mathcal C,B[n-k-1];\mathrm du).
\]
Thus $\mu$ is a probability measure. Weak continuity of the mixed area
measures implies continuity of $A$ wherever the denominator is positive
\cite[Section~5.1]{Sch}. For identical arguments the face formula
\eqref{eq:mean} below is the rank-two case of a relation of McMullen
\cite[p.~269]{McM}, see also \cite{HSS}. We derive the
polarized form by differentiating a single linear stretch.

\begin{lemma}\label{le:tensor}
The operator $A(\mathcal C)$ satisfies $0\le A(\mathcal C)\le I$,
$\tr A(\mathcal C)=k$ and
\begin{equation}\label{eq:range}
 \operatorname{ran} A(\mathcal C)=\sum_{j=1}^k\dir C_j .
\end{equation}
For a list of full-dimensional polytopes let $F$ range over the
$k$-faces of $\sum_j\lambda_j C_j$ and let $w(F)$ be the coefficient
of $\lambda_1\cdots\lambda_k$ in $|F|_k$, divided by $k!$. Then
\begin{equation}\label{eq:mean}
 A(\mathcal C)=
 \frac{\sum_F w(F)\gamma(F,\sum_j\lambda_j C_j)P_{E_F}}
      {V_k(\mathcal C)} .
\end{equation}
\end{lemma}

\begin{proof}
For a unit vector $v$ and $s>0$ put $R_s=I+(s-1)v\otimes v$,
acting on all members of the list. We first show
\begin{equation}\label{eq:rankone}
 \left.\frac{\mathrm d}{\mathrm ds}\right|_{s=1}
 \frac{V_k(R_s\mathcal C)}{V_k(\mathcal C)}
 =\langle A(\mathcal C)v,v\rangle .
\end{equation}
Indeed, by covariance the ratio on the left before differentiation
is $s V(\mathcal C,R_s^{-1}B[n-k])/V(\mathcal C,B[n-k])$.
Uniformly for unit $u$,
$h_{R_s^{-1}B}(u)=1-(s-1)\langle u,v\rangle^2+O((s-1)^2)$.
Replace the $n-k$ balls one at a time and apply the mixed area
formula to each difference. Upon division by $s-1$ all remaining
arguments converge to their initial values. Weak continuity gives
\eqref{eq:rankone}. For polytopes the volume factor of $R_s$ on
$E_F$ equals $\sqrt{1+(s^2-1)\|P_{E_F}v\|^2}$. Its derivative
at one is $\|P_{E_F}v\|^2$. Apply Lemma~\ref{le:schlafli} and
extract the coefficient as in \eqref{eq:ctprime} to obtain
\eqref{eq:mean}. It is an average of rank $k$ orthogonal projections.
The operator bounds and trace follow by approximation.

A vector $v$ perpendicular to every $\dir C_j$ gives only translations
of the individual sets under $R_s$. Hence $v\in\ker A$ by
\eqref{eq:rankone} and positivity. For the converse we use the
following estimates for finite stretches due to Ma
\cite[Section~4]{Ma}. Write $d=\langle A(\mathcal C)v,v\rangle$.
For $s\ge1$,
\begin{equation}\label{eq:stretch}
 (s-1)d\le \frac{V_k(R_s\mathcal C)}{V_k(\mathcal C)}-1
              \le d\int_1^s t^{n-k}\dd t .
\end{equation}
For polytopes consider a contributing face $F$ and write
$J_F(t)=(1+(t^2-1)\|P_{E_F}v\|^2)^{1/2}$. The Jacobian of
$R_t^{-*}$ on $E_F^\perp$ is $J_F(t)/t$. Indeed, in orthonormal
bases adapted to $E_F$ in the domain and $R_t E_F$ in the range,
the matrix of $R_t$ is block upper triangular. The absolute
determinants of its diagonal blocks are $J_F(t)$ and $t/J_F(t)$.
The second diagonal block of the inverse transpose gives the
assertion. This argument applies to any invertible map with $t$
in the denominator replaced by the absolute determinant of the map.

For $t\ge1$ we have $\|x\|/t\le\|R_t^{-*}x\|\le\|x\|$. Changing
variables in the Gaussian integral on the transformed normal cone
and using its dimension $n-k$ therefore bounds the transformed angle
between $J_F(t)/t$ and $t^{n-k}J_F(t)/t$ times the original angle.
Multiplication by $J_F'(t)=t\|P_{E_F}v\|^2/J_F(t)$ cancels the
common factor. Summing with the face weights, we obtain from
Lemma~\ref{le:schlafli} and \eqref{eq:mean} the bounds $d$ and
$t^{n-k}d$ for the derivative of the ratio in \eqref{eq:stretch}.
Integration and approximation give \eqref{eq:stretch} in general.
Thus a unit vector in the kernel leaves the mixed intrinsic volume
constant for all $s\ge1$.

By the positivity criterion \cite[Theorem~5.1.8]{Sch}, choose a
segment in each $C_j$ so their direction vectors $a_1,\ldots,a_k$
are independent. Monotonicity bounds $k!V_k(R_s\mathcal C)$ below
by the $k$-volume of their stretched parallelepiped. This volume
tends to infinity if $v$ has nonzero projection onto their span,
by the same volume factor as above. Therefore $v$ is perpendicular
to that span. Any difference of two points of $C_j$ outside the
span can replace $a_j$ while preserving independence, so this
difference is also perpendicular to $v$. This proves \eqref{eq:range}.
\end{proof}

One consequence used below is that $V_k(\mathcal C)$ cannot increase
under orthogonal projection. Indeed, at any $s>0$ the derivative of
$\log V_k(R_s\mathcal C)$ is
$s^{-1}\langle A(R_s\mathcal C)v,v\rangle\ge0$, by applying
\eqref{eq:rankone} to the current list and using $R_{us}=R_uR_s$.
Let $s\downarrow0$ and iterate for mutually orthogonal normals.
Lists of zero mixed intrinsic volume follow by approximation.
The assertion also holds for $V_0$, which is constant.

\subsection*{Strictness under approximation}
For the lists of Theorem~\ref{th:groups} with positive factors write
\begin{equation}\label{eq:delta}
 A_i=A(\mathcal K_i),\qquad
 \Delta=1-\frac{r! V_r(\mathcal K_1,\ldots,\mathcal K_m)}
                    {\prod_i\big(\alpha_i! V_{\alpha_i}(\mathcal K_i)\big)},
 \qquad D=\sum_{i\ne j}\tr(A_iA_j).
\end{equation}

The quantity $D$ has a direct interpretation. With $c(t)$ as in
Section~\ref{sec:deform},
\begin{equation}\label{eq:expansion}
 1-\frac{c(t)}{c(0)}=\tfrac14 D t^2+O_{m,n}(Dt^3)
                \qquad(t\downarrow0).
\end{equation}
In particular it measures the initial loss in the coefficient when
the coordinate spaces cease to be orthogonal.

To prove this, assume first that the sets are full-dimensional
polytopes. A map with singular values in $[a,b]$, $a>0$, changes
the angle of a $q$-dimensional cone by a factor between $(a/b)^q$
and $(b/a)^q$. For the lower bound map the part of the cone in the
ball of radius $1/b$ and use the lower Jacobian bound $a^q$.
Apply the lower bound to the inverse map for the upper bound.
For $T_t^{-*}$ the ratio of extreme singular values is
$\sqrt{(1+(m-1)t)/(1-t)}$. Consequently
$\gamma_t(F)/\gamma_0(F)=1+O_{m,n}(t)$ uniformly in all faces.
Also $J_E(t)=1+O_{m,n}(t)$ and
$(1+t\beta_a)^{-1}=1+O_m(t)$. By \eqref{eq:ctprime},
\eqref{eq:log} and \eqref{eq:omega},
\[
 -c'(t)=\frac{t}2(1+O_{m,n}(t))
 \sum_F\Big(\prod_i w_i(F_i)\gamma(F_i,P_i)\Big)
               \sum_{i\ne j}\tr(P_{E_i}P_{E_j}) .
\]
All summands are nonnegative. The sum is $c(0)D$ by
\eqref{eq:wi} and \eqref{eq:mean}, summing independently in each
factor. Integrate and then approximate. The constants are independent
of the polytopes, so continuity gives \eqref{eq:expansion} for the
original sets. If $\Delta=0$, monotonicity and equality of the
endpoint values imply that $c$ is constant. Hence $D=0$.

Each summand in $D$ is
$\|A_i^{1/2}A_j^{1/2}\|_{\rm HS}^2$, where
$\|M\|_{\rm HS}^2=\tr(M^*M)$. Thus the ranges are pairwise
orthogonal. Lemma~\ref{le:tensor} gives precisely the necessity
in Theorem~\ref{th:groups}. Conversely, for orthogonal direction
spaces, translate each summand into its own space. The resulting
sum is isometric to the Cartesian product of the sums in the
individual spaces. The product identity in \eqref{eq:endpoints},
valid by approximation also in those spaces, proves equality.
This completes the proof of Theorems~\ref{th:main} and~\ref{th:groups}.

\section{An explicit remainder}\label{sec:quant}

We estimate the initial loss in \eqref{eq:expansion} by the total
loss. Comparing each normal cone with its image gives a bound that
is useful for few groups. Averaging over all but two faces gives
a bound independent of the number of groups.

\begin{proposition}\label{pr:overlap}
Under the assumptions of Theorem~\ref{th:groups}, if all factors
are positive, then
\begin{equation}\label{eq:overlap}
 D=\sum_{i\ne j}\tr(A_i A_j)
 \le \min\left\{30n^2,\frac{(mn+r)(mn+r+2)}{2}\right\}\Delta .
\end{equation}
\end{proposition}

For comparison, \cite[Lemma~2]{Ma} gives the coefficient
$2m(n+1)(m(n+1)+1)$ when the sum is taken over ordered pairs.
For two groups with $r=n$ we obtain a stronger estimate in
Section~\ref{sec:complement}.

\begin{proof}
It suffices by continuity to consider full-dimensional polytopes.
For $0\le t<1$ we have, for each index $a$ in \eqref{eq:log},
\[
 \frac{J_E(t)^2}{1+t\beta_a}
   =\prod_{h\ne a}(1+t\beta_h)\ge(1-t)^{r-1}.
\]
Cancellation of this one factor before estimation is useful in both
arguments. By \eqref{eq:log} and \eqref{eq:omega},
\begin{equation}\label{eq:cancelJ}
 -J_E'(t)J_E(t)\ge
 \frac t2(1-t)^{r-1}\sum_{i\ne j}\tr(P_{E_i}P_{E_j}).
\end{equation}

For the first bound we use the normal cone estimate of
\cite[Section~4]{Ma}. Since $\tr G_t=mn$, the arithmetic-geometric
mean inequality for the eigenvalues gives $\det T_t\le1$.
As in the proof of \eqref{eq:stretch}, the Jacobian of $T_t^{-*}$
on $E^\perp$ is $J_E(t)/\det T_t$. Furthermore,
$\|T_t^{-*}x\|\le\|x\|/\sqrt{1-t}$ since $G_t\ge(1-t)I$.
Changing variables in the Gaussian integral over the cone of
dimension $mn-r$ gives
\[
 \gamma_t(F)\ge J_E(t)(1-t)^{(mn-r)/2}\gamma_0(F).
\]
Insert this and \eqref{eq:cancelJ} in \eqref{eq:ctprime}. At $t=0$
the angles factor, so \eqref{eq:wi} and \eqref{eq:mean} yield, with
$s=(mn+r)/2$,
\[
 -c'(t)/c(0)\ge \tfrac12 Dt(1-t)^{s-1}.
\]
Integrate up to a point below one and then use continuity at one.
Since $\int_0^1t(1-t)^{s-1}\dd t=1/(s(s+1))$, this gives
$D\le2s(s+1)\Delta$.

For the other bound we keep two faces fixed and average the
contributions of the remaining faces. We first derive the Gaussian
identities needed for this averaging.

In one list of length $k$, use the faces and weights of
Lemma~\ref{le:tensor}. Put $p_F=w(F)/V_k(\mathcal C)$, and define
on $\R^n$
\begin{equation}\label{eq:shift}
 f_F(z)=(2\pi)^{-(n-k)/2}\int_{N_F}e^{-\|x-z\|^2/2}\dd x,\qquad
 f(z)=\sum_F p_F f_F(z).
\end{equation}
In particular $f_F(0)=\gamma(F,P)$ and $f(0)=1$. We use two facts.
For $Z$ a centred Gaussian vector of covariance $s^2 I$,
\begin{equation}\label{eq:f}
 0\le f(z)\le1,\qquad \E f(Z)=(1+s^2)^{-k/2}.
\end{equation}
For the upper bound differentiate $f(uz)$ with respect to $u\ge0$.
In the integral the derivative multiplies the exponential by
$\langle z,x-uz\rangle$. Its part from $P_{E_F^\perp}z$ is the
negative divergence in $E_F^\perp$ of the projected field
$z\exp(-\|x-uz\|^2/2)$. These terms cancel by Lemma~\ref{le:flux},
taking the coefficient of $\lambda_1\cdots\lambda_k$ as above.
The remaining derivative is
$-u\sum_F p_F\|P_{E_F}z\|^2 f_F(uz)\le0$.
For the expectation use
$\E\exp(-\|x-Z\|^2/2)=(1+s^2)^{-n/2}
 \exp(-\|x\|^2/(2(1+s^2)))$ and rescale in the cone of
dimension $n-k$. This proves \eqref{eq:f}.

Return to the product. For $0\le t<1$ take $s^2=t/(1-t)$ and
use the \emph{same} Gaussian vector $Z$ in the $m$ functions.
We claim that
\begin{equation}\label{eq:angleidentity}
 \gamma_t(F)=J_E(t)(1-t)^{-r/2}\,
                  \E\prod_i f_{F_i}(Z).
\end{equation}
To verify this, the map $R=\sqrt{1-t}\,T_t^{-*}$ transports the
original normal cone onto the deformed one, since positive scalar
multiplication leaves a cone invariant. It satisfies
\[
 R^*R= I-\frac{t}{1+(m-1)t}\Sigma^*\Sigma,\qquad
 \det G_t=(1-t)^{(m-1)n}(1+(m-1)t)^n .
\]
These formulas follow by splitting into the diagonal subspace
and its orthogonal complement. The Jacobian of $R$ on $E^\perp$
is $(1-t)^{(mn-r)/2}J_E(t)/\sqrt{\det G_t}$. Here we used the
complementary minor identity
$\det(G_t^{-1}|_{E^\perp})=\det(G_t|_E)/\det G_t$, obtained by
taking the Schur complement of $G_t|_E$.
For $x=(x_1,\ldots,x_m)$ completion of the square gives
\[
 \E\exp\left(-\tfrac12\sum_i\|x_i-Z\|^2\right)
 =(1+ms^2)^{-n/2}\exp(-\|Rx\|^2/2).
\]
Integrate over $\prod_i N_{F_i}$ with the common factor
$(2\pi)^{-(mn-r)/2}$. The left hand side becomes $\E\prod_i f_{F_i}(Z)$
by Tonelli's theorem. For the right hand side change variables by $R$
and use $1+ms^2=(1+(m-1)t)/(1-t)$ to obtain \eqref{eq:angleidentity}.

For two specified indices $i\ne j$ hold $F_i,F_j$ fixed.
For the other indices $h$ let $f_h$ be the weighted sum in
\eqref{eq:shift} for the $h$th list. We show that for $0\le t\le1/n$,
\begin{equation}\label{eq:pair}
 \E\left[f_{F_i}(Z) f_{F_j}(Z)\prod_{h\ne i,j}f_h(Z)\right]
 \ge (1-nt)^2 f_{F_i}(0) f_{F_j}(0).
\end{equation}
In fact, average the integrand at $z$ and $-z$, bounding the product
over the remaining indices below by the smaller of its two values.
In the two specified cone integrals the average replaces
$\exp(\langle x_i+x_j,z\rangle)$ by
$\cosh(\langle x_i+x_j,z\rangle)\ge1$. The resulting lower bound
is $e^{-\|z\|^2} f_{F_i}(0)f_{F_j}(0)$ times
\[
 \min_{\pm}\prod_{h\ne i,j} f_h(\pm z)
 \ \ge\ 1-\sum_{h\ne i,j}(2-f_h(z)-f_h(-z)),
\]
using \eqref{eq:f}. The expectation of $e^{-\|Z\|^2}$ is
\[
 (1+2s^2)^{-n/2}=\left(\frac{1-t}{1+t}\right)^{n/2}
 \ge 1-nt
\]
by Bernoulli's inequality. After weighting the Gaussian density
by this exponential and normalizing, the variance in each coordinate
becomes $s^2/(1+2s^2)=t/(1+t)$. By \eqref{eq:f} the expectation
of each subtracted term under the new probability is
\[
 2\left(1-\left(1+\frac{t}{1+t}\right)^{-\alpha_h/2}\right)
 \le\alpha_h t .
\]
Their sum is at most $nt$. This proves \eqref{eq:pair}, including
the empty product when $m=2$.

For $0\le t\le1/n$ insert \eqref{eq:angleidentity} and
\eqref{eq:cancelJ} in \eqref{eq:ctprime}. For each ordered pair
$i,j$ sum first over the remaining faces with weights $p_{F_h}$.
Apply \eqref{eq:pair} and sum over $F_i,F_j$. By \eqref{eq:mean}
we obtain
\[
 -\frac{c'(t)}{c(0)}
 \ge \tfrac12 Dt(1-t)^{r/2-1}(1-nt)^2
 \ge \tfrac12 Dt(1-nt/2)(1-nt)^2 .
\]
Indeed $(1-t)^{r/2-1}\ge(1-t)^{n/2}\ge1-nt/2$.
Integrating over $[0,1/n]$, using
$\int_0^1u(1-u/2)(1-u)^2\dd u=1/15$ and the monotonicity of $c$
on $[0,1]$, gives $D\le30n^2\Delta$.
\end{proof}

\subsection*{The classical inequality with ball arguments}
\label{sec:signed}

The deformation of Section~\ref{sec:deform} also gives a lower
bound. The point is that for two lists of length one the derivative
has a sign even if we insert the \emph{same difference of support
functions} in both places. The sign of the individual face weights
then ceases to be available.

Let $D$ be a polytope with interior. For each of its edges $F$ let
$f_F$ be given by \eqref{eq:shift}. For $z\in\R^n$ put
\[
 M_D(z)=\sum_{F\in\mathcal F_1(D)}
           |F|_1 f_F(z)P_{E_F}.
\]
For two such polytopes $K,L$ let $c(t;K,L)$ be the coefficient
$c(t)$ of Section~\ref{sec:deform} with $m=2$, $\alpha_1=\alpha_2=1$.
For edges $F,G$ of $K,L$, the Gram determinant is
$J_E(t)^2=1-t^2\tr(P_{E_F}P_{E_G})$. Hence
$J_E(t)J_E'(t)=-t\tr(P_{E_F}P_{E_G})$. Substituting
\eqref{eq:angleidentity} into \eqref{eq:ctprime} yields
\[
 -c'(t;K,L)=\frac{t}{1-t}\,
 \E\tr\big(M_K(Z)M_L(Z)\big),\qquad
 Z\sim N\big(0,\tfrac{t}{1-t}I\big).
\]
Here $0<t<1$, and both matrices are evaluated at the same vector.

Write $f=h_K-a h_L$ with $a\ge0$. We extend $V_1$ linearly and
$V_2$ and $c(t;\cdot,\cdot)$ bilinearly to such differences.
For example, $V_2(f,f)=V_2(K)-2aV_2(K,L)+a^2V_2(L)$.
With $\|M\|_{\rm HS}^2=\tr(M^*M)$ we obtain
\begin{equation}\label{eq:signed}
 -c'(t;f,f)=\frac{t}{1-t}
       \E\|M_K(Z)-aM_L(Z)\|_{\rm HS}^2 .
\end{equation}
By Gaussian integration in each cone, as in \eqref{eq:f},
$\E f_F(Z)=\sqrt{1-t}\,\gamma(F,D)$. Thus \eqref{eq:mean} gives
$\E M_D(Z)=\sqrt{1-t}\,V_1(D)A(D)$.
Apply Jensen's inequality to \eqref{eq:signed} and integrate up
to $1$, using continuity at the endpoints in \eqref{eq:endpoints}.
It follows that
\[
 V_1(f)^2-2V_2(f,f)
 \ge \tfrac12\|V_1(K)A(K)-aV_1(L)A(L)\|_{\rm HS}^2 .
\]
This holds for arbitrary compact convex sets of positive first
intrinsic volume by approximation and continuity of $A$.

Take $a=V_1(K)/V_1(L)$, so that $V_1(f)=0$. Expansion now gives
\begin{align*}
 V_2(K,L)^2-V_2(K)V_2(L)
 &= V_2(f,L)^2-V_2(f,f)V_2(L)\\
 &\ge V_2(f,L)^2+
 \tfrac14 V_2(L)V_1(K)^2\|A(K)-A(L)\|_{\rm HS}^2 .
\end{align*}
The left side is a positive constant times the Alexandrov--Fenchel
deficit with $n-2$ unit balls fixed. If a set is a point, the
classical inequality holds with equality by translation invariance.
This argument uses only the variation and the Gaussian identity.
The classical inequality with general fixed arguments enters the
stability proof below.

\smallskip\noindent
\emph{The matrix for an arbitrary compact convex set.}
The sum over edges has a useful analytic interpretation. If $X$ is
a standard Gaussian vector in $\R^n$, then
\begin{equation}\label{eq:smoothedmatrix}
          M_D(z)=\sqrt{2\pi}\,\nabla_z^2\,\E h_D(z+X).
\end{equation}
Indeed, for a polytope with interior the gradient of $h_D$ is
constant on the interior of each vertex cone and equals the
corresponding vertex. Across the common wall $N_F$ of two such
cones, the jump of the gradient is the edge vector directed from
one vertex to the other. The unit normal pointing from the first
cone to the second is this vector divided by its length. Integration
by parts on the vertex cones therefore gives the distributional
Hessian
\[
      \sum_{F\in\mathcal F_1(D)}
      |F|_1 P_{E_F}\,\mathcal H^{n-1}\!\restriction N_F .
\]
Here $\mathcal H^{n-1}$ denotes Hausdorff measure of dimension $n-1$.
Convolution with the standard Gaussian density gives
\eqref{eq:smoothedmatrix} by \eqref{eq:shift}. For arbitrary $D$
the right side defines $M_D$ and is continuous under Hausdorff
convergence for fixed $z$. To see this, transfer both derivatives
to the Gaussian density and use the uniform linear growth bound
on the support functions of a convergent sequence.

By \eqref{eq:f}, $0\le\tr M_D(z)\le V_1(D)$ for polytopes.
Positivity of $M_D$ and this trace bound pass to the limit.
Consequently the integrated identity \eqref{eq:signed} holds for
arbitrary $K,L$. First integrate up to any $s<1$ and pass to the
limit by dominated convergence. Then let $s\uparrow1$, using
monotone convergence on the right and continuity at the endpoint
on the left. This gives
\[
 V_1(f)^2-2V_2(f,f)=\int_0^1\frac{t}{1-t}\,
      \E\left\|M_K\big(\sqrt{t/(1-t)}X\big)-
              aM_L\big(\sqrt{t/(1-t)}X\big)\right\|_{\rm HS}^2\dd t .
\]

\section{Two complementary lists}\label{sec:complement}

In total degree $n$ we can avoid the dimension factor in
Proposition~\ref{pr:overlap} for two lists. The determinant in
the variation then has a simpler form. Equally important, the
angular integral has a representation in which the Gaussian
normalization is independent of the deformation parameter.

\begin{proposition}\label{pr:cut}
Let $\mathcal C,\mathcal D$ be lists of lengths $k,q$,
$k+q=n$, with $k,q\ge1$ and both mixed intrinsic volumes positive.
Put
\[
 b=1-\frac{\binom nk V(\mathcal C,\mathcal D)}
                   {V_k(\mathcal C)V_q(\mathcal D)},\qquad
 \rho=\tr\big(A(\mathcal C)A(\mathcal D)\big).
\]
Then
\begin{equation}\label{eq:cut}
 b\ge\frac{\rho e^{-1/\sqrt6}}{2(5+\rho)}.
\end{equation}
In particular $\rho\le16b$ if $b\le1/100$.
\end{proposition}

\subsection*{A variance estimate for one list}
We begin with full-dimensional polytopes. For a list $\mathcal C$ of length $k$
use the faces and weights of Lemma~\ref{le:tensor}. We choose a
face $F$ and a vector $x$ in its normal cone by the probability law
\begin{equation}\label{eq:fanlaw}
 \E\,g(F,x)=
 \frac{1}{V_k(\mathcal C)}
 \sum_F w(F)(2\pi)^{-q/2}
 \int_{N_F}g(F,x)e^{-\|x\|^2/2}\dd x .
\end{equation}
The normalization is \eqref{eq:wi}. Write $P=P_{E_F}$ and
$N=E_F^\perp$. We have
\begin{equation}\label{eq:cov}
 \E P=A(\mathcal C),\qquad
 \E x=0,\qquad
 \E(x\otimes x)=\E P_N=I-A(\mathcal C).
\end{equation}
The first identity is \eqref{eq:mean}. For the others apply the
flux identity \eqref{eq:flux} to the fields $v e^{-\|x\|^2/2}$
and $\langle x,v\rangle v e^{-\|x\|^2/2}$ for arbitrary $v$.
In these applications and below we take the coefficient of
$\lambda_1\cdots\lambda_k$ as in \eqref{eq:ctprime}.

\begin{lemma}\label{le:variance}
If $T$ is a symmetric operator with $0\le T\le I$, then
\[
 \operatorname{Var}\big(\tr(P_N T)\big)\le2\,\E\tr(P_N T)-q^{-1}(\E\tr(P_N T))^2.
\]
\end{lemma}

\begin{proof}

Set $Y=\tr(P_N T)$, $W=\langle Tx,x\rangle$, $\mu=\E Y=\E W$,
$U=\tr(T_N^2)$ and $D_x=\|P_N Tx\|^2$, where $T_N$ denotes compression
to $N$. The vector field $W Tx\,e^{-\|x\|^2/2}$ in \eqref{eq:flux}
gives
\begin{equation}\label{eq:mixedmom}
             \E W^2=\E(YW)+2\E D_x .
\end{equation}
Indeed, the divergence of $P_N Tx$ is $Y$, and differentiating the
quadratic and Gaussian factors gives $2D_x$ and $-W^2$, respectively.

We estimate $\E Y^2$ by varying the ball arguments. For $s$ close
to zero set $R_s=(I+sT)^{1/2}$ and
\[
 a(s)=\frac{V(\mathcal C,R_sB[q])}{V(\mathcal C,B[q])}
     =\det R_s\,\frac{V_k(R_s^{-1}\mathcal C)}{V_k(\mathcal C)} .
\]
Put
$J(s)=\sqrt{\det(I_N+sT_N)}$ for the volume factor of $R_s$ on $N$.
In the last expression for $a(s)$ the determinant times the
face volume factor of $R_s^{-1}$ on $E_F$ equals $J(s)$ by the
complementary minor identity. The normal cone is carried by $R_s$,
so the change of variables in its angular integral contributes
$J(s)e^{-sW/2}$. Consequently
\begin{equation}\label{eq:deriv2}
 a(s)=\E\big[J(s)^2 e^{-sW/2}\big],\qquad
 a'(s)=\E\big[J(s)J'(s)e^{-sW/2}\big].
\end{equation}
For the second identity first differentiate
$\det R_s\,V_k(R_s^{-1}\mathcal C)$ by the product rule and
Lemma~\ref{le:schlafli}. Only the determinant and the face volumes
are differentiated. Their joint factor has derivative $J'(s)$,
whereas the current angles supply the other factor in the
expectation. We can now differentiate both factors.

The two identities in \eqref{eq:deriv2} give two expressions for the
second derivative. Since $(J^2)'(0)=Y$ and $(J^2)''(0)=Y^2-U$,
\[
 a''(0)=\E[Y^2-U-YW+W^2/4]
       =\tfrac12\E[Y^2-U-YW/2].
\]
The differentiations are justified by Gaussian domination for
$|s|\le1/2$. Equate these expressions and use \eqref{eq:mixedmom}
to obtain $\E(YW)=\E[Y^2-U+D_x]$. Substitution gives
\[
             4a''(0)=\E[Y^2-U-D_x]\ge\E Y^2-2\mu,
\]
because $U\le Y$ and $D_x\le\|Tx\|^2\le W$.

For the other direction we use the following consequence of
Alexandrov--Fenchel \cite[Theorem~7.3.1]{Sch},
\cite[Theorem~3.18]{HW}. For any convex body $L$
with interior,
\begin{equation}\label{eq:AFtangent}
 \left(\frac{V(\mathcal C,L[q])}{V(\mathcal C,B[q])}\right)^{1/q}
 \le\frac{V(\mathcal C,L,B[q-1])}{V(\mathcal C,B[q])}
 =\int h_L\,\mathrm d\mu_{\mathcal C},
\end{equation}
where $\mu_{\mathcal C}$ is the probability measure in
\eqref{eq:tensor}. Indeed the consecutive ratios of
$V(\mathcal C,L[j],B[q-j])$, $0\le j\le q$, are nonincreasing.
All these terms are positive by comparison with an inscribed ball.
For $q=1$ the comparison is an identity.
With $L=R_sB$, the support function on the sphere is at most
$1+s\langle Tu,u\rangle/2$. By \eqref{eq:tensor} and \eqref{eq:cov},
$q\int\langle Tu,u\rangle\dd\mu_{\mathcal C}(u)=\mu$.
It follows that $a(s)\le(1+s\mu/(2q))^q$, with equality at zero.
Comparison of the second derivatives gives
$a''(0)\le(q-1)\mu^2/(4q)$.
Combining the two bounds for $a''(0)$ proves the assertion.
\end{proof}

\subsection*{Proof of Proposition~\ref{pr:cut}}
Take independent samples $(F,x)$ and $(G,y)$ from \eqref{eq:fanlaw}
for the two lists. Write $P=P_{E_F}$, $Q=P_{E_G}$ and put
\[
 X=\tr(PQ),\qquad Z=\langle x,y\rangle,\qquad
 A=\E P,\qquad A'=\E Q.
\]
Thus $\E X=\rho$. We shall use
\begin{equation}\label{eq:twomom}
 \E X^2\le\rho^2+4\rho,\qquad \E(XZ)\ge-\rho .
\end{equation}
For the first bound observe that
$X=\tr((I-P)(I-Q))$ since the ranks add to $n$.
Condition on $G$ and use Lemma~\ref{le:variance} with $T=I-Q$.
The conditional mean is $\tr((I-A)(I-Q))$. Apply the lemma to
this mean in the second list with $T=I-A$ and add the two contributions
to the variance. For the other bound, in an orthonormal basis the
covariance bound in \eqref{eq:cov} gives
\[
 \sum_{a,b}\big\|\E[(P_{ab}-A_{ab})x]\big\|^2
 \le\sum_{a,b}\E(P_{ab}-A_{ab})^2=\tr(A-A^2),
\]
by Cauchy--Schwarz after testing each vector against unit vectors.
There is an identical bound for $Q,y$. By independence and centring,
$\E(XZ)$ is the sum of the scalar products of the corresponding
vectors. Its absolute value is at most
$\tfrac12\tr(A-A^2+A'-(A')^2)\le\rho$, since
$\|A+A'-I\|_{\rm HS}^2=2\rho-\tr(A-A^2+A'-(A')^2)$.

We now evaluate \eqref{eq:ctprime} with $m=2$, $r=n$.
For the product face let $J(t)$ be the factor in \eqref{eq:ct}.
The Gram matrix in \eqref{eq:metric} restricted to its direction
space has identity diagonal blocks and off-diagonal blocks $tU$
and $tU^*$, where $U$ is the matrix of scalar products between the
two bases. With $\lambda_j$ the eigenvalues of $U^*U$,
\[
 J(t)^2=\prod_j(1-t^2\lambda_j),\qquad
 0\le\lambda_j\le1,\qquad \sum_j\lambda_j=X.
\]
The transformation $\sqrt{1-t^2}\,T_t^{-*}$ carries the original
normal cone to the new one. Its squared norm on $(x,y)$ is
$\|x\|^2+\|y\|^2-2tZ$. Its Jacobian on the $n$-dimensional normal
space is $J(t)$ since $\det G_t=(1-t^2)^n$, by the same complementary
minor identity as in \eqref{eq:angleidentity}. Thus the angular
factor in \eqref{eq:ctprime} contributes $J(t)e^{tZ}$ inside the
expectation. For $0\le t<1$ we obtain
\begin{align}
 -\frac{c'(t)}{c(0)}
 &=\E\left[t J(t)^2 e^{tZ}
                  \sum_j\frac{\lambda_j}{1-t^2\lambda_j}\right]
 \ \ge\ t\E\left[X(1-t^2)^X e^{tZ}\right].\label{eq:twofactor}
\end{align}
The inequality uses concavity of $\lambda\mapsto\log(1-t^2\lambda)$
on $[0,1]$.

Assume $\rho>0$, the case $\rho=0$ being immediate.
Under the probability with density $X/\rho$ relative to the original
law, $X$ has mean at most $\rho+4$ and $Z$ has mean at least $-1$
by \eqref{eq:twomom}. Jensen's inequality for the exponential, with
$\log(1-t^2)\le0$, gives
\[
 -c'(t)/c(0)\ge t\rho (1-t^2)^{\rho+4}e^{-t}.
\]

The probability density $2(\rho+5)t(1-t^2)^{\rho+4}$ on $[0,1]$
has second moment $1/(\rho+6)$, as follows on substituting $u=t^2$.
Its mean is at most $1/\sqrt6$. Integrate the last inequality,
use Jensen's inequality for $e^{-t}$ under this probability, and
let the upper endpoint tend to one. We obtain
\[
 b\ge \frac{\rho}{2(\rho+5)} e^{-1/\sqrt6}.
\]
Approximation proves the result for all lists. Since
$2e^{1/\sqrt6}<31/10$, it gives
$\rho\le 15.5b/(1-3.1b)\le16b$ for $0\le b\le1/100$.
\hfill$\square$

\section{Geometric stability in total degree \texorpdfstring{$n$}{n}}\label{sec:geom}

We apply Proposition~\ref{pr:cut} to different partitions into two
lists. First we need a comparison with projections, valid also
when the entries within one list are different. The estimate
and the proof below occur also in Ma's proof of Theorem~2
\cite[Section~5]{Ma}.

\begin{lemma}\label{le:projection}
Let $\mathcal C$ be a list of length $k$, $1\le k<n$, with
$V_k(\mathcal C)>0$. For $H\in\Gr(n,k)$ let $P_H\mathcal C$
denote the list of projected sets. Then
\begin{equation}\label{eq:projection}
 1-\frac{V_k(P_H\mathcal C)}{V_k(\mathcal C)}
 \le \tr(P_{H^\perp}A(\mathcal C)) .
\end{equation}
\end{lemma}

\begin{proof}
First assume full-dimensional polytopes. Write $P$ for their
Minkowski combination with independent positive coefficients
and use the weights in Lemma~\ref{le:tensor}. For $0<s\le1$
put $T=P_H+sP_{H^\perp}$. For a $k$-face $F$ of direction $E$
write $J$ for the volume factor of $T$ on $E$.
The transformed normal cone is the image of $N_F$ by
$sT^{-*}=sP_H+P_{H^\perp}$. This contraction has Jacobian
$s^{n-k}J/\det T=J$ on $E^\perp$, by the complementary minor
identity used in \eqref{eq:angleidentity}. Its image of the portion
of $N_F$ in the unit ball still lies in the unit ball. Thus
$\gamma(TF,TP)\ge J\gamma(F,P)$ and coefficient extraction in \eqref{eq:face} gives
\[
 V_k(T\mathcal C)\ge\sum_F w(F)\gamma(F,P)J^2 .
\]
As $s\downarrow0$, $J^2$ tends to $\prod_a s_a^2$, where $s_a$
are the singular values of $P_H|_E$. Since
$1-\prod_a s_a^2\le\sum_a(1-s_a^2)=\tr(P_{H^\perp}P_E)$,
\eqref{eq:mean} proves the assertion. Continuity gives the general case.
\end{proof}

\subsection*{Projections for complementary sets of indices}
In the notation of Theorem~\ref{th:mixedstab} suppose $\Delta\le1/100$.
For any nonempty proper subset $S\subset\{1,\ldots,m\}$ let
$\mathcal C_S$ be the concatenation of the lists $\mathcal K_i$ for $i\in S$.
Set
\[
 k_S=\sum_{i\in S}\alpha_i,\qquad
 b_S=\frac{k_S!\,V_{k_S}(\mathcal C_S)}
                {\prod_{i\in S}\big(\alpha_i! V_{\alpha_i}(\mathcal K_i)\big)} .
\]
Use the complementary lists $\mathcal C_S,\mathcal C_{S^c}$
in Proposition~\ref{pr:cut}. Indeed, by Theorem~\ref{th:groups}
the two factors $b_S,b_{S^c}$ are at most one, with a singleton
factor equal to one, and $1-\Delta\le b_S b_{S^c}$. Thus they are
positive and each is at least $1-\Delta$. The deficit in that
proposition is $1-(1-\Delta)/(b_S b_{S^c})\le\Delta$, so
\begin{equation}\label{eq:cuts}
 \tr\big(A(\mathcal C_S)A(\mathcal C_{S^c})\big)\le16\Delta .
\end{equation}

Take $H$ spanned by orthonormal eigenvectors for the largest $k_S$
eigenvalues of $A(\mathcal C_S)$ and put
\[
 a=16\Delta,\qquad
 x=\tr(P_{H^\perp}A(\mathcal C_S)),\qquad
 y'=\tr(P_H A(\mathcal C_{S^c})).
\]
We claim that
\begin{equation}\label{eq:loss}
       x\le a,\qquad y'\le a,\qquad x+y'\le a/(1-2a).
\end{equation}
Indeed, $x$ is the minimum of $\tr(A(\mathcal C_S)T)$ over positive
contractions $T$ of trace $n-k_S$. In the eigenbasis this follows by
assigning the diagonal weights of $T$, in $[0,1]$ with fixed sum,
to the smallest eigenvalues first. Take $T=A(\mathcal C_{S^c})$
and use \eqref{eq:cuts} to obtain $x\le a$.
In the splitting $H\oplus H^\perp$ the first operator is block
diagonal. Its block on $H$ dominates $(1-x)I_H$, since the sum
of the deficits of its eigenvalues from one is $x$. Likewise the
compression of the second operator to $H^\perp$ dominates
$(1-y')I_{H^\perp}$. Taking traces of the products of corresponding
diagonal blocks in \eqref{eq:cuts} gives
\[
 a\ge (1-x)y'+(1-y')x,\qquad
 y'\le (a-x)/(1-2x)\le a,
\]
where $a\le16/100<1/2$. Now $2xy'\le2a(x+y')$ gives the last bound
in \eqref{eq:loss}.

For each $i$ we now \emph{fix} $L_i$ by this rule for $S=\{i\}$.
Write $A_i=A(\mathcal K_i)$. Thus
\begin{equation}\label{eq:each}
 \varepsilon_i:=\tr(P_{L_i^\perp} A_i)\le16\Delta,\qquad
 A_i\ge(1-16\Delta)P_{L_i}.
\end{equation}
The planes $H$ for larger sets of indices will be used to estimate
the bracket of these same $L_i$.

\subsection*{Distances to the selected planes}
There is a difficulty with using projection volumes alone to estimate
distances. A tilt through a small angle can move an endpoint of a
long segment by an arbitrarily large distance. The next lemma uses
an oblique projection to control the component of each difference
vector perpendicular to the selected space.

\begin{lemma}\label{le:shear}
Let $\mathcal C=(C_1,\ldots,C_k)$, $1\le k<n$, with
$V_k(\mathcal C)>0$, and put $A=A(\mathcal C)$. For every unit vector $v$,
\begin{equation}\label{eq:shear}
 \|(I-A)v\|\,V_k(\mathcal C)\le V_k(P_{v^\perp}\mathcal C).
\end{equation}
In particular, for $z\in C_j-C_j$,
\[
 \|(I-A)z\|\,V_k(\mathcal C)\le (k+1)V_{k+1}(\mathcal C,C_j).
\]
\end{lemma}

\begin{proof}
Assume $(I-A)v\ne0$, set $e=(I-A)v/\|(I-A)v\|$ and
$\beta=\langle e,v\rangle>0$ by positivity. Consider
$R_t=I+t\,v\otimes e$, where $(v\otimes e)x=\langle x,e\rangle v$.
We first show that $g(t)=V_k(R_t\mathcal C)$ is convex on $\R$.
By the Cauchy--Kubota formula \cite[Ch.~5]{Sch}, applied to a Minkowski combination
and then polarized, it suffices to prove convexity of
$V_k(P_H R_t\mathcal C)$ for each $H\in\Gr(n,k)$.

If $P_Hv=0$ the projections are fixed. Otherwise take an orthonormal
basis $h_1,\ldots,h_k$ of $H$ with $h_1=P_Hv/\|P_Hv\|$. Choose
a unit vector $h_0\in H^\perp$ such that $U=H+\R h_0$ contains $e$.
The rows of the map $P_H R_t$ in the chosen basis are
$h_1+t\|P_Hv\|e,h_2,\ldots,h_k$. Subtracting multiples of the last
$k-1$ rows from the first preserves mixed volume in $H$. This
leaves $a(t)h_1+b(t)h_0$ as first row, with $a,b$ affine in $t$.
Put $w(t)=a(t)h_0-b(t)h_1$. For $w(t)\ne0$ the new map first
projects onto $U\cap w(t)^\perp$ and then multiplies $k$-volume
by $\|w(t)\|$. Thus
\[
 V_k(P_H R_t\mathcal C)
 =\tfrac12\int_{S^{n-1}\cap U}|\langle w(t),u\rangle|\,
          S_U(P_U\mathcal C;\mathrm du),
\]
where $S_U$ is the mixed area measure in $U$. Indeed, apply the
subspace formula \cite[Theorem~5.3.1]{Sch} to the segment
$[-w(t),w(t)]$ and $P_U\mathcal C$, and evaluate the same mixed
volume by the support function of the segment. When $w(t)=0$
both sides vanish. The integral is convex in $t$.

The argument of \eqref{eq:rankone} gives
$g'(0)=V_k(\mathcal C)\langle Av,e\rangle$. Indeed
$\det R_t=1+t\beta$ and the derivative of $h_{R_t^{-1}B}(u)$
at zero is $-\langle u,v\rangle\langle u,e\rangle$ for a unit $u$.
The supporting line at zero therefore gives
\[
 g(-1/\beta)\ge g(0)-g'(0)/\beta
 =V_k(\mathcal C)\|(I-A)v\|/\beta .
\]
The map $R_{-1/\beta}$ kills $v$. On $v^\perp$ its squared norm
at $w$ is $\|w\|^2+\langle e,w\rangle^2/\beta^2$. Thus on
$v^\perp$ it acts, up to an isometry, as a stretch of factor
$1/\beta$ in one direction, with the other directions fixed.
Such a stretch increases the mixed intrinsic volume by a factor
at most $1/\beta$, by covariance of mixed volumes and containment
of the inverse image of $B$ in $B$. This proves \eqref{eq:shear}.

For $z\ne0$ multiply \eqref{eq:shear} with $v=z/\|z\|$ by
$\|z\|$. The subspace formula gives
$\|z\|V_k(P_{v^\perp}\mathcal C)=(k+1)V_{k+1}(\mathcal C,[0,z])$.
If $z\in C_j-C_j$, a translate of $[0,z]$ lies in $C_j$.
Monotonicity proves the second assertion.
\end{proof}

We next compare the effect of adjoining a $k$-dimensional unit
ball to a list of length $k-1$ with the mixed intrinsic volume of that list. Write $B_E=P_EB$ for the unit ball of $E$.

\begin{lemma}\label{le:balllower}
For $1\le k<n$, $E\in\Gr(n,k)$ and every list $\mathcal D$
of length $k-1$,
\begin{equation}\label{eq:balllower}
 k V_k(\mathcal D,B_E)\ge 2 V_{k-1}(\mathcal D).
\end{equation}
The constant is attained if all entries lie in $E$.
\end{lemma}

\begin{proof}
If all entries lie in $E$, use the mixed volume formula in $E$
for $V_{k-1}$, with $\kappa_1=2$. This includes $k=1$.
For $k\ge2$ it suffices by approximation to consider
full-dimensional polytopes. Write $q=n-k$ and take $(F,x)$
from \eqref{eq:fanlaw} for $\mathcal D$. Then $N=E_F^\perp$
has dimension $q+1$.

We record the distribution of $x/\|x\|$. By polar coordinates
it is independent of $\|x\|$ and has law $\mu_{\mathcal D}$
from \eqref{eq:tensor}. To check the second assertion let
$P=\sum_{i=1}^{k-1}\lambda_i D_i$ with $\lambda_i>0$.
The part of the boundary of $P+sB$, $s>0$, with nearest point
in the relative interior of $F$ consists of points $y+su$ with
$y$ in this relative interior and $u\in N_F\cap S^{n-1}$.
The outer normal is $u$, and the two factors vary in orthogonal
spaces. For a face of dimension $k-1$ the area element therefore
has factor $s^q$. All other face dimensions give different powers
of $s$. Comparing the coefficients of
$s^q\lambda_1\cdots\lambda_{k-1}$ in the surface area measure
of $P+sB$ and cancelling $(k-1)!$ gives
\[
 \binom{n-1}{k-1} S(\mathcal D,B[q];\cdot)
 =\sum_F w(F)\,\mathcal H^q\!\restriction (N_F\cap S^{n-1}),
\]
where $\mathcal H^q$ denotes $q$-dimensional Hausdorff measure.
Normalizing to total mass one yields exactly the angular law in
\eqref{eq:fanlaw}.

Set $X=\|P_E x\|$ and $M(t)=\E e^{-tX^2/2}$ for $t\ge0$. Apply
\eqref{eq:flux} to the field
$x\mapsto P_E x\exp(-\|x\|^2/2-t\|P_E x\|^2/2)$ and extract the
same coefficient in the $\lambda_i$. Since
$\dim(E\cap N)\ge1$ and $x\in N$, we get
\begin{align*}
 0&=\E\big[(\tr(P_N P_E)-X^2-t\|P_N P_E x\|^2)e^{-tX^2/2}\big]\\
  &\ge M(t)+2(1+t)M'(t).
\end{align*}
Differentiation under the expectation is justified by
$X^2\le\|x\|^2$ and Gaussian integrability. Hence
$\sqrt{1+t}\,M(t)$ is nonincreasing, and
$M(t)\le(1+t)^{-1/2}=\E e^{-tZ^2/2}$ for a standard normal
variable $Z$. Integrate $1-M(t)$ against $t^{-3/2}\dd t$ on
$(0,\infty)$. For $a\ge0$ the integral of
$(1-e^{-ta^2/2})t^{-3/2}$ is a finite positive constant times $a$,
by scaling. Tonelli's theorem gives $\E X\ge\E|Z|=\sqrt{2/\pi}$.

The radial law is that of the norm of a standard Gaussian vector
in $\R^{q+1}$. Radial integration gives
$\E\|x\|=(q+1)\kappa_{q+1}/(\sqrt{2\pi}\,\kappa_q)$. Thus
\[
 \frac{V(\mathcal D,B_E,B[q])}{V(\mathcal D,B[q+1])}
  =\int_{S^{n-1}}\|P_Eu\|\dd\mu_{\mathcal D}(u)
  =\frac{\E X}{\E\|x\|}
  \ge \frac{2\kappa_q}{(q+1)\kappa_{q+1}} .
\]
Converting both mixed volumes to mixed intrinsic volumes gives
\eqref{eq:balllower}.
\end{proof}

For repeated entries we relate the intrinsic volumes to the
radius of an inscribed $k$-ball. Write $S(C)$ for boundary area in
the affine hull of a full $k$-dimensional set $C$, with $S(C)=2$
for an interval.

\begin{lemma}\label{le:lift}
If $E\in\Gr(n,k)$ and $C=P_E K$ has positive $k$-volume, then
$|C|_k/S(C)\le r_k(K)$.
\end{lemma}
\begin{proof}
For a full-dimensional polytope $D\subset C$ in $E$, let $a_j$,
$y_j$, $\nu_j$ be the areas, centroids and outer unit normals
of its facets. Choose $x_j\in K$ with $P_Ex_j=y_j$. By the
divergence theorem,
$\sum_j a_j\nu_j=0$ and $\sum_j a_j y_j\otimes\nu_j=|D|_k I_E$.
The affine map on $E$ given by
\[
 b(w)=\frac{1}{S(D)}\sum_j a_j(1+\langle\nu_j,w\rangle)x_j
\]
takes the unit ball of $E$ into $K$ by convexity. Further,
$P_E(b(w)-b(0))=|D|_k w/S(D)$. All singular values of the
linear part are therefore at least $|D|_k/S(D)$, so the image
ellipsoid contains a $k$-ball of that radius. Use inscribed
polytopes converging to $C$ and continuity of volume and boundary area.
\end{proof}

\begin{proposition}\label{pr:tube}
Let $1\le k<n$ and $V_k(\mathcal C)>0$. Let $E$ be spanned by
orthonormal eigenvectors for the largest $k$ eigenvalues of
$A=A(\mathcal C)$, and put $\varepsilon=\tr(P_{E^\perp}A)<1$.
Then for every $j$,
\begin{equation}\label{eq:mixedtube}
 \|P_{E^\perp}z\|\le
 \sqrt{2\pi}\,s_j(\mathcal C)\frac{\sqrt{\varepsilon}}{1-\varepsilon}
 \qquad(z\in C_j-C_j).
\end{equation}
\end{proposition}

\begin{proof}
Fix $j$ and write $K=C_j$, $\mathcal D=\mathcal C^{(j)}$,
$q=n-k$. Use the symmetric bilinear mixed volume form
\[
 W(X,Y)=V(X,Y,\mathcal D,B[q-1]).
\]
We have $W(K,B)>0$. Since $\tr(P_E)=\tr A=k$, formula
\eqref{eq:tensor} gives $q\int\|P_E u\|^2\dd\mu_{\mathcal C}(u)
=\tr(P_E(I-A))=\varepsilon$. Thus by Cauchy--Schwarz,
\[
 \frac{W(K,B_E)}{W(K,B)}
 =\int \|P_Eu\|\dd\mu_{\mathcal C}(u)\le\sqrt{\varepsilon/q}.
\]
On the other hand, Lemma~\ref{le:balllower} gives
\[
 \frac{W(B,B_E)}{W(K,B)}
 =\frac{V_k(\mathcal D,B_E)}{V_k(\mathcal C)}
 \ge\frac{2}{s_j(\mathcal C)} .
\]

The required form of Fenchel's inequality is
\[
 W(K,K)W(B,B_E)\le2W(K,B)W(K,B_E).
\]
Indeed, for $t>0$ the Alexandrov--Fenchel inequality gives
\[
 2tW(K,K)W(B,B_E)
 \le W(K,K)W(B+tB_E,B+tB_E)
 \le (W(K,B)+tW(K,B_E))^2.
\]
Divide by $2t$ and take $t=W(K,B)/W(K,B_E)$ when $W(K,B_E)>0$,
or let $t\to\infty$ when it vanishes. Together these estimates give
\[
 \frac{W(K,K)}{W(K,B)}
 \le s_j(\mathcal C)\sqrt{\varepsilon/q}.
\]
By the normalization of intrinsic volumes,
\[
 \frac{(k+1)V_{k+1}(\mathcal C,K)}{V_k(\mathcal C)}
 =\frac{q\kappa_q}{\kappa_{q-1}}\frac{W(K,K)}{W(K,B)} .
\]
Log convexity of the gamma function gives
$\sqrt q\,\kappa_q/\kappa_{q-1}\le\sqrt{2\pi}$, by applying it
at the midpoint of $q/2$ and $1+q/2$.
Since $E^\perp$ is invariant under $I-A$ and the eigenvalues
of $A$ there are at most $\varepsilon$,
$(1-\varepsilon)\|P_{E^\perp}z\|\le\|(I-A)z\|$.
Combine these estimates with Lemma~\ref{le:shear}.
\end{proof}

There is also a useful bound in terms of $d_j=\operatorname{diam} C_j$.
In the notation of the proof, $P_E C_j$ lies in a translate of
$d_j B_E$. By projection monotonicity, inclusion and
Lemma~\ref{le:projection},
\[
 V_k(\mathcal D,B_E)\ge V_k(P_E\mathcal D,B_E)
 \ge \frac{V_k(P_E\mathcal C)}{d_j}
 \ge \frac{1-\varepsilon}{d_j}\,V_k(\mathcal C).
\]
Thus we can replace $2/s_j(\mathcal C)$ in the proof by
$(1-\varepsilon)/d_j$. The same calculation gives
\begin{equation}\label{eq:diameter}
 \|P_{E^\perp}z\|\le
  2\sqrt{2\pi}\,d_j\frac{\sqrt\varepsilon}{(1-\varepsilon)^2}
 \qquad(z\in C_j-C_j).
\end{equation}

\begin{corollary}\label{co:singletube}
For $\mathcal C=K[k]$ with $\dim K\ge k$ and $E,\varepsilon$
as in Proposition~\ref{pr:tube},
\begin{equation}\label{eq:singletube}
 \|P_{E^\perp}z\|\le
 2\sqrt{2\pi}\,k\,r_k(K)\frac{\sqrt{\varepsilon}}{(1-\varepsilon)^2}
 \qquad(z\in K-K).
\end{equation}
\end{corollary}

\begin{proof}
Let $C=P_E K$. By Lemma~\ref{le:projection},
$|C|_k\ge(1-\varepsilon)V_k(K)>0$. Projection monotonicity and
Steiner's formula in $E$ give
$V_{k-1}(K)\ge V_{k-1}(C)=S(C)/2$, also for $k=1$.
By Lemma~\ref{le:lift},
\[
 s_j(K[k])=\frac{kV_k(K)}{V_{k-1}(K)}
 \le\frac{2k|C|_k}{(1-\varepsilon)S(C)}
 \le\frac{2k\,r_k(K)}{1-\varepsilon}.
\]
Substitute this in \eqref{eq:mixedtube}.
\end{proof}

\subsection*{Controlling the bracket independently of the dimension}
Instead of adding the errors of the individual subspaces, we compare
the two parts of every partition. We start by relating loss under a
projection to the scalar products of the relevant directions.

\begin{lemma}\label{le:largeprojection}
Suppose $1\le k<n$, $V_k(\mathcal C)>0$, $A=A(\mathcal C)$, and $P$ is the orthogonal
projection onto a $k$-dimensional invariant space of $A$ such that
$A\ge(1-a)P$ for some $0\le a<1/3$. For any subspace $H$ such
that $V_k(P_H\mathcal C)>0$,
\begin{equation}\label{eq:largelog}
 \frac{1-3a}{2}\,\tr(P_{H^\perp}P)
 \le \log\frac{V_k(\mathcal C)}{V_k(P_H\mathcal C)} .
\end{equation}
\end{lemma}

\begin{proof}
Put $Q=P_{H^\perp}$, $T=QP$, $R=I+T$. In the splitting
$H\oplus H^\perp$ the map $R$ is block triangular with diagonal
blocks $I_H$ and $I_{H^\perp}+QPQ|_{H^\perp}$. In particular
$P_H R^{-1}=P_H$. Thus projection monotonicity from Section~\ref{sec:equality}
and covariance give, with $q=n-k$,
\[
 \frac{V_k(P_H\mathcal C)}{V_k(\mathcal C)}
 \le \frac{V_k(R^{-1}\mathcal C)}{V_k(\mathcal C)}
 =\frac{1}{\det R}\frac{V(\mathcal C,RB[q])}{V(\mathcal C,B[q])}.
\]
For a unit vector $u$,
$h_{RB}(u)\le1+\langle Tu,u\rangle+\frac12\langle TT^*u,u\rangle$
by the tangent bound for the square root. Taking logarithms and
using \eqref{eq:AFtangent}, $\log x\le x-1$ and \eqref{eq:tensor},
we obtain
\[
 \log\frac{V_k(P_H\mathcal C)}{V_k(\mathcal C)}
 \le-\log\det R+\tr((I-A)T)+\tfrac12\tr((I-A)TT^*).
\]
Since $\log(1+s)\ge s-s^2/2$ for $s\ge0$, the block form gives
$\log\det R\ge\tr(QP)-\tfrac12\tr(PQPQ)$.
Write $w=\tr(QP)$. We have $TT^*=QPQ$, and $A$ commutes with $P$.
Consequently
\begin{align*}
 \log\frac{V_k(P_H\mathcal C)}{V_k(\mathcal C)}
 &\le -\tr(APQ)+\tfrac12 w+\tfrac12\tr((P-A)QPQ)\\
 &\le -(1-a)w+\tfrac12 w+\tfrac12 aw .
\end{align*}
In the last line use $AP\ge(1-a)P$ and $P-A\le aP\le aI$.
This proves \eqref{eq:largelog}.
\end{proof}

\begin{proof}[Proof of Theorems~\ref{th:stability} and~\ref{th:mixedstab}]
For repeated entries the deficits $\delta$ and $\Delta$ agree.
When $\Delta\le1/100$ use the spaces in \eqref{eq:each}.
Proposition~\ref{pr:tube} proves the first distance estimate of
Theorem~\ref{th:mixedstab}, since $4\sqrt{2\pi}/(1-16/100)<12$.
For repeated entries and $\delta\le4/625$, \eqref{eq:singletube}
gives \eqref{eq:tube}, since
$8\sqrt{2\pi}/(1-64/625)^2<25$.

For $\delta>4/625$ the bracket estimate is automatic. We show
that every compact convex set $K$ with $\dim K\ge k$ admits a
$k$-plane $E$ with
$\|P_{E^\perp}z\|\le2k\,r_k(K)$ for $z\in K-K$.
Choose $z_1,\ldots,z_k$ in $K-K$ maximizing the volume of their
parallelepiped and let $E$ be their span. Write $h_i$ for the
distance of $z_i$ to the span of the other vectors and $h=\min_i h_i$.
Replacing $z_i$ by $z$ shows that $\|P_{E^\perp}z\|\le h_i$
for each $i$, by comparison of heights over the same base.
The dual basis in $E$ has vector lengths $1/h_i$. Expanding
any unit $v\in E$ in this basis gives
$\sum_i|\langle v,z_i\rangle|\ge h$. By averaging $k$ segments
in $K$ with differences $z_i$, we see that $K$ contains a
translate of $(2k)^{-1}\sum_i[-z_i,z_i]$. Its support function
in each unit direction of $E$ is at least $h/(2k)$. Thus
$2k\,r_k(K)\ge h$. This proves \eqref{eq:tube} in the remaining
range because $25\sqrt\delta>2$.

\smallskip\noindent
\emph{Projections of the two parts of a partition.}
For $\Delta\le1/100$ we return to the spaces $L_i$ in
\eqref{eq:each}, also when the entries are repeated.
Let $U$ be the square matrix formed by concatenating orthonormal
bases of the $L_i$. Write $U_S$ for the columns belonging to $S$
and $U_i$ for the columns of the $i$th group.
Fix a nonempty proper subset $S$ and take $H,x,y',a$ as in
\eqref{eq:loss}. By Theorem~\ref{th:groups} for the projected
lists (or the identity for a singleton), followed by
Lemma~\ref{le:projection},
\begin{equation}\label{eq:subproduct}
 \prod_{i\in S}\frac{V_{\alpha_i}(P_H\mathcal K_i)}
                     {V_{\alpha_i}(\mathcal K_i)}
 \ge b_S\,\frac{V_{k_S}(P_H\mathcal C_S)}{V_{k_S}(\mathcal C_S)}
 \ge b_S(1-x).
\end{equation}
For $S^c$ projected onto $H^\perp$ the lower bound is
$b_{S^c}(1-y')$. Each product is positive.

\smallskip\noindent
\emph{The bracket.}
Here it suffices to consider $\Delta\le1/768$, so $a\le1/48$. Using
$b_S b_{S^c}\ge1-\Delta$, apply Lemma~\ref{le:largeprojection}
to each factor and add. We obtain
\begin{align}
 &\sum_{i\in S}\tr(P_{H^\perp}P_{L_i})+
   \sum_{i\in S^c}\tr(P_H P_{L_i})\notag\\
 &\quad\le \frac{2}{1-3a}
 \left(\frac{\Delta}{1-\Delta}+\frac{x+y'}{1-\max(x,y')}\right)
 \le 44\Delta. \label{eq:twoerrors}
\end{align}
Indeed $-\log(1-z)\le z/(1-z)$ for $0\le z<1$ and
$\max(x,y')\le1/48$, $x+y'\le(24/23)16\Delta$ by \eqref{eq:loss}.

Split the identity in $U_S^*U_{S^c}$ as $P_H+P_{H^\perp}$.
Writing $\|\cdot\|_{\rm op}$ for operator norm, we get
\begin{align*}
 \|U_S^*U_{S^c}\|_{\rm HS}^2
 &\le2\|U\|_{\rm op}^2
 \big(\|P_{H^\perp}U_S\|_{\rm HS}^2+\|P_H U_{S^c}\|_{\rm HS}^2\big)\\
 &\le88\Delta\,\|U\|_{\rm op}^2 .
\end{align*}
The last bound holds also for the empty and full sets. Include each
index in $S$ independently with probability $1/2$. Each ordered pair
of distinct indices belongs to $S\times S^c$ with probability $1/4$.
Since the diagonal blocks of $U^*U-I$ vanish, $y=\|U^*U-I\|_{\rm HS}$
satisfies
\[
 \tfrac14 y^2=\E\|U_S^*U_{S^c}\|_{\rm HS}^2
 \le88\Delta(1+y).
\]
Thus $y<1$, since $y^2/(1+y)$ is increasing for $y\ge0$ and
$352/768<1/2$. In particular,
\begin{equation}\label{eq:fullgram}
       \|U^*U-I\|_{\rm HS}^2\le704\Delta\qquad(\Delta\le1/768).
\end{equation}
Write the eigenvalues of $U^*U$ as $1+b_j$. Then
$\sum b_j=0$ and $\sum b_j^2=y^2$. Expanding the logarithm and
using $\sum_j|b_j|^p\le y^p$ for $p\ge2$ gives
\[
 \log\det(U^*U)\ge-\sum_{p\ge2}y^p/p=\log(1-y)+y .
\]
Hence $\det(U^*U)\ge(1-y)e^y\ge1-y^2$ and
$1-|\det U|\le y^2\le704\Delta$. This proves the claimed bracket
bounds, including the trivial range $\Delta>1/768$.

\smallskip\noindent
\emph{Orthogonal spaces.}
Assume again that $\Delta\le1/100$. We estimate the change in
each group of columns separately. For $S=\{i\}$ we have $H=L_i$.
The product for $S^c$ projected onto $L_i^\perp$ is at least
$(1-\Delta)(1-a)$ by \eqref{eq:subproduct} and \eqref{eq:loss}.
Apply \eqref{eq:largelog} to its factors alone. We get
\begin{align}
 \sum_{j\ne i}\tr(P_{L_i}P_{L_j})
 &\le\frac{2}{1-3a}
       \left(\frac{\Delta}{1-\Delta}+\frac{a}{1-a}\right)\notag\\
 &\le \frac{2}{0.52}\left(\frac1{0.99}+\frac{16}{0.84}\right)\Delta
 \le78\Delta .\label{eq:onegram}
\end{align}
As in \cite[Section~5]{Ma}, write $U=QX$ with $Q$ orthogonal and
$X=(U^*U)^{1/2}$. Indeed a singular value decomposition $U=V\Sigma W^*$
gives $Q=VW^*$, also when $U$ is singular. Let $E_i$ be the inclusion
of the $i$th coordinate block and put $Q_i=QE_i$, $H_i=Q_i\R^{\alpha_i}$.
Since $(s-1)^2\le(s^2-1)^2$ for $s\ge0$, diagonalizing $X$ gives
\begin{align*}
 \|U_i-Q_i\|_{\rm HS}^2
 &=\|(X-I)E_i\|_{\rm HS}^2
 \le\|(U^*U-I)E_i\|_{\rm HS}^2\\
 &=\sum_{j\ne i}\|U_j^*U_i\|_{\rm HS}^2
 =\sum_{j\ne i}\tr(P_{L_i}P_{L_j})\le78\Delta .
\end{align*}
For $z=x-y$ with $x,y\in K_{ij}$ use the coordinates of $P_{L_i}z$
in the basis $U_i$ to form a vector in $H_i$ with the same coordinates
in $Q_i$. It follows that
\[
 \|P_{H_i^\perp}z\|\le\|P_{L_i^\perp}z\|+
                         \sqrt{78\Delta}\,\|z\|.
\]
We have $\|z\|\le\operatorname{diam}K_{ij}\le V_1(K_{ij})$ by
monotonicity on segments. Use the first assertion of
Theorem~\ref{th:mixedstab} and $s_j(\mathcal K_i)\le V_1(K_{ij})$,
or use \eqref{eq:diameter} with \eqref{eq:each}. The coefficients
in the two estimates are at most $12+\sqrt{78}<21$ and
$8\sqrt{2\pi}/(0.84)^2+\sqrt{78}<38$, respectively.

Since $A_i$ leaves $L_i$ invariant and $A_i\le I$,
Lemma~\ref{le:projection} gives
\begin{align*}
 \eta_i&\le\tr(P_{H_i^\perp}A_i)
 \le\tr(P_{H_i^\perp}P_{L_i})+\tr(P_{L_i^\perp}A_i)\\
 &=\|P_{H_i^\perp}(U_i-Q_i)\|_{\rm HS}^2+\varepsilon_i
 \le94\Delta .
\end{align*}
For $\Delta\le1/768$ we may also sum before estimating, since
$\|U-Q\|_{\rm HS}^2\le\|U^*U-I\|_{\rm HS}^2\le704\Delta$ by
the bracket argument. This gives $\sum_i\eta_i\le(704+16m)\Delta$.
Finally, for $\Delta>1/100$ any orthogonal decomposition of the
prescribed dimensions suffices in \eqref{eq:orthodist} and
\eqref{eq:projectall}, since $\eta_i\le1$ and $21\sqrt\Delta>1$.
\end{proof}

\subsection*{A projection bound in terms of the overlap}

There is a second way to estimate the sum of the projection losses.
It can be useful when the operators $A_i=A(\mathcal K_i)$ are known.
Recall that $D=\sum_{i\ne j}\tr(A_iA_j)$ counts ordered pairs.
Before estimating $D$ in terms of $\Delta$, the proof of
\cite[Theorem~2]{Ma} gives an orthogonal decomposition into
$\alpha_i$-planes $H_i$ for which
$\sum_i\tr(P_{H_i^\perp}A_i)\le4D$. By sampling subspaces spanned
by eigenvectors of $A_i$ we obtain, for a possibly different
orthogonal decomposition,
\begin{equation}\label{eq:spectralround}
        \sum_i\eta_i\le\sum_i\tr(P_{H_i^\perp}A_i)\le2D .
\end{equation}
Here $\eta_i$ refers to projection onto these new spaces. The
first inequality is Lemma~\ref{le:projection}.

To prove the second, independently choose orthogonal projections
$R_i$ of rank $\alpha_i$ commuting with $A_i$ and satisfying
$\E R_i=A_i$. Indeed, the eigenvalues of $A_i$ lie in $[0,1]$
and sum to $\alpha_i$. Such a vector is a convex combination of
zero-one vectors with the same sum. If it has fractional coordinates,
there are at least two. Increase one and decrease the other by the
same amount until a coordinate reaches an endpoint. Do the same in
the opposite direction. The original vector lies on the segment
between the resulting vectors, and induction on the number of
fractional coordinates proves the assertion. Use this convex
combination as a distribution on subsets of an eigenbasis.

Write $R_i=U_iU_i^*$, where $U_i$ has orthonormal columns. Concatenate the
$U_i$ into a square matrix $U$. As above choose an orthogonal polar
factor $Q$ with column blocks $Q_i$ and put $H_i=\operatorname{ran}Q_i$.
Since $R_i$ commutes with $A_i$ and $0\le A_i\le I$,
\[
 A_i=R_i A_i R_i+(I-R_i)A_i(I-R_i)
       \le R_i+(I-R_i)A_i(I-R_i).
\]
Consequently
\begin{align*}
 \sum_i\tr(P_{H_i^\perp}A_i)
 &\le\sum_i\tr((I-R_i)A_i)+\sum_i\|P_{H_i^\perp}U_i\|_{\rm HS}^2\\
 &\le\sum_i\tr((I-R_i)A_i)+\|U-Q\|_{\rm HS}^2\\
 &\le\sum_i\tr((I-R_i)A_i)+\sum_{i\ne j}\tr(R_i R_j).
\end{align*}
The last step uses $\|U-Q\|_{\rm HS}^2\le\|U^*U-I\|_{\rm HS}^2$.
The expectation of the last sum is $D$ by independence. For the
first sum the expectation is
\[
 n-\sum_i\tr(A_i^2)
 =D+n-\tr\big((\textstyle\sum_i A_i)^2\big)\le D,
\]
since $\tr(\sum_i A_i)=n$ and the sum of the squares of its
eigenvalues is at least $n$. Some choice therefore gives
\eqref{eq:spectralround}. The use of invariant subspaces avoids
the factor two from estimating the squared norm of a sum in Ma's
argument. This proof controls the sum. The estimates for each
individual set in Theorem~\ref{th:mixedstab} use the comparisons
with complementary lists.

\subsection*{Stability for the volume of a Minkowski sum}

In Theorem~\ref{th:mixedstab} the multiplicities were prescribed.
Here we have to choose them. A small relative deficit for the volume
of the sum guarantees a small relative deficit for some coefficient.
By itself this says little. For instance, if $K_i$ has interior,
the coefficient of $t_i^n$ attains its upper bound whatever the
other sets may be. We shall find a coefficient close to its upper
bound for which the sets occurring with positive multiplicity
account for almost the entire first intrinsic volume of the sum.

\begin{samepage}
\begin{theorem}\label{th:cartesian-volume}
Let $n,m\ge2$ and let $K_1,\ldots,K_m$ be nonempty compact convex
sets in $\R^n$. Put $P=K_1\times\cdots\times K_m$,
$S=K_1+\cdots+K_m$ and suppose $V_n(P)>0$. Set
\[
           \delta_n=1-\frac{|S|_n}{V_n(P)},\qquad
           W=V_1(P)=\sum_i V_1(K_i).
\]
There is an orthogonal decomposition $\R^n=H_1\oplus\cdots\oplus H_m$,
with zero subspaces allowed, such that
\begin{equation}\label{eq:cartvol}
     \sum_{i=1}^m\operatorname{diam}(P_{H_i^\perp}K_i)
             \le 64\sqrt{\delta_n}\,W .
\end{equation}
The exponent $1/2$ is optimal even for two planar segments.
\end{theorem}
\end{samepage}

For $x_i\in K_i$, the Hausdorff distance from $K_i$ to
$x_i+P_{H_i}(K_i-x_i)$ is bounded by the $i$th summand in
\eqref{eq:cartvol}. This follows by pairing each point with its
projection. The proof gives the following additional information
about the same subspaces. Put $\alpha_i=\dim H_i$. Then
\begin{equation}\label{eq:cartselect}
 \sum_{i:\,\alpha_i=0} V_1(K_i)\le64\sqrt{\delta_n}\,W,\qquad
 \prod_i V_{\alpha_i}(K_i)>0,\qquad
 \varepsilon_\alpha\le10\delta_n ,
\end{equation}
where $\varepsilon_\alpha$ is the relative deficit of the coefficient
of $\prod_i t_i^{\alpha_i}$ in $|\sum_i t_iK_i|_n$.
For each $\alpha_i>0$, \eqref{eq:orthodist} and \eqref{eq:projectall}
hold for $H_i$ with $\Delta=\varepsilon_\alpha$ and $\alpha_i$ copies
of $K_i$. In particular, projection onto $H_i$ decreases
$V_{\alpha_i}(K_i)$ by at most the fraction $1000\delta_n$.

\begin{proof}
Normalize by a common dilation so that $W=1$ and put $s_i=V_1(K_i)$.
For each vector $\alpha$ of nonnegative integers of sum $n$ write
\[
 w_\alpha=\prod_i V_{\alpha_i}(K_i),\qquad
 p_\alpha=\frac{w_\alpha}{V_n(P)},\qquad
 I_\alpha=\{i:\alpha_i>0\},\qquad
 \omega_\alpha=\sum_{j\notin I_\alpha}s_j .
\]
Let $c_\alpha$ be the coefficient of $\prod_i t_i^{\alpha_i}$ in
$|\sum_i t_iK_i|_n$. Theorem~\ref{th:main} gives
$0\le c_\alpha\le w_\alpha$, with equality on the right if only
one index is positive. We henceforth sum only over vectors of
positive weight and put $\varepsilon_\alpha=1-c_\alpha/w_\alpha$.
The product formula and the volume expansion give
\begin{equation}\label{eq:cartaverage}
        \sum_\alpha p_\alpha=1,\qquad
        \sum_\alpha p_\alpha\varepsilon_\alpha=\delta_n .
\end{equation}

If $|I_\alpha|\ge2$, apply Theorem~\ref{th:mixedstab} to the
groups of $\alpha_i$ copies of $K_i$ for $i\in I_\alpha$. Its
deficit $\Delta$ is precisely $\varepsilon_\alpha$. If $I_\alpha$
is a singleton, take $\R^n$ for its only member. In either case
assign the zero space to every index outside $I_\alpha$.
By \eqref{eq:orthodist}, $\sum_i s_i=1$ and
$\operatorname{diam}K_j\le s_j$ the left side of \eqref{eq:cartvol}
is at most
\begin{equation}\label{eq:cartcost}
             21\sqrt{\varepsilon_\alpha}+\omega_\alpha .
\end{equation}
The first term has mean at most $21\sqrt{\delta_n}$ by
\eqref{eq:cartaverage} and Cauchy--Schwarz. To estimate the
second we replace one argument by an omitted set.

\smallskip\noindent
\emph{One positive index.}
Let $\alpha=ne_i$, with $e_i$ the $i$th coordinate vector in $\R^m$.
For $j\ne i$ with $s_j>0$ put $\beta=(n-1)e_i+e_j$. Then
\[
 p_\alpha s_j=p_\beta\frac{V_n(K_i)}{V_{n-1}(K_i)}
             \le21p_\beta s_i\sqrt{\varepsilon_\beta}.
\]
Indeed, every width of $K_i$ is at least the displayed ratio.
Integrate along lines perpendicular to a hyperplane and use that
the volume of the projection onto it is at most $V_{n-1}(K_i)$.
For the hyperplane assigned to $K_i$ by \eqref{eq:orthodist} for
$\beta$, the width is at most $21s_i\sqrt{\varepsilon_\beta}$.

Let $q=\sum_{|I_\alpha|\ge2}p_\alpha$ be the probability that
at least two indices are positive. Each $\beta$ just obtained
has two positive indices. For fixed $\beta$ the possible $i$ have
total $s_i$ at most one, also when $n=2$, and $j$ is determined
by $i$. Summing and applying Cauchy--Schwarz gives
\begin{equation}\label{eq:cartone}
 \sum_{|I_\alpha|=1}p_\alpha\omega_\alpha
 \le21\sum_{|I_\beta|=2}p_\beta\sqrt{\varepsilon_\beta}
 \le21\sqrt{q\delta_n}.
\end{equation}

\smallskip\noindent
\emph{At least two positive indices.}
We use the auxiliary spaces from the proof of
Theorem~\ref{th:mixedstab}, before orthogonalization.
For $1\le a<n$ with $a\le\dim K_i$, let $L_i(a)$ be spanned by
orthonormal eigenvectors for the $a$ largest eigenvalues of
$A(K_i[a])$. Fix the choice in case of ties. As in \eqref{eq:each},
this choice depends only on the set and its multiplicity. For the
small deficits used in \eqref{eq:fullgram} and \eqref{eq:onegram}
there is even a gap after the $a$th eigenvalue. Indeed,
\eqref{eq:each} bounds the $a$th eigenvalue from below by
$1-16\Delta$ and the sum of the remaining eigenvalues from above
by $16\Delta$.

Write $I=I_\alpha$, $\ell=|I|\ge2$ and $L_i=L_i(\alpha_i)$ for
$i\in I$. Fix $j\notin I$ with $s_j>0$ and a unit vector
$u\in L_j(1)$. Put $t_i=\|P_{L_i}u\|^2$ and $T=\sum_{i\in I}t_i$.
If $\varepsilon_\alpha$ is small, the sum $T$ of the squared
projection lengths of $u$ cannot be small. More precisely,
\begin{equation}\label{eq:cartcover}
                 1\le768\varepsilon_\alpha+2\min\{1,T\}.
\end{equation}
It suffices to consider $\varepsilon_\alpha\le1/768$. Let $U$
be the square matrix obtained by adjoining orthonormal bases of
the $L_i$. By \eqref{eq:fullgram},
$y^2:=\|U^*U-I_n\|_{\rm HS}^2\le704\varepsilon_\alpha$, with
$I_n$ the identity. Since $UU^*$ and $U^*U$ have the same eigenvalues,
$T=\|U^*u\|^2\ge1-y$. Now $2y\le1+y^2$ gives \eqref{eq:cartcover}.

For each $k\in I$ put $\beta(k)=\alpha-e_k+e_j$. The new weight
is positive since $s_j>0$ and lowering $\alpha_k$ preserves
positivity of the corresponding intrinsic volume. The spaces for $i\in I\setminus\{k\}$ are unchanged
and $u$ spans the new space for $j$. We claim that
\[
                 \min\{1,T-t_k\}\le100\varepsilon_{\beta(k)} .
\]
Indeed, for $\beta=\beta(k)$ and $\varepsilon_\beta\le1/100$,
\eqref{eq:onegram} applied to the space for $j$ gives
\[
 T-t_k\le\sum_{i\in I_\beta\setminus\{j\}}
 \tr\big(P_{L_j(1)}P_{L_i(\beta_i)}\big)\le78\varepsilon_\beta .
\]
The sum includes one extra nonnegative term if $\alpha_k>1$. For a larger
deficit the bound for the minimum is immediate. If $T>0$, then
$\min\{1,T-t_k\}\ge(1-t_k/T)\min\{1,T\}$. Summing over $k$
and using \eqref{eq:cartcover} gives, also for $T=0$,
\begin{equation}\label{eq:cartreplace}
  1\le768\varepsilon_\alpha+
                 \frac{200}{\ell-1}\sum_{k\in I}\varepsilon_{\beta(k)} .
\end{equation}

Multiply \eqref{eq:cartreplace} by $p_\alpha s_j$ and sum over
$\alpha$ with $\ell\ge2$ and over the omitted $j$ with $s_j>0$.
The first term on the right contributes at most $768\delta_n$ since
$\omega_\alpha\le1$. For the second,
\begin{equation}\label{eq:cartweights}
 p_\alpha s_j
 =p_{\beta(k)}\frac{V_{\alpha_k}(K_k)}{V_{\alpha_k-1}(K_k)}
 \le p_{\beta(k)}\frac{s_k}{\alpha_k}\le p_{\beta(k)}s_k .
\end{equation}
For $\alpha_k\ge2$ the first inequality is Theorem~\ref{th:main}
applied to $K_k,K_k$ with multiplicities $\alpha_k-1,1$. For
$\alpha_k=1$ it is an identity.

Fix $\beta=\beta(k)$ and put $b=|I_\beta|$. There are at most $b$
choices of $j$, since $\beta_j=1$. For each $j$ the possible $k$
have total $s_k$ at most one, and $j,k$ determine
$\alpha=\beta+e_k-e_j$. Since $b\le\ell+1\le3(\ell-1)$, the
contribution for this $\beta$ is at most
\[
 200p_\beta\varepsilon_\beta
 \sum_{j:\,\beta_j=1}\frac{3}{b}\sum_{k\ne j}s_k
 \le 600p_\beta\varepsilon_\beta .
\]
Thus
\begin{equation}\label{eq:cartmany}
          \sum_{|I_\alpha|\ge2}p_\alpha\omega_\alpha\le1368\delta_n .
\end{equation}

\smallskip\noindent
\emph{Choice of the multiplicities.}
By \eqref{eq:cartone} and \eqref{eq:cartmany} the mean of
\eqref{eq:cartcost} is at most $42\sqrt{\delta_n}+1368\delta_n$.
If $\sqrt{\delta_n}\le1/64$, this is at most $64\sqrt{\delta_n}$ since
$42+1368/64<64$. Choose $\alpha$ for which \eqref{eq:cartcost}
is at most its mean. Then
$\varepsilon_\alpha\le(64/21)^2\delta_n\le10\delta_n$.
If $\sqrt{\delta_n}>1/64$, choose $\alpha$ with
$\varepsilon_\alpha\le\delta_n$ by \eqref{eq:cartaverage}. Both
$\omega_\alpha$ and the left side of \eqref{eq:cartvol} are at
most one. This proves \eqref{eq:cartvol} and \eqref{eq:cartselect}
after undoing the normalization.

Finally take two unit segments in the plane with directions $v,w$
such that $\langle v,w\rangle=\sin\theta$, $0<\theta<\pi/2$.
Then $W=2$ and $\delta_2=1-\cos\theta$. For any orthogonal
$H,J$, subtracting $\langle P_Hv,P_Jw\rangle=0$ gives
$\sin\theta\le\|P_{H^\perp}v\|+\|P_{J^\perp}w\|$. Letting
$\theta\downarrow0$ proves optimality of the exponent.
\end{proof}

\subsection*{Consequences of the volume estimate}

\emph{The addition map.}
At equality, addition is an isometry on $P$. The spaces in
Theorem~\ref{th:cartesian-volume} give a quantitative version.
Since they form an orthogonal decomposition, the map
\[
 J:\R^n\longrightarrow(\R^n)^m,\qquad
 Jv=(P_{H_1}v,\ldots,P_{H_m}v)
\]
is an isometry. For any $x,y\in P$ we have
\[
 \big|\,\|\Sigma x-\Sigma y\|-\|x-y\|\,\big|
 \le\|J\Sigma(x-y)-(x-y)\|\le64\sqrt{2\delta_n}\,W .
\]
Indeed, put $z=x-y$ and $v_i=P_{H_i^\perp}z_i$. Then
$J\Sigma z-z=J(\sum_i v_i)-(v_i)_i$. These two terms are
orthogonal since $v_i\perp H_i$ for every $i$. Thus
\[
 \|J\Sigma z-z\|^2
   =\Big\|\sum_i v_i\Big\|^2+\sum_i\|v_i\|^2
   \le2\Big(\sum_i\|v_i\|\Big)^2,
\]
and \eqref{eq:cartvol} applies. In particular every fibre of
addition on $P$ has diameter at most $64\sqrt{2\delta_n}\,W$.
Fixing $y$ and varying $x$ gives the same bound for the Hausdorff
distance between $P-y$ and the isometric image $J(S-\Sigma y)$.

\smallskip\noindent
\emph{A prescribed coefficient.}
The choice of $\alpha$ in \eqref{eq:cartselect} is essential,
even for two sets of comparable first intrinsic volumes. In $\R^3$
with orthonormal basis $e_1,e_2,e_3$ let
\[
 K=[0,e_1]+[0,t e_2],\qquad L=[0,e_3]+[0,t^2 e_1],
 \qquad 0<t<1.
\]
Then $V_1(K)=1+t$ and $V_1(L)=1+t^2$. The box $xK+yL$ has volume
$t x^2y+t^3xy^2$ for $x,y\ge0$, whereas
\[
 V_3(xK\times yL)=t(1+t^2)x^2y+(1+t)t^2xy^2 .
\]
At $x=y=1$ the relative deficit tends to zero as $t\downarrow0$.
For the coefficient of $xy^2$ it is $1-t/(1+t)$ and tends to one.
The geometric conclusions can also fail for these prescribed
multiplicities. For instance, let $\R v$ and $v^\perp$ be the
orthogonal spaces assigned to $K$ and $L$, with $\|v\|=1$.
The fraction of the area of $L$ retained by projection onto
$v^\perp$ is $|\langle v,e_2\rangle|$. If this tends to one,
the projected length $|\langle v,e_1\rangle|+
t|\langle v,e_2\rangle|$ of $K$ tends to zero. Thus one cannot
replace $\Delta$ by the volume deficit in \eqref{eq:projectall}
for a prescribed monomial, even up to a constant factor.

\smallskip\noindent
\emph{The sizes of the summands.}
At most $n$ mutually orthogonal subspaces can be nonzero.
The proof gives a stronger estimate for the sum of the first
intrinsic volumes outside the $n$ largest sets than one obtains
from \eqref{eq:cartselect} alone.

\begin{corollary}\label{cor:carttail}
Under the assumptions of Theorem~\ref{th:cartesian-volume}, order
the sets so that $V_1(K_1)\ge\cdots\ge V_1(K_m)$. Then
\[
              \sum_{i>n} V_1(K_i)\le169\delta_n^{2/3}W .
\]
If all the sets have empty interior, we have the linear bound
$\sum_{i>n} V_1(K_i)\le1368\delta_n W$.
Both exponents are best possible in every dimension.
\end{corollary}

\begin{proof}
Use the normalization and notation of the proof above. Put
$D=\sum_{i>n}s_i$. Since $|I_\alpha|\le n$, we have
$\omega_\alpha\ge D$ for every $\alpha$. Thus
\eqref{eq:cartone} and \eqref{eq:cartmany} give
\[
      (1-q)D\le21\sqrt{q\delta_n},\qquad qD\le1368\delta_n .
\]
Multiplying the first inequality by $\sqrt D$, using the second
and $D\le1$, we obtain
\[
 D^{3/2}\le 21\sqrt{qD\delta_n}+1368\delta_n
 \le (21\sqrt{1368}+1368)\delta_n\le13^3\delta_n .
\]
If every set has empty interior, no single set contributes a
positive coefficient of degree $n$, so $q=1$.

For sharpness let $Q=[-1,1]^{n-1}\times\{0\}$, $b=2^{n-1}$ and
$K_t=\conv(Q\cup\{t e_n\})$, $0<t<1$. Take $K_t$ and $n$ copies
of $[0,t^2 e_n]$. We have
\[
 V_n(K_t)=bt/n,\qquad V_{n-1}(K_t)=\tfrac b2(1+\sqrt{1+t^2}).
\]
Indeed, $V_{n-1}$ is half the surface area and each of the $2(n-1)$
lateral facets is a pyramid of base volume $2^{n-2}$ and height
$\sqrt{1+t^2}$ in its affine hull. Adding the segments increases
volume by $nbt^2$, by integration along lines parallel to $e_n$.
The product formula therefore gives
\[
  V_n(P)-|S|_n
   =nt^2\big(V_{n-1}(K_t)-b\big)
       +\sum_{j=2}^n\binom nj t^{2j} V_{n-j}(K_t).
\]
After division by $t^4$ the right side tends to
$nb/4+\binom n2 V_{n-2}(Q)>0$, while $V_n(P)/t\to b/n$.
Hence $\delta_n/t^3$ has a positive finite limit.
The sum beyond the first $n$ sets is $t^2$ and $W\to V_1(Q)>0$.

For the second assertion take the $n$ unit coordinate segments
and $[0,t e_1]$. Then $V_n(P)=1+nt$, $|S|_n=1+t$ and the sum
beyond the first $n$ sets is $t$. This proves both optimality
statements.
\end{proof}

Corollary~\ref{cor:carttail} concerns the sizes alone. The total
first intrinsic volume of the sets assigned the zero space in
\eqref{eq:cartvol} need not satisfy the same estimate. In fact
the exponent $1/2$ in \eqref{eq:cartselect} is optimal.

To see this, fix $a>1/2$ and choose $h>0$ so small that
$1+h<a(2+h)$. Take the triangle $K_t$ above in dimension two
and just one segment $[0,t^{1+h}e_2]$. Then
\[
 |S|_2=t+2t^{1+h},\qquad
 V_2(P)-|S|_2=t^{1+h}(\sqrt{1+t^2}-1),
\]
so $\delta_2/t^{2+h}\to1/2$ and $W\to2$.
The inradius of the triangle is its area divided by its
semiperimeter, hence $t/(1+\sqrt{1+t^2})$. Its projection onto
any line therefore has length at least $2t/(1+\sqrt{1+t^2})$.
Since $\sqrt{\delta_2}/t\to0$, the triangle must receive the whole
plane in \eqref{eq:cartvol} for small $t$, even if $64$ is replaced
by any fixed positive constant. The omitted segment has length
$t^{1+h}$, and $t^{1+h}/(\delta_2^a W)\to\infty$.

\subsection*{Comparison with the coefficient estimates of Ma}

We give the promised deduction of \eqref{eq:cartvol} with a
constant depending on $n$ from Ma's results. It also indicates
where uniformity in the dimension enters our proof. Normalize
$W=1$ as before, and put $b_n=n(n+1)(n(n+1)+1)$. For at most
$n$ nonempty groups, Ma's Theorem~3 gives the orthogonal
distance bound with $n\sqrt{48b_n}$ in place of $21$.
Indeed, one can take either endpoint of a chord as base point,
and $\operatorname{diam} K_i\le s_i$. Outside the stated range
of small deficits this bound is trivial. Thus the estimate for the retained sets
and \eqref{eq:cartone} both hold with this replacement.

For $\ell=|I_\alpha|\ge2$ write $A_i=A(K_i[\alpha_i])$ for
$i\in I_\alpha$ and put
\[
 B_\alpha=\sum_{i\in I_\alpha}A_i,\qquad
 X_\alpha=\sum_{\substack{i<k\\i,k\in I_\alpha}}\tr(A_i A_k).
\]
By \cite[Lemma~2]{Ma}, $X_\alpha\le b_n\varepsilon_\alpha$.
Indeed, for repeated entries the factor $\alpha_i!$ in the
labelled face coefficients cancels in the normalized mean
projection. The identification extends by continuity.
Since $0\le A_i\le I_n$ and $\tr B_\alpha=n$,
\[
       \|B_\alpha-I_n\|_{\rm HS}^2
       =\tr(B_\alpha^2)-n\le2 X_\alpha.
\]
For an omitted $j$ with $s_j>0$, set $C=A(K_j)$ for the
one-element list. Then $C\ge0$, $\tr C=1$, and hence
$\|C\|_{\rm HS}\le1$. With $T=\tr(B_\alpha C)$ we get
$1-T\le\sqrt{2X_\alpha}$ and $1\le 2X_\alpha+2T$.

For the same replacements $\beta(k)$ as above,
$T-\tr(A_k C)\le X_{\beta(k)}$ because all other groups are
unchanged and the new group has operator $C$. Sum over $k$ to get
\[
     1\le 2b_n\varepsilon_\alpha+
       \frac{2b_n}{\ell-1}\sum_{k\in I_\alpha}\varepsilon_{\beta(k)} .
\]
Applying \eqref{eq:cartweights} and the count following it gives
$8b_n\delta_n$ in place of $1368\delta_n$ in \eqref{eq:cartmany}.
Together with the estimates for the retained sets and for
a single positive index this gives
the bound $(2n\sqrt{48b_n}+8b_n)\sqrt{\delta_n}$ when $W=1$,
since $\delta_n\le1$.
The uniform bound in Theorem~\ref{th:cartesian-volume}
comes from comparing the spectral subspaces using \eqref{eq:fullgram} and \eqref{eq:onegram},
whose constants are absolute.

\subsection*{Why the power changes in lower orders}

Let $2\le r<n$ and suppose $V_r(P)>0$. If the summands lie in
translates of a common $r$-plane, we may
translate them into that plane and apply Theorem~\ref{th:cartesian-volume}
there. In general, when $r<n$ the matrix of the chosen $r$ basis
vectors has size $n\times r$. Its columns can be orthonormal and yet
a unit vector $u$ can be perpendicular to all of them. Thus the
argument for \eqref{eq:cartcover} breaks down.

Here is a geometric obstruction already for $r=2$ in $\R^3$.
Let $A=[-e_1,e_1]$, $B=[-e_2,e_2]$ for an orthonormal basis
$e_1,e_2,e_3$. For $t>0$ put
\[
 K_t=\conv(A\cup\{t e_3\}),\qquad L_t=\conv(B\cup\{-t e_3\}).
\]
Then $K_t+L_t=(K_t+B)\cup(A+L_t)$ and the intersection is $A+B$.
Indeed, at height $z\ge0$ the two component heights are $x,-y$
with $x-y=z$, $0\le x,y\le t$. The horizontal components belong
to $(1-x/t)A$ and $(1-y/t)B$, respectively. Both intervals are
largest for $x=z,y=0$. The negative heights follow by symmetry.
By the valuation property of $V_2$ and orthogonality in the
three sums, the product formula gives
\begin{align*}
 V_2(K_t\times L_t)-V_2(K_t+L_t)
   &=(V_1(K_t)-V_1(A))(V_1(L_t)-V_1(B))\\
   &=(\sqrt{1+t^2}-1)^2 .
\end{align*}
Here $V_1$ of each triangle is half its perimeter. Both $V_2(K_t\times L_t)$
and $V_1(K_t\times L_t)$ tend to four, so $\delta_2/t^4\to1/16$.
Each triangle contains a chord of length $t$ parallel to $e_3$.
For orthogonal $H,J$ we have
$\|P_{H^\perp}e_3\|^2+\|P_{J^\perp}e_3\|^2\ge1$.
Thus the sum of the transverse diameters is at least $t$.
This excludes every power greater than $1/4$ in this case.

\section{Sharpness and the role of the generators}\label{sec:sharp}

We first consider the distance estimate by itself. For the multiplicities
$n-1,1$ and the segment $[0,u]$, $\|u\|=1$, the subspace formula gives
\begin{equation}\label{eq:segmentratio}
 1-\delta=\frac{|P_{u^\perp}K|_{n-1}}{V_{n-1}(K)} .
\end{equation}
We ask how large a coefficient $c_n$ is needed in
\begin{equation}\label{eq:freehyp}
 \inf_{H}\max_{x\in K}\dist(x,H)
 \le c_n r_{n-1}(K)\sqrt{\delta},
\end{equation}
where $H$ ranges over all affine hyperplanes. For a centrally
symmetric set the left side equals $r_n(K)$. Indeed, a central
hyperplane minimizes the maximum distance for each fixed normal,
and the minimum support value after centring is the inradius.
The requirement in \eqref{eq:tube} that the estimate hold for
every $x_i\in K_i$ doubles the necessary coefficient in this
comparison, since the full width then enters.

We begin with a double cone, which gives the largest lower bound
on $c_n$ obtained here. For zonotopes the number and arrangement
of the generating segments matter. Proposition~\ref{pr:parallel}
and Theorem~\ref{pr:recursive} determine the orders for every prescribed number of generators. We then consider the additional requirement on the bracket.

\subsection*{One arbitrary body and one segment}
The linear growth with $n$ in \eqref{eq:tube} is necessary even
for two bodies of multiplicities $k,1$ in dimension $n=k+1$.
Let $k\ge3$, $p=(k-1)/2$, and write the coordinates as
$(x,s,z)\in\R^{k-1}\times\R\times\R$. For $R\ge k$ let
\[
 f(x)=1-(\|x\|/R)^p,\qquad
 C=\{(x,s):\|x\|\le R,\ |s|\le f(x)\}.
\]
The function $f$ is concave on the ball of radius $R$, hence $C$
is convex. Write $u$ for the last coordinate vector, and put
\[
 K=\conv\big((C\times\{0\})\cup\{-hu,hu\}\big),\qquad
 L=[0,u],\qquad 0<h\le1 .
\]
Then $1-\delta=|C|_k/V_k(K)$ by \eqref{eq:segmentratio}.

The projection of $K$ onto the $(s,z)$-plane is the rhombus
$|s|+|z|/h\le1$, contained in the unit disk. Every $k$-plane
meets that plane in a nonzero direction, so a diameter of any
$k$-ball in $K$ projects without shortening in such a direction.
It follows that $r_k(K)\le1$. On the other hand $K$ contains
$\{\|x\|/R+|s|+|z|/h\le1\}$, since $t^p\le t$ on $[0,1]$.
Thus every affine $k$-plane has maximal distance from points of
$K$ at least
\begin{equation}\label{eq:forced}
 (R^{-2}+1+h^{-2})^{-1/2},
\end{equation}
the radius of a ball contained in this last set.

At regular boundary points $y$ of $C$ write $\nu(y)$ for the
outer unit normal in $\R^k$ and $a(y)=\langle y,\nu(y)\rangle$.
Half the boundary area of the double cone is
\[
 V_k(K)=\frac1k\int_{\partial C}\sqrt{a(y)^2+h^2}\dd S(y).
\]
Indeed the upper half has parametrization
$(y,t)\mapsto(ty,(1-t)h)$, $0<t<1$, with area factor
$t^{k-1}\sqrt{a(y)^2+h^2}$. The exceptional boundary points have
surface measure zero. Since $\int_{\partial C}a\dd S=k|C|_k$,
\begin{equation}\label{eq:conedef}
 \delta\le\frac{V_k(K)-|C|_k}{|C|_k}
 \le\frac{h^2}{2k|C|_k}\int_{\partial C}\frac{\dd S(y)}{a(y)} .
\end{equation}
On each graph $s=\pm f(x)$ the last integrand, including its
area element, is
\[
 \frac{1+\|\nabla f(x)\|^2}{f(x)-\langle x,\nabla f(x)\rangle}\dd x
 \le\frac{1+(p/R)^2}{p\,t^p}\dd x,\qquad t=\|x\|/R,
\]
because $1+(p-1)t^p\ge p t^p$. Under uniform measure on the
$(k-1)$-ball the averages of $t^{-p}$ and $1-t^p$ are $2$ and
$1/3$, respectively, by radial integration. Using both graphs
and $|C|_k=2\int f(x)\dd x$ over the ball, we obtain
\[
 \delta\le\frac{6(1+(p/R)^2)}{k(k-1)}\,h^2 .
\]
Consequently the coefficient $c_n$ in \eqref{eq:freehyp} satisfies, by \eqref{eq:forced} and $r_k(K)\le1$,
\begin{equation}\label{eq:lowerdim}
 c_n\ge \sqrt{(n-1)(n-2)/6}.
\end{equation}
Here we let $h\downarrow0$ and then $R\to\infty$.
This also proves the optimality of the square root at fixed
$n\ge4$, even if the translation of the approximating plane
is unrestricted.

\subsection*{A parallelepiped of multiplicity \texorpdfstring{$n-1$}{n-1}}

A pair of opposite facets of largest area determines a suitable
hyperplane, independently of the second body.

\begin{proposition}\label{pr:parallel}
Let $P$ be a full-dimensional parallelepiped in $\R^n$ and $L$ a
compact convex set of positive diameter. In Theorem~\ref{th:stability}
with $(K_1,K_2)=(P,L)$ and $(\alpha_1,\alpha_2)=(n-1,1)$, one may
replace $25\alpha_i$ by $4\sqrt n$ and take $L_2=L_1^\perp$.
Even for a segment $L$, \eqref{eq:freehyp} requires $c_n\ge\sqrt n$.
\end{proposition}

\begin{proof}
After a translation write
\[
 P=\{x:|\langle a_i,x\rangle|\le1,\ 1\le i\le n\},
 \qquad \nu_i=a_i/\|a_i\|,\qquad
 p_i=\frac{\|a_i\|}{\sum_j\|a_j\|},
\]
where the $a_i$ form a basis, ordered so that $\|a_1\|$ is maximal.
The width of $L$ in a unit direction $v$ is
$w_L(v)=h_L(v)+h_L(-v)$. Each facet of normal $\pm\nu_i$ has
area $|P|_n\|a_i\|/2$, by multiplying its area by the distance
between the two facets. Since $V_{n-1}(P)$ is half the boundary
area, the mixed area formula gives
\begin{equation}\label{eq:parallelweights}
 \delta=\sum_i p_i\left(1-\frac{w_L(\nu_i)}{V_1(L)}\right).
\end{equation}

For any unit vector $v$ and $z\in L-L$ we have
\begin{equation}\label{eq:orthowidth}
 \|P_{v^\perp}z\|^2+w_L(v)^2\le V_1(L)^2.
\end{equation}
Indeed, project onto a plane through $v$ and $z$. In this plane
the sum of the absolute increments of either coordinate around
the boundary of a convex polygon is twice its width in that
coordinate. The triangle inequality in $\R^2$ bounds the Euclidean
norm of the two widths by half the perimeter. The assertion follows
by approximation, the planar formula for $V_1$ and monotonicity
under projection. If $z$ is parallel to $v$, any plane through
$v$ suffices.

Set $L_1=\nu_1^\perp$, $L_2=\R\nu_1$. Since $p_1\ge1/n$ and
all summands in \eqref{eq:parallelweights} are nonnegative,
$w_L(\nu_1)\ge(1-n\delta)V_1(L)$. If $n\delta\le1/4$, then
\eqref{eq:orthowidth} yields
\[
 \|P_{L_1}z\|\le\sqrt{2n\delta}\,V_1(L)
 \le \tfrac43\sqrt{2n\delta}\,\operatorname{diam}L
 \le 4\sqrt{n\delta}\,r_1(L).
\]
Here $2r_1(L)=\operatorname{diam}L$.

To estimate the distances for $P$, let $e$ be the direction of
a diameter of $L$. By \eqref{eq:parallelweights},
$\operatorname{diam}L\ge(1-\delta)V_1(L)$. Apply
\eqref{eq:orthowidth} to this diameter and to $v=\nu_i$. We get
\[
 \|P_{e^\perp}a_i\|^2
 \le\frac{2\|a_i\|^2\delta}{p_i(1-\delta)^2}
 \le\frac{2n\|a_1\|^2\delta}{(1-\delta)^2}.
\]
The ball in $e^\perp$ of radius $1/\max_i\|P_{e^\perp}a_i\|$
lies in $P$. Thus for $x,y\in P$,
\[
 |\langle x-y,\nu_1\rangle|
 \le\frac{2}{\|a_1\|}\le
 \frac{2\sqrt{2n\delta}}{1-\delta}\,r_{n-1}(P)
 \le4\sqrt{n\delta}\,r_{n-1}(P).
\]
If $n\delta>1/4$, use $\operatorname{diam}L=2r_1(L)$ and
$1/\|a_1\|=r_n(P)\le r_{n-1}(P)$ directly.

For the converse take $L=[0,e_n]$ and use the following $n$
vectors as the normals defining $P$, with $0<t<1$,
\[
 e_n+t e_1,\quad e_n-t e_1,\quad
 e_n+t^2 e_j\quad(2\le j\le n-1).
\]
Then \eqref{eq:parallelweights} gives
\[
 1-\delta=\frac{n}{2\sqrt{1+t^2}+(n-2)\sqrt{1+t^4}},
 \qquad \delta\sim t^2/n \quad(t\downarrow0).
\]
Now $r_n(P)=1/\sqrt{1+t^2}$ and $r_{n-1}(P)=1/t$.
For the latter equality, $P\cap e_n^\perp$ contains the ball of
radius $1/t$. The projection onto $\lin\{e_1,e_n\}$ lies in the
rhombus $t|x_1|+|x_n|\le1$ of circumradius $1/t$. Every
$(n-1)$-ball has a diameter parallel to this plane, so the projection
gives the reverse bound. Substitution in \eqref{eq:freehyp} and
passage to the limit prove the claim.
\end{proof}

\subsection*{Dependence on the number of generating segments}

We now determine, up to absolute factors, how the best coefficient
in \eqref{eq:freehyp} depends on the number of generating segments.
A full-dimensional zonotope in $\R^n$ needs at least $n$ segments.
For $\ell\ge0$ additional segments, put
\[
             \beta_\ell=1-2^{-\ell-1}.
\]
Thus $\beta_0=1/2$, $\beta_1=3/4$ and $\beta_2=7/8$.
Here $\log$ denotes the natural logarithm. The constants are uniform in $n$ and $\ell$.

\begin{theorem}\label{pr:recursive}
Let $n\ge3$, let $\ell\ge0$ be an integer and let $Z$ be a
full-dimensional zonotope generated by at most $n+\ell$ segments.
For any compact convex set $L$ of positive diameter,
Theorem~\ref{th:stability} for $(Z,L)$ of multiplicities $n-1,1$
holds with $8n^{\beta_\ell}$ in place of $25\alpha_i$ for both bodies and with $L_2=L_1^\perp$.

For a segment $L$, the least coefficient in \eqref{eq:freehyp}
valid for all such $Z$ lies between
$n^{\beta_\ell}/24$ and $2\sqrt{2}\,n^{\beta_\ell}$.
In particular, there are full-dimensional zonotopes $K_h$,
$0<h<1$, generated by at most $n+\lceil\log_2\log n\rceil+4$
segments, whose deficits $\delta_h$ for $u=e_n$ satisfy
\begin{equation}\label{eq:limits}
 \limsup_{h\downarrow0}\frac{\delta_h}{h^2}\le\frac{126}{n^2},
 \qquad
 \liminf_{h\downarrow0}\frac{r_n(K_h)}h\ge1,\qquad
 \limsup_{h\downarrow0}r_{n-1}(K_h)\le2 .
\end{equation}
Consequently \eqref{eq:tube} requires a coefficient at least
$n/\sqrt{126}$ even for a zonotope and a segment.
\end{theorem}

Since
$n^{\beta_\ell}/n=\exp(-2^{-\ell-1}\log n)$, the upper bound also
shows that to force a coefficient at least $c n$ for some fixed
$c>0$ one needs at least $\log_2\log n-O_c(1)$ additional
segments. The construction in \eqref{eq:limits} is therefore
optimal up to an additive constant in the number of generators.

\begin{proof}
\emph{Volumes and determinants.}
After a translation, a zonotope in $\R^q$ has the form
$Z=\sum_{i=1}^{N}[-v_i,v_i]$. We allow parallel generators.
For a set $I$ of $q$ indices let $D_I$ be the absolute value of
the determinant of the corresponding vectors. For a set
$J=\{j_1<\cdots<j_{q-1}\}$ of $q-1$ indices define
\[
 \xi_J(x)=\det(v_{j_1},\ldots,v_{j_{q-1}},x),\qquad x\in\R^q .
\]
In dimension one put $\xi_\varnothing(x)=x$. Identify linear
functionals and vectors by the Euclidean scalar product. Then
\begin{align}
 M(Z):=2^{-q}|Z|_q&=\sum_{|I|=q}D_I,\label{eq:sumdet}\\
 2^{1-q}V_{q-1}(Z)&=\sum_{|J|=q-1}\|\xi_J\|,\qquad
 2^{1-q}|P_{u^\perp}Z|_{q-1}=\sum_{|J|=q-1}|\xi_J(u)|
       \quad(\|u\|=1).\label{eq:sumproject}
\end{align}
Indeed, by multilinearity each independent set of $j$ generators
contributes the volume of its parallelepiped with edges $2v_i$
to $V_j(Z)$, as one sees by computing the coefficient in its span.
Dependent sets contribute zero. For the last formula apply this
argument after projection, as in the formulas for zonoids in \cite{BH}.

\smallskip\noindent
\emph{An estimate for the norm with unit ball $Z$.}
Take $q=n$, assume $Z$ is full dimensional, and set $N=n+\ell$.
Write $M=M(Z)$ and $\|x\|_Z=\min\{s\ge0:x\in sZ\}$. Define
\[
 H_J=h_Z(\xi_J)=\sum_{i\notin J}D_{J\cup\{i\}},\qquad
 Q_Z(x)=\frac1M\sum_{J:H_J>0}\frac{\xi_J(x)^2}{H_J}.
\]
Thus $\sum_J H_J=nM$ and $H_J=0$ only when $\xi_J=0$.
We claim that
\begin{equation}\label{eq:zononorm}
 Q_Z(x)\ge \tfrac14 n^{-1+2^{-\ell}}\,\|x\|_Z^2
                         \qquad(x\in\R^n).
\end{equation}

For each $i$ let
\[
 p_i=\frac1M\sum_{I:i\notin I}D_I,\qquad p=\max_i p_i .
\]
Expand $x$ in every basis of generators, setting unused
coefficients equal to zero, and average these expansions with
weights $D_I/M$. The resulting representation
$x=\sum_i\gamma_i v_i$ satisfies, by Cramer's rule,
\[
 M|\gamma_i|\le\sum_{J:i\notin J}|\xi_J(x)|.
\]
Indeed, for each basis $I$ containing $i$, multiplying the absolute
value of the coefficient at $i$ by $D_I$ gives
$|\xi_{I\setminus\{i\}}(x)|$. By Cauchy--Schwarz,
\[
 |\gamma_i|^2\le\frac{Q_Z(x)}M\sum_{J:i\notin J}H_J
                 =(1+(n-1)p_i)Q_Z(x).
\]
In this sum a determinant $D_I$ occurs once if $i\in I$ and $n$
times otherwise. Since $\|x\|_Z\le\max_i|\gamma_i|$, this proves
\eqref{eq:zononorm} when $\ell=0$, in which case $p=0$.

For $\ell\ge1$ we have $\sum_i p_i=\ell$, hence
$p\ge \ell/(n+\ell)\ge1/(n+1)$. Consequently
\begin{equation}\label{eq:zonofirst}
 Q_Z(x)\ge\frac{\|x\|_Z^2}{2np}.
\end{equation}
Choose an index $i$ with $p_i=p$ and delete the corresponding
generator. The remaining zonotope $Z'$ is full dimensional since
$M(Z')=pM>0$. In fact $v_i\in Z'$. To see this, average the
expansions of $v_i$ in bases of the remaining generators as above.
For each index $j\ne i$ the absolute value of its averaged
coefficient is at most $p_j M/M(Z')\le1$. Indeed, replacing $j$
by $i$ in the bases containing $j$ produces distinct sets of
indices omitting $j$, whose absolute determinants have sum at most
$p_j M$. This proves the asserted inclusion.

We have $Z'\subset Z\subset 2Z'$. Restrict the sum defining
$Q_Z$ to sets $J$ omitting $i$. For these sets
$h_Z(\xi_J)\le 2h_{Z'}(\xi_J)$, so the induction hypothesis gives
\[
 Q_Z(x)\ge\frac p2 Q_{Z'}(x)
     \ge \frac p8 n^{-1+2^{1-\ell}}\|x\|_Z^2 .
\]
The geometric mean of this estimate and \eqref{eq:zonofirst}
is \eqref{eq:zononorm}.

\smallskip\noindent
\emph{Choice of the approximating spaces.}
Let $e$ be the unit direction of a diameter of $L$, let
$d=\operatorname{diam}L=w_L(e)$, and put $r=r_n(Z)$.
For each $\xi_J\ne0$ write $\nu_J=\xi_J/\|\xi_J\|$.
The width identity in this case is
\begin{equation}\label{eq:zonowidth}
 \delta=\frac{\sum_J\|\xi_J\|(1-w_L(\nu_J)/V_1(L))}
                   {\sum_J\|\xi_J\|},
\end{equation}
where zero functionals are omitted. Indeed, expand the mixed
volume with $n-1$ copies of $Z$ in the generating segments.
For each independent set $J$ the parallelepiped in $\nu_J^\perp$
has volume $2^{n-1}\|\xi_J\|$. By the subspace formula its
contribution to $nV(Z[n-1],L)$ is this volume times $w_L(\nu_J)$.
Now apply \eqref{eq:sumproject}. In particular
$d\ge(1-\delta)V_1(L)$.

Take any unit vector $x\perp e$. By \eqref{eq:orthowidth} applied
to a diameter vector $de$,
\[
 \langle x,\nu_J\rangle^2
 \le 1-\langle e,\nu_J\rangle^2
 \le \frac{2V_1(L)^2}{d^2}
                   \left(1-\frac{w_L(\nu_J)}{V_1(L)}\right).
\]
Since $H_J\ge r\|\xi_J\|$ and $\sum_J H_J=nM$, this yields
\[
 Q_Z(x)\le\frac1{rM}\sum_J\|\xi_J\|\langle x,\nu_J\rangle^2
       \le\frac{2n\delta}{r^2}\frac{V_1(L)^2}{d^2}.
\]
By \eqref{eq:zononorm}, with
$A=r\max\{\|x\|_Z:x\perp e,\ \|x\|=1\}$, we conclude that
\[
                  A\le 2\sqrt2\,n^{\beta_\ell}\sqrt\delta\,V_1(L)/d .
\]
The section $Z\cap e^\perp$ contains the ball in $e^\perp$
of radius $r/A$, so $r\le A r_{n-1}(Z)$. For a segment $L$
we have $V_1(L)=d$, proving the asserted upper bound in
\eqref{eq:freehyp}.

Choose a unit normal $\nu$ minimizing $h_Z$, so $h_Z(\nu)=r$.
Set $L_1=\nu^\perp$ and $L_2=\R\nu$. The width of $Z$ in the
normal direction is $2r$. Since
$|\langle x,\nu\rangle|\le r\|x\|_Z$, taking the maximum over
unit $x\perp e$ gives $\|P_{L_1}e\|=\|P_{e^\perp}\nu\|\le A$.
For $z\in L-L$, write $z=P_{e^\perp}z+\langle z,e\rangle e$,
use $|\langle z,e\rangle|\le d$, and apply \eqref{eq:orthowidth}
with $v=e$. This gives
\[
 \|P_{L_1}z\|\le \|P_{e^\perp}z\|+dA
 \le \sqrt{2\delta}\,V_1(L)+dA .
\]
If $\delta\le1/32$, use $d=2r_1(L)$,
$V_1(L)/d\le32/31$ and $n^{\beta_\ell}\ge\sqrt2$.
Both coefficients in the distance estimates are then at most
$2(2\sqrt2+1)(32/31)n^{\beta_\ell}<8n^{\beta_\ell}$.
For $\delta\ge1/32$, use $2r\le2r_{n-1}(Z)$ and
$\|P_{L_1}z\|\le2r_1(L)$, since $8n^{\beta_\ell}\sqrt\delta\ge2$.
If there are fewer than $n+\ell$ generators, apply the result with
their actual number, using that $\beta_\ell$ increases with $\ell$.

\smallskip\noindent
\emph{Construction for the lower bound.}
For $\ell=0$ the lower bound follows from Proposition~\ref{pr:parallel}.
Suppose $\ell\ge1$. Choose the power of two $D$ with $n/6<D\le n/3$.
We first construct examples with $n+k$ generators for each integer
$1\le k\le1+\log_2 D$. They will include the case of
\eqref{eq:limits}. The construction uses two vectors $s,b$ before
a linear transformation. We arrange that the sum of
$\sqrt{\xi_J(b)^2+h^2\xi_J(s)^2}-|\xi_J(b)|$ is small compared
with the sum of $|\xi_J(b)|$. The main observation is that adding
the segment $[-s,s]$ leaves the first sum unchanged, since
$\xi_J(s)=0$ whenever the new segment occurs in $J$.

Put $p=k+1$ and $d_j=D/2^{p-j}$ for $1\le j\le p$.
The numbers $d_2,\ldots,d_p$ are integers. The number $d_1$
serves only as a weight. Start in dimension $q_1=1$ with
$g_1=2e_1$ and $Z_1=[-e_1,e_1]+[-g_1,g_1]$. Define
\[
 A_1=\max\{12,2d_1/3\},\qquad
 A_j=\sqrt{4+16A_{j-1}}-2\qquad(2\le j\le p).
\]
In particular $A_j\ge12$. At step $j\ge2$ put
$q_j=q_{j-1}+d_j$ and in $\R^{q_{j-1}}\oplus\R^{d_j}$ set
\begin{equation}\label{eq:build}
 g_j=\left(2g_{j-1},\frac{A_j}{d_j}\mathbf 1_{d_j}\right),
 \qquad
 Z_j=(Z_{j-1}\times[-1,1]^{d_j})+[-g_j,g_j],
\end{equation}
where $\mathbf 1_d$ denotes the vector in $\R^d$ with all entries
one. Retain all coordinate vectors and each $g_i$ as separate
generators in the determinant sums.

Write $M_j=M(Z_j)$, so $M_1=3$, and set $M_0=1$.
For $j\ge2$ we have
\begin{equation}\label{eq:Mgrowth}
 M_j=(1+A_j)M_{j-1}+2(M_{j-1}-M_{j-2})
       \ge (2+A_j)M_{j-1}.
\end{equation}
Indeed, every full determinant from the preceding step can be
completed by all the new coordinate vectors or by replacing one
of them by $g_j$. The latter choice multiplies its absolute value
by $A_j/d_j$ and can be made in $d_j$ ways. The other nonzero
determinants contain $g_j$ and all $d_j$ new coordinate vectors.
Expansion along those vectors leaves twice an old determinant
with $g_{j-1}$ in the last slot. The sum of the old absolute
determinants containing $g_{j-1}$ is $M_{j-1}-M_{j-2}$, since
deleting that generator leaves the preceding product of a zonotope
and a cube, or the interval $[-1,1]$ at the first step.
This proves the identity. The inequality follows by induction
from $M_1\ge2M_0$.

For the functionals of $Z_j$ put
\[
 G_j(t)=\sum_J
   \left(\sqrt{\xi_J(\mathbf 1_{q_j})^2+t^2\xi_J(g_j)^2}
                     -|\xi_J(\mathbf 1_{q_j})|\right)
                        \qquad(t\ge0).
\]
We claim that
\begin{equation}\label{eq:Gbound}
                  G_j(t)\le A_j t^2 M_j/d_j .
\end{equation}
For $j=1$ this follows from $\sqrt{1+4t^2}-1\le2t^2$.
Tuples containing $g_j$ contribute zero. For $j\ge2$, among
the remaining independent tuples of length $q_j-1$, either all
$d_j$ new coordinate vectors occur or exactly one is missing.
In the first case expansion along the new coordinates leaves
the old functional evaluated at $\mathbf 1_{q_{j-1}}$ and
$2g_{j-1}$, respectively. In the second case there is a full old
determinant and the missing coordinate has values $1$ and $A_j/d_j$.
Thus
\begin{align*}
 G_j(t)&=G_{j-1}(2t)+
 M_{j-1}d_j\left(\sqrt{1+(A_j t/d_j)^2}-1\right)\\
 &\le \frac{t^2 M_{j-1}}{d_j}
       \left(8A_{j-1}+\frac{A_j^2}2\right).
\end{align*}
We chose $A_j$ precisely so that
$8A_{j-1}+A_j^2/2=A_j(2+A_j)$. Now \eqref{eq:Mgrowth}
proves \eqref{eq:Gbound}. Moreover $A_j\le4\sqrt{A_{j-1}}$ gives
\begin{equation}\label{eq:zonoiteration}
        A_p\le16(A_1/16)^{2^{-k}}\le16n^{2^{-k}} .
\end{equation}

\smallskip\noindent
\emph{The remaining coordinates.}
Since $q_p=1+2D(1-2^{-k})\le2D$, the integer $m=n-q_p$ is
positive and $Dm\ge n^2/9$, by concavity of $x(n-2x)$ on
$[n/6,n/3]$. Put
\[
 W=Z_p\times[-1,1]^m,\qquad
 s=(g_p,0),\qquad b=\mathbf 1_n,\qquad
 S=\sum_J|\xi_J(b)|,
\]
where the functionals now refer to $W$. Every full determinant
of $Z_p$ can be combined with all but one of the last $m$
coordinate vectors. These tuples give $S\ge mM_p$ and satisfy
$\xi_J(s)=0$. Tuples containing all $m$ last coordinate vectors
give precisely the sum $G_p(h)$. Thus
\begin{equation}\label{eq:generatorexcess}
 \frac{\sum_J\sqrt{\xi_J(b)^2+h^2\xi_J(s)^2}-S}{S}
      =\frac{G_p(h)}{S}\le \frac{9A_p h^2}{n^2}.
\end{equation}

\smallskip\noindent
\emph{The linear image and the radii.}
Let $T_h$ be defined for $0<h<1$ by
\[
 T_h^{-1}e_1=s,\qquad T_h^{-1}e_n=b/h,\qquad
 T_h^{-1}e_i=h^2 e_i\quad(2\le i\le n-1).
\]
This determines an invertible linear map since $s_1=2^p$ and
$s_n=0$. Set $K_h=T_h W$. There are $n+p$ generators before
combining the two parallel to $e_1$, hence $n+k$ suffice.
Under $T_h$ the functional $\xi_J$ becomes
$(\det T_h)\xi_J\circ T_h^{-1}$. On cancelling $|\det T_h|/h$
in \eqref{eq:sumproject} we obtain
\begin{equation}\label{eq:exactZ}
 1-\delta_h=
 \frac{S}{\displaystyle\sum_J
 \sqrt{\xi_J(b)^2+h^2\xi_J(s)^2+h^6\sum_{i=2}^{n-1}\xi_J(e_i)^2}} .
\end{equation}
The deficit is positive since the coordinate vectors other than
$e_1$ give a functional nonzero on $s$. For fixed $n$, dropping
the last summand under each square root changes the denominator
by at most $h^3\sum_J\|\xi_J\|$. By \eqref{eq:generatorexcess},
\begin{equation}\label{eq:zonodeficit}
              \limsup_{h\downarrow0}\delta_h/h^2\le9A_p/n^2 .
\end{equation}

The set $W$ contains $[-1,1]^n+[-s,s]$. If
$\|x\|\le h/\sqrt{1+h^6}$, then
\[
 T_h^{-1}x=x_1s+(x_n/h)b+h^2\sum_{i=2}^{n-1}x_i e_i
\]
lies in this sum. Indeed $|x_1|\le1$ and each coordinate of
the last two terms together has modulus at most
$\sqrt{h^{-2}+h^4}\,\|x\|\le1$. This gives the inradius bound.
Conversely, if $y=T_h^{-1}x\in W$, then $x_n=h y_n$ and
$x_1=(y_1-y_n)/2^p$. We have $|y_n|\le1$ and
\[
             |y_1-y_n|\le2+\sum_{j=1}^p 2^j=2^{p+1}.
\]
Thus $K_h$ projects into $[-2,2]\times[-h,h]$ in the
$(e_1,e_n)$-plane. The diameter argument in
Proposition~\ref{pr:parallel} gives $r_{n-1}(K_h)\le\sqrt{4+h^2}$.

\smallskip\noindent
\emph{Choice of the number of generators.}
For $1\le \ell\le1+\log_2D$ take $k=\ell$. Equations
\eqref{eq:zonoiteration} and \eqref{eq:zonodeficit} and the
two bounds on the radii show that \eqref{eq:freehyp} requires
\[
                 c_n\ge \frac{n}{6\sqrt{A_p}}
                      \ge \frac{n^{\beta_\ell}}{24}.
\]
For $\ell>1+\log_2D$ take $k=1+\log_2D$. Then $d_1=1/2$, so
$A_1=12$ and every $A_j=12$. This proves the claimed lower
bound in this case as well.

Finally, choose
$k=\min\{1+\log_2D,\lceil\log_2\log n\rceil+4\}$.
In the first case $A_p=12$. In the second case, after $k-4$
iterations of the recursion the estimate in
\eqref{eq:zonoiteration} gives $A_{p-4}\le16\exp(1)<44$.
The last four iterates are bounded successively by $25$, $19$,
$63/4$ and $14$, by substitution in the recursion.
This gives \eqref{eq:limits} by \eqref{eq:zonodeficit}.
Taking the full width in \eqref{eq:tube} doubles the necessary
coefficient compared with \eqref{eq:freehyp}, as asserted.
\end{proof}

\subsection*{Smooth generating measures}

The same lower bound $n/\sqrt{126}$ in \eqref{eq:tube} holds if
both zonoids are required to have smooth, strictly positive generating
densities on the sphere. Indeed, the support function of a centred
zonotope $Z=\sum_i[-v_i,v_i]$ has the form
\[
 h_Z(x)=\int_{S^{n-1}}|\langle x,u\rangle|\,\rho(\dd u),
\]
where each nonzero $v_i$ gives atoms of mass $\|v_i\|/2$ at
$\pm v_i/\|v_i\|$. Approximate these atoms by even pairs of smooth
densities supported in shrinking caps and add a positive constant
tending to zero. The resulting integrals are support functions of
zonoids, as is seen by approximation of the measures by finite
discrete measures. They converge uniformly for $\|x\|=1$, since the
integrands are uniformly Lipschitz in $u$.

For fixed $h$ apply this procedure to $K_h$ and the centred translate
of $[0,e_n]$. The deficits converge by continuity of mixed and
intrinsic volumes. The first body contains a ball of positive
radius about the origin. Hence uniform convergence of support
functions places its approximants between $(1-\eta)K_h$ and
$(1+\eta)K_h$ for each $\eta>0$ sufficiently small and all large
indices. Both inner radii therefore converge. The estimate
\eqref{eq:tube} for the first body implies
$2r_n\le c_n r_{n-1}\sqrt{\delta}$ for each approximating pair,
by taking the full width in the normal direction. Pass to the
limit first in the approximation and then as $h\downarrow0$ in
\eqref{eq:limits}.

\subsection*{Two parallelepipeds and the simultaneous estimates}

Proposition~\ref{pr:parallel} uses the multiplicities $n-1,1$.
For $n-2,2$ requiring the bracket and distance estimates for
the same subspaces forces linear growth in $n$ even for two
parallelepipeds in their respective affine hulls. The reason is
that a rectangle with a very long edge prescribes one direction
of its approximating plane with arbitrarily small error.

\begin{proposition}\label{pr:joint}
Let $n\ge4$ and $b\ge0$. If \eqref{eq:tube} and \eqref{eq:br}
hold simultaneously with coefficients $c_n$ and $b$ in place of
$25\alpha_i$ and $768$ for all pairs of parallelepipeds of multiplicities
$n-2,2$, then $b\ge1$ and
\[
 c_n\ge\frac{n-3}{2(\sqrt{2b}+\sqrt{2b-1})} .
\]
\end{proposition}
\begin{proof}
Fix an orthonormal basis $v,w,e_1,\ldots,e_{n-2}$. Put $N=n-3$,
fix $a>0$, and let $0<t<1$. The last example of this section
proves $b\ge1$ independently of the following calculation. In $w^\perp$ let $P$
be defined by the inequalities $|\langle x,u\rangle|\le1$ for
the following $n-1$ independent vectors $u$,
\[
 a(v+t e_1+t e_2),\quad a(v+t e_1-t e_2),\quad
 \frac{v}{N},\quad \frac{v+t^2 e_j}{N}\quad(3\le j\le n-2).
\]
Take $K_1=P$ and $K_2=[-R,R]v+[-1,1]w$ with $R\ge1$.
The deficit equals the one for $P$ and $[0,v]$ in $w^\perp$.
Indeed, in $|P+sK_2|_n$ the factor from the $w$-direction is
$2s$, and the coefficient of $s$ in the remaining volume is
$2R|P_{v^\perp\cap w^\perp}P|_{n-2}$. The factor $4R$ cancels
against $V_2(K_2)$. Thus \eqref{eq:parallelweights} gives
\[
 1-\delta=\frac{1+2a}
 {2a\sqrt{1+2t^2}+(1+(n-4)\sqrt{1+t^4})/N},
 \qquad \lim_{t\downarrow0}\frac{\delta}{t^2}=\frac{2a}{1+2a}.
\]
The first two inequalities defining $P$ give
$|\langle x,v+t e_1\rangle|+t|\langle x,e_2\rangle|\le1/a$.
Its projection onto $\lin\{v+t e_1,e_2\}$ therefore has
circumradius at most $1/(at)$. Every $(n-2)$-ball in $P$
has a diameter parallel to that plane, so $r_{n-2}(P)\le1/(at)$.

For fixed $t$ let $R\to\infty$ and pass to a convergent
subsequence of the two approximating spaces, with limits
$L_1,L_2$. Since $r_2(K_2)=1$ and $Rv\in K_2$, we have $v\in L_2$.
The bracket estimate and the distance bound for $P$ pass to the
limit. Starting an orthonormal basis of $L_2$ with $v$ gives
$1-b\delta\le[L_1,L_2]\le\|P_{L_1^\perp}v\|$, whence
$\|P_{L_1}v\|\le\sqrt{2b\delta}$.
The point $x=N(v-e_1/t)$ belongs to $P$. Consequently
\[
 \frac{c_n\sqrt{\delta}}{at}\ge 2\dist(x,L_1)
 \ge 2N\left(1-\sqrt{1+t^{-2}}\sqrt{2b\delta}\right).
\]
Here we used both endpoints $x,-x$ in \eqref{eq:tube} and
$\dist(x,L_1)\ge\langle x,v\rangle-\|x\|\,\|P_{L_1}v\|$.
Let $u=\sqrt{2a/(1+2a)}$. On letting $t\downarrow0$, we get
\[
 c_n\ge N\,\frac{u(1-\sqrt{2b}\,u)}{1-u^2}\qquad(0<u<1).
\]
Taking $u=\sqrt{2b}-\sqrt{2b-1}$ gives the assertion.
\end{proof}

\subsection*{The bracket}
The approximating planes may depend on the bodies. To show that
the linear estimate \eqref{eq:br} is optimal, one must account for
possible changes of these planes. In $\R^n$, $n\ge4$, let
$v_t=(\sin t)e_1+(\cos t)e_3$, $0<t<1$, and take
\[
 K_1=[-t^{-1},t^{-1}]e_1+[-1,1]e_2,\qquad
 K_2=[-t^{-1},t^{-1}]v_t+\sum_{j=4}^n[-1,1]e_j .
\]
The multiplicities are $2,n-2$, and both corresponding inner
radii are one. The volume of their sum is the product of their
relative volumes times $\cos t$, and only the term of bidegree
$(2,n-2)$ occurs. Thus $\delta=1-\cos t\sim t^2/2$.
For any fixed $n$, any planes satisfying \eqref{eq:tube} with
a fixed coefficient must have
$\dist(e_1,L_1)=O(t^2)$ and $\dist(v_t,L_2)=O(t^2)$, by subtracting
the endpoints of the long edges. The corresponding normalized
projections have scalar product $\sin t+O(t^2)$. Complete them
to orthonormal bases within their respective planes. The volume
of the full parallelepiped is at most the area spanned by the
first two selected vectors. Hence
\[
 1-[L_1,L_2]\ge1-\sqrt{1-(\sin t+O(t^2))^2}\sim t^2/2 .
\]
The exponent one and the constant order in the dimension in
\eqref{eq:br} are therefore optimal even for two zonoids.

In particular, division by $\delta$ and passage to the limit
give the necessary bound $b\ge1$ in Proposition~\ref{pr:joint}.
For $n=4$ the same example is given in \cite[Section~7.1]{Ma}.

\section{Products of mixed volumes and sums with an ellipsoid}\label{sec:products}

Böröczky and Hug \cite{BH} compared the reverse
Minkowski inequality with a Bézout inequality for one argument
and a complementary list of length $n-1$. We extend this comparison
to the list lengths $\alpha_1,\ldots,\alpha_m$ of
Theorem~\ref{th:groups}. We seek the
least constant, uniform in the lists, for which
\begin{equation}\label{eq:productD}
 |D|_n^{m-1} V(\mathcal K_1,\ldots,\mathcal K_m,D[n-r])
 \le C\prod_{i=1}^m V(\mathcal K_i,D[n-\alpha_i]).
\end{equation}
Here $D$ ranges over a specified class of full-dimensional compact
convex sets in $\R^n$. Both sides are multiplied by $|\det T|^m$
under a simultaneous invertible linear transformation $T$ of all
sets. They are invariant under translations of the individual sets.

\subsection*{Two complementary lists}
For $m=2$, $r=n$ and $\alpha_1=k$, the sharp constant uniform
in $D$ is $\binom nk$. For $k=1$ a direct proof is given by
Saroglou, Soprunov and Zvavitch \cite{SSZ} in their discussion
of the Bézout inequality for a general reference body.
See also the comparison with the ball in \cite{BH}. For general $k$, Lehmann and Xiao
\cite[Theorem~5.9]{LX} proved the reverse Khovanskii--Teissier
inequality with identical arguments in each list. Xiao
\cite{Xiao} allowed the arguments in the second
list to vary independently, which includes the case $k=1$ just
mentioned. The fully mixed inequality follows from the reverse
Khovanskii--Teissier inequality for convolutions of valuations
of Dang and Xiao \cite{DX}. Indeed, take
their two measures to be unit point masses at the two lists. The
corresponding valuations at $D$ are the two factors on the right
of \eqref{eq:productD}, and their convolution is
$k!(n-k)!\,V(\mathcal K_1,\mathcal K_2)/n!$.

For an ellipsoid $D$, the sharp constant is
\begin{equation}\label{eq:twoellipsoid}
 C=\binom nk\frac{\kappa_n}{\kappa_k\kappa_{n-k}} .
\end{equation}
Indeed, transform $D$ into $B$ and insert the definition of
$V_k$ and $V_{n-k}$ in \eqref{eq:groups}. For $k=1$ the ratio of
the unrestricted constant to \eqref{eq:twoellipsoid} is
$2\kappa_{n-1}/\kappa_n\sim\sqrt{2n/\pi}$, as observed in
\cite{BH} for a repeated second argument.
For $k=1$ the argument of Böröczky and Hug applies to an arbitrary
second list. By Linhart's circumradius inequality
\cite{BH20}, a translate of $K_1$ is contained in
$\tfrac12 V_1(K_1)B$. Hence
\[
 V(K_1,\ldots,K_n)\le\tfrac12 V_1(K_1)V(B,K_2,\ldots,K_n)
 =\tfrac1n V_1(K_1)V_{n-1}(K_2,\ldots,K_n).
\]
For $n=2k$ the ratio of the two sharp constants is
\[
 \frac{\kappa_k^2}{\kappa_{2k}}
 =\frac{\Gamma(k+1)}{\Gamma(1+k/2)^2}
 \sim 2^k\sqrt{\frac{2}{\pi k}}
\]
by Stirling's formula. Thus the loss from using the general
inequality for an ellipsoid grows exponentially for equal list lengths.

\subsection*{Two pairs in dimension four}
For $n=r=4$ and the two lists $(K_1,K_2)$ and $(K_3,K_4)$,
Theorem~\ref{th:groups} gives
\begin{equation}\label{eq:fourintrinsic}
 6V(K_1,K_2,K_3,K_4)\le V_2(K_1,K_2)V_2(K_3,K_4).
\end{equation}
Here $V_2$ is the mixed intrinsic volume in $\R^4$. Substitution of
$V_2(K,L)=(6/\pi)V(K,L,B[2])$ gives the equivalent inequality
\begin{equation}\label{eq:fourordinary}
 V(K_1,K_2,K_3,K_4)\le
 \frac{6}{\pi^2}V(K_1,K_2,B[2])V(K_3,K_4,B[2]).
\end{equation}
For positive factors, equality holds precisely when the affine
hulls of $K_1+K_2$ and $K_3+K_4$ are planes with orthogonal
direction spaces. Four unit segments in the coordinate directions
give equality.

To compare \eqref{eq:fourordinary} with the reverse
Khovanskii--Teissier inequality, let $D$ be a full-dimensional
compact convex set in $\R^4$ and consider
\begin{equation}\label{eq:fourD}
 |D|_4 V(K_1,K_2,K_3,K_4)
 \le C V(K_1,K_2,D[2])V(K_3,K_4,D[2]).
\end{equation}
Since $|B|_4=\pi^2/2$, \eqref{eq:fourordinary} gives the sharp
constant $C=3$ for $D=B$. By affine covariance this holds for
every ellipsoid. For unrestricted $D$ the sharp constant is $6$.

Both constants are attained by
the same four segments $S_i=[0,e_i]$. We have
$V(S_1,S_2,S_3,S_4)=1/24$ and, for $i\ne j$,
\[
 V(S_i,S_j,D[2])=\tfrac1{12}
 |P_{\lin\{e_i,e_j\}^\perp}D|_2
\]
by the subspace formula \cite[Theorem~5.3.1]{Sch}. Hence the
quotient of the left side of \eqref{eq:fourD} by the product
on the right is $6(\pi^2/2)/\pi^2=3$ for the unit ball and $6$
for the unit cube. In the case $K_1=K_2$ and $K_3=K_4$ the sharp
ball inequality was already obtained in \cite{BH}
when at least one of the two bodies is a zonoid.

There is a direct argument for \eqref{eq:fourintrinsic} if
both members of one pair are zonoids. By multilinearity and
continuity it suffices to take $K_1,K_2$ to be segments. The
parallel case is immediate. Otherwise let $E$ be the plane spanned
by their directions and put $B_E=P_EB$. The subspace formula gives
\[
 6V(K_1,K_2,K_3,K_4)
 =V_2(K_1,K_2)\,\frac{6}{\pi}V(K_3,K_4,B_E[2]).
\]
Indeed, both sides equal the mixed area of $K_1,K_2$ in $E$
times the mixed area of the projections of $K_3,K_4$ onto $E^\perp$.
Now use $B_E\subset B$ and monotonicity. Theorem~\ref{th:groups}
allows all four arguments to be chosen independently among compact
convex sets.

\subsection*{Arbitrary lists}
For $r\le n$, the two sharp constants in \eqref{eq:productD} are
\begin{align}
 C_{\rm all}
 &=\frac{(r!)^{m-1}}{\prod_i(r-\alpha_i)!},
 \label{eq:allref}\\
 C_{\rm ell}
 &=\frac{(n!)^{m-1}(n-r)!}{\prod_i(n-\alpha_i)!}\,
   \frac{\kappa_n^{m-1}\kappa_{n-r}}{\prod_i\kappa_{n-\alpha_i}} .
 \label{eq:ellref}
\end{align}
The first constant is uniform over all $D$, the second over all ellipsoids.
For $r=n$ and repeated arguments within each list,
\eqref{eq:allref} follows from Ndiaye \cite{Ndi}.
For independent arguments use Huh, Michałek, Wang and Xiao
\cite[Corollary~1.6]{HMWX}. In their notation take $d=r$, use
a set of $r$ distinct indices, and partition it into $m$ sets of
sizes $\alpha_i$. This is a $1$-cover. Take their reference body
and each of their $n-r$ additional arguments to be $D$.
The combinatorial factor is one. Their divided powers divide the
left side of \eqref{eq:productD} by $(r!)^{m-1}$ and the product
on the right by $\prod_i(r-\alpha_i)!$, giving \eqref{eq:allref}.

For sharpness even with all the additional arguments equal to $D$,
take the first $r$ coordinate segments in $\R^n$ in the prescribed
lists. Put $q=n-r$ and take
\[
 D=\conv\big( ([0,1]^r\times\{0\})\cup
                 (\{0\}\times[0,1]^q)\big).
\]
Its projection perpendicular to any $s$ of these segments is the
same construction with $r$ replaced by $r-s$. The volume of this
projection is $(r-s)!\,q!/(n-s)!$. Indeed, for $q>0$ the fibre
over $y\in[0,1]^q$ is a cube of side $1-\|y\|_\infty$, so the
volume is $q\int_0^1 t^{q-1}(1-t)^{r-s}\dd t$. For $q=0$ it
is one. By the subspace formula, for $0\le s\le r$,
\[
 V(S_1,\ldots,S_s,D[n-s])=\frac{(r-s)!\,q!}{n!},
\]
and the same holds for any choice of $s$ segments. Using $s=0,r$
and $s=\alpha_i$ in \eqref{eq:productD} proves sharpness.

For \eqref{eq:ellref}, reduce to the ball as before. In
\eqref{eq:groups} the coefficient of the ordinary mixed volume on
the left becomes $n!/((n-r)!\,\kappa_{n-r}\prod_i\alpha_i!)$.
Each factor on the right contributes $\binom n{\alpha_i}/
\kappa_{n-\alpha_i}$. Dividing and multiplying by $\kappa_n^{m-1}$
gives \eqref{eq:ellref}. For positive factors, equality holds
precisely when, after the transformation taking $D$ to $B$,
the direction spaces of the sums within the lists are pairwise
orthogonal. Coordinate segments again give equality for the ball.

In particular $C_{\rm ell}<C_{\rm all}$. For the factorial part of
\eqref{eq:ellref}, the ratio of the expressions at $n+1$ and $n$ is
\[
 \frac{1-r/(n+1)}{\prod_i(1-\alpha_i/(n+1))}\le1,
\]
since $\prod_i(1-x_i)\ge1-\sum_i x_i$ for $0\le x_i\le1$.
At $n=r$ this part is $C_{\rm all}$. The volume factor is strictly
less than one, since strict log concavity of
$\kappa_x=\pi^{x/2}/\Gamma(1+x/2)$ gives
$\kappa_{n-\alpha_i}>
\kappa_n^{1-\alpha_i/r}\kappa_{n-r}^{\alpha_i/r}$
for every $i$.

\subsection*{Single arguments and sums with an ellipsoid}

When $\alpha_1=\cdots=\alpha_m=1$, \eqref{eq:productD} is the
Bézout inequality studied by Soprunov and Zvavitch
\cite{SZ}, who obtained $C=1$ for a simplex $D$.
The case $m=4$ has four factors on the right, whereas
\eqref{eq:fourordinary} groups the four arguments into two pairs.
For a ball and single arguments, Hug and Schneider
\cite[Theorem~2 and the subsequent conjecture]{HS} proved the
sharp inequality for zonoids. Theorem~\ref{th:main} establishes
their conjectured extension to arbitrary compact convex sets,
including the equality assertion.

For $m=r=2$ the inequality reads
\begin{equation}\label{eq:afo}
 n(n-1)V(K,L,B[n-2])\le\kappa_{n-2}V_1(K)V_1(L).
\end{equation}
Artstein-Avidan, Florentin and Ostrover \cite{AFO}
proved this when one body is a zonoid, as recalled in
\cite{BH}. In the notation of Szusterman
\cite{Szu}, let $b_2(B)$ be the least constant in
\eqref{eq:productD} for $D=B$ and two single arguments, and
$b_Z(B)$ the corresponding constant for two zonoids. By
\eqref{eq:ellref} and equality for two orthogonal segments,
\[
 b_2(B)=b_Z(B)=
 \frac{n}{n-1}\frac{\kappa_n\kappa_{n-2}}{\kappa_{n-1}^2}.
\]
This answers the question there for the Euclidean ball.

Equation~\eqref{eq:afo} also proves the spherical harmonic inequality in
\cite{AFO}. To verify the normalization, let
$\sigma$ be spherical probability measure. Use
$\kappa_{n-1}V_1(K)=n\kappa_n\int h_K\dd\sigma$ and the support
function representation of $V(K,L,B[n-2])$ used in the spherical
harmonic expansion of Artstein-Avidan, Florentin and Ostrover
\cite{AFO}.
With
$c_n=(n-1)\kappa_{n-1}^2/(n\kappa_n\kappa_{n-2})$ we obtain
\[
 \int h_K\dd\sigma\int h_L\dd\sigma\ \ge\
 c_n\int\left(h_Kh_L-\frac{\langle\nabla_S h_K,\nabla_S h_L\rangle}
                                      {n-1}\right)\dd\sigma .
\]
Here $\nabla_S$ denotes the spherical gradient. For general support
functions use smooth rotational averaging, which converges uniformly
and in the first Sobolev norm since the support functions are Lipschitz.
Expansion in an orthonormal basis of spherical harmonics gives the
multiplier $1-j(j+n-2)/(n-1)$ in degree $j$. Moving the constant
term to the left gives exactly their factor $c_n/(1-c_n)$.
Strictness for two balls in \eqref{eq:afo} gives $c_n<1$.

Fradelizi, Madiman and Zvavitch \cite{FMZ} proved
\begin{equation}\label{eq:ellipsoidSum}
 |D|_n\,|D+K+L|_n\le |D+K|_n\,|D+L|_n
\end{equation}
for an ellipsoid $D$, an arbitrary compact convex set $K$ and a
zonoid $L$. Following their extension to several zonoids,
they discuss the difficulty of a proof
by comparison of coefficients, in particular the need for sharp bounds
when both multiplicities exceed one. Theorem~\ref{th:main} gives such a proof for arbitrary compact convex $K,L$.

Transform $D$ into $B$ and replace $K,L$ by $sK,tL$. For $i,j>0$
and $i+j\le n$, \eqref{eq:main} bounds the coefficient of $s^i t^j$
on the left of \eqref{eq:ellipsoidSum} by
$\kappa_n\kappa_{n-i-j}V_i(K)V_j(L)$, by the definition of $V_{i+j}$. The coefficient on the right
is $\kappa_{n-i}\kappa_{n-j}V_i(K)V_j(L)$, which is at least as large
by log concavity. In particular for $n=4$, $i=j=2$, the ratio
of the bound to the right coefficient is $\kappa_4/\kappa_2^2=1/2$,
as in \eqref{eq:fourordinary} with equal arguments within each pair.
The pure coefficients agree and the left coefficient vanishes
for $i+j>n$. If both bodies have positive dimension, strict log
concavity gives a strict comparison already for $i=j=1$.
Thus equality in \eqref{eq:ellipsoidSum} holds precisely when
one summand is a point.

The result extends to any finite number of summands, with equality
precisely when at most one summand has positive dimension. Indeed,
apply \eqref{eq:ellipsoidSum} successively to the partial sums to get
\[
 |D|_n^{m-1}|D+K_1+\cdots+K_m|_n\le\prod_{i=1}^m|D+K_i|_n .
\]
Fradelizi, Madiman and Zvavitch \cite{FMZ} proved this when all
but at most one summand are zonoids. The inequality also holds
coefficient by coefficient after replacing the $K_i$ by $t_iK_i$.
Indeed, let $D=B$ and let $a_1,\ldots,a_m$ be nonnegative
integers with sum $s\le n$. For the coefficient of $\prod_i t_i^{a_i}$
on the left, Theorem~\ref{th:main} and Steiner's formula give the bound
\[
 \kappa_n^{m-1}\kappa_{n-s}\prod_i V_{a_i}(K_i)
 \le \prod_i \big(\kappa_{n-a_i} V_{a_i}(K_i)\big).
\]
For zero or one positive exponent the bound follows directly from
Steiner's formula. The inequality follows by iterating
$\kappa_n\kappa_{n-a-b}\le\kappa_{n-a}\kappa_{n-b}$. The last
product is the coefficient on the right. For $s>n$ the left
coefficient is zero.

The choice of the reference body matters. Inequality
\eqref{eq:ellipsoidSum} can fail even for zonotopes
$D,K,L$ in dimension four \cite[Theorem~2]{FHMNWZ}. For the ball,
the stronger inequality proposed by Courtade adds
$(|K|_n|L|_n)^{1/n}$ to the left side after taking $n$th roots.
For the question and its affirmative answer in the plane see
\cite[Theorem~4.1 and the preceding paragraph]{FMMZ}.
In every dimension $n\ge3$ it fails even for zonoids
\cite[Theorem~11]{FHMNWZ}.

\section{Overlapping groups and equality}\label{sec:fractional}

Let $A$ be a set of at most $n$ labels, each assigned a nonempty
compact convex set $K_j\subset\R^n$. For $S\subset A$ write
\[
 \Phi(S)=|S|!\,V_{|S|}((K_j)_{j\in S}),\qquad \Phi(\varnothing)=1,
 \qquad D_j=\dir K_j .
\]
Thus $\Phi(S)$ is the coefficient of $\prod_{j\in S}t_j$ in
$V_{|S|}(\sum_{j\in S}t_jK_j)$. For a linear map $P$, $\Phi(PS)$
will refer to the sets $PK_j$, $j\in S$, in the same ambient space.

A \emph{fractional partition} of $A$ consists of a family of
nonempty subsets $S$ with weights $\lambda_S>0$ such that
$\sum_{S\ni j}\lambda_S=1$ for every $j\in A$. All products and
sums indexed by $S$ below refer to this family. Two labels are
called equivalent if they belong to exactly the same members of
the family. In an ordinary partition the equivalence classes are
the groups themselves.

If the weights are the probabilities with which the individual
sets occur as blocks of a random partition, one can simply multiply
the inequalities of Theorem~\ref{th:groups}, each raised to the
probability of the corresponding partition. Ma observed that this
hypothesis is needed only on the labels left after certain zonoids
have been removed. The inequality below is due to
Ma \cite[Theorem~4]{Ma}. We give a proof by induction which also
determines the equality cases.

\begin{theorem}\label{th:fractional}
Choose $Z\subset A$ such that $K_i$ is a zonoid for each $i\in Z$.
Put $R=A\setminus Z$. Suppose there is a probability distribution
on the partitions of $R$ such that for every nonempty $T\subset R$
the probability that $T$ occurs as a block is
\[
                 \sum_{S:\,S\cap R=T}\lambda_S .
\]
Then
\begin{equation}\label{eq:frac}
                 \Phi(A)\le\prod_S\Phi(S)^{\lambda_S}.
\end{equation}
If all factors on the right are positive, equality holds if and
only if $D_j\perp D_l$ for all inequivalent labels $j,l$.
If a factor vanishes, both sides vanish.
\end{theorem}

For $|R|\le2$ the condition is automatic. In the case of two labels,
put them in one block with probability $\sum_{S\supset R}\lambda_S$
(where equality of sets is allowed) and separate them otherwise.
The identities defining a fractional partition give the required
probabilities for the singleton blocks.

\begin{proof}
The cases of zero or one label are identities. A zero factor forces
$\Phi(A)=0$ by Theorem~\ref{th:groups} for that set and its
complement, or directly if the set is $A$. We may therefore assume
that all factors are positive.

For a unit vector $u$, let $I_u=[-u/2,u/2]$ and $P=P_{u^\perp}$.
Adjoining the segment to a list $T$ of at most $n-1$ labels gives
\begin{equation}\label{eq:remove}
                 \Phi(T,I_u)=\Phi(PT)\le\Phi(T).
\end{equation}
For the identity add $sI_u$ to the sum of the dilated sets and
$tB$. Integration along lines parallel to $u$ gives a volume increment
equal to $s$ times the volume of the projection. Compare the coefficient
of $s t^{n-1-|T|}\prod_{j\in T}t_j$ and cancel $\kappa_{n-1-|T|}$.
The inequality follows from Theorem~\ref{th:groups} for the groups
$T$ and $\{I_u\}$ since $\Phi(I_u)=1$. For $\Phi(T)>0$, equality
therefore holds precisely when $u\perp D_j$ for every $j\in T$.
For the empty list this is the identity $1=1$.

We use induction on $|Z|$. For $Z=\varnothing$, use the product of
the partition inequalities described above, interpreting a partition
with one block as an identity. At equality every partition of positive
probability gives equality. Two inequivalent labels are separated
in one such partition, since a set containing just one of them
occurs as a block with positive probability. Theorem~\ref{th:groups}
gives the asserted orthogonality.

Now fix $i\in Z$. Remove it from each weighted set, discarding empty
sets and adding the weights of coincident sets. The remaining labels
are still covered with total weight one. The probabilities of the
nonempty blocks on $R$ are unchanged. Any set separating two
remaining labels still separates them, so the equivalence relation
on those labels is unchanged. Denote by $\Phi_u$ the coefficient
after replacing $K_i$ by $I_u$. Project all remaining sets onto
$u^\perp$ and apply the induction hypothesis, since projections of
zonoids are zonoids. By \eqref{eq:remove},
\begin{align}
 \Phi_u(A)=\Phi(P(A\setminus\{i\}))
 &\le\prod_S\Phi(P(S\setminus\{i\}))^{\lambda_S}\notag\\
 &\le\prod_{S\ni i}\Phi_u(S)^{\lambda_S}
             \prod_{S\not\ni i}\Phi(S)^{\lambda_S}.
 \label{eq:fracstep}
\end{align}

Up to translation write $K_i$ as a Minkowski integral of the segments
$I_u$ with respect to a finite positive measure $\nu$ on the unit sphere.
To see this, approximate $K_i$ by zonotopes and centre the segments.
Their generating measures, assigning to each direction the sum of
the lengths of its segments, have total mass equal to the first
intrinsic volume of the zonotope. Pass to a weakly convergent
subsequence, which exists by compactness of the sphere and boundedness
of the masses. The centres of the zonotopes lie in a bounded set
and may also be assumed to converge. The asserted representation
follows by taking limits of support functions, since
$h_{I_u}(v)=|\langle v,u\rangle|/2$. By multilinearity and continuity,
$\Phi(S)=\int\Phi_u(S)\dd\nu(u)$ for every $S\ni i$.

Put $g_S(u)=\Phi_u(S)/\Phi(S)$ for $S\ni i$. Divide
\eqref{eq:fracstep} by $M_0=\prod_S\Phi(S)^{\lambda_S}$ and integrate.
The weighted arithmetic-geometric mean inequality gives
\[
  \frac{\Phi(A)}{M_0}
  \le \int\prod_{S\ni i} g_S(u)^{\lambda_S}\dd\nu(u)
  \le \sum_{S\ni i}\lambda_S\int g_S(u)\dd\nu(u)=1.
\]
At equality there is a set of full $\nu$-measure on which both
inequalities in \eqref{eq:fracstep} are equalities and all the
$g_S$, $S\ni i$, coincide. Their common value has integral one.

Consider first any direction $u$ in this set with positive common
value. All factors in \eqref{eq:fracstep} are then positive. For
every $S$ omitting $i$, projection preserves $\Phi(S)$. Every
label $j$ inequivalent to $i$ occurs in at least one such $S$
because the two total covering weights are equal. Hence $u\perp D_j$
by \eqref{eq:remove}. The projected family attains equality by
\eqref{eq:fracstep}. For any inequivalent $j,l\ne i$, at least
one of $D_j,D_l$ is perpendicular to $u$. Orthogonality of their
projections by induction therefore implies $D_j\perp D_l$. Just
one direction with positive common value suffices for this conclusion
about all the remaining labels.

It remains to consider directions $u$ with common value zero.
For each $S\ni i$ we have $\Phi_u(S)=0$, whereas
$\Phi(S\setminus\{i\})>0$ since $\Phi(S)>0$. Thus
\[
 u\in\bigcap_{S\ni i}\ \sum_{j\in S\setminus\{i\}}D_j .
\]
Indeed, if $u$ lay outside one of these sums, independent segments
from the remaining sets could be augmented by $I_u$, contradicting
the mixed volume positivity criterion. Among the remaining labels
the sums of direction spaces for distinct classes are already
mutually orthogonal. Each space in the intersection is a sum of
entire such class spaces. A label occurring whenever $i$ occurs
has exactly the same membership as $i$ by the covering weights.
Thus the intersection is precisely the sum for the class of $i$
with $i$ removed, with the empty sum interpreted as $\{0\}$.
Here too $u\perp D_j$ whenever $j$ is inequivalent to $i$.

For $v\in D_j$ and such $j$ we have proved
\[
 h_{K_i-K_i}(v)=\int|\langle v,u\rangle|\dd\nu(u)=0 .
\]
This gives $D_i\perp D_j$ and completes the necessity argument.
Conversely, each $S$ is a union of classes. Under the orthogonality
assumption Theorem~\ref{th:groups} factors $\Phi(S)$ into the
coefficients of these classes. Each class occurs with total weight
one, so multiplication gives the same product as for $A$.
\end{proof}

\subsection*{Three pairs and a further class of examples}
Give each of the three pairs of three labels weight $1/2$. The
inequality in Section~1 can give a strictly smaller upper bound
than all nontrivial ordinary partitions. Take three unit segments
in $\R^3$ with pairwise angles $60^\circ$. Their Gram matrix has
eigenvalues $2,1/2,1/2$, so $\Phi(123)=1/\sqrt2$. Each pair has
area $\sqrt3/2$. The best ordinary partition bound is $\sqrt3/2$,
whereas \eqref{eq:frac} gives $(\sqrt3/2)^{3/2}$. The equality
condition for the three pairs with positive factors is pairwise
orthogonality of the three direction spaces.

Suppose all sets except $K_i$ are centrally symmetric, and the
central symmetral $(K_i-K_i)/2$ is a zonoid. We may test the
hypothesis of Theorem~\ref{th:fractional} after this replacement.
Indeed, translate the other sets to have centre zero. Simultaneous
reflection leaves every coefficient unchanged, so replacing $K_i$
by $-K_i$ has no effect. Multilinearity proves the same for its
central symmetral. Its direction space is unchanged, so the equality
criterion applies without modification.

For example, the three-pair inequality applies in $\R^3$ to two
centrally symmetric octahedra and a triangle $T$. For the cyclic
edge vectors $a,b,c$ of the triangle,
\[
                 (T-T)/2=\sum_{v\in\{a,b,c\}}[-v/4,v/4].
\]
Indeed, the sum of the three pairwise absolute differences of the
scalar projections of the vertices is twice the difference between
their largest and smallest projections. This proves equality of
the support functions.

\section{Chords and a prescribed plane}\label{sec:chords}

Theorem~\ref{th:mixedstab} chooses the planes to suit the given
sets. Suppose instead that a $k$-plane $H$ is prescribed and
projection onto $H$ preserves most of the mixed intrinsic volume.
How large can the component of a chord perpendicular to $H$ be?
Ma \cite[Lemma~3]{Ma} considered this question for one body.
For a repeated argument both volume estimates below already
occur in the proof of that lemma. We allow different arguments,
determine the sharp constants and improve the final estimate in
terms of the inscribed radius.

Let $1\le k<n$, $H\in\Gr(n,k)$ and
$\mathcal C=(C_1,\ldots,C_k)$. Assume that
\[
 p=V_k(P_H\mathcal C)>0,\qquad
 \eta=1-p/V_k(\mathcal C),\qquad \rho=\sqrt{(1-\eta)^{-2}-1}.
\]
Thus $p\rho=\sqrt{V_k(\mathcal C)^2-p^2}$. Fix an index $j$ and
write $\mathcal D=\mathcal C^{(j)}$.

\begin{theorem}\label{th:chords}
Let $v+w\in C_j-C_j$, where $v\in H$ and $w\in H^\perp$. Choose
a unit vector $e\in H$ parallel to $v$ when $v\ne0$, arbitrary
otherwise, and put $F=H\cap e^\perp$. Then
\begin{align}
 \|w\|V_{k-1}(P_F\mathcal D)&\le k p\rho,\label{eq:dirchord}\\
 \|w\|V_{k-1}(P_H\mathcal D)&\le k p\rho
                         \qquad\text{if }v=0.\label{eq:perpchord}
\end{align}
Both constants are best possible for every $k$.
\end{theorem}

The factor $V_{k-1}(P_F\mathcal D)$ in \eqref{eq:dirchord} can
vanish. The factor in \eqref{eq:perpchord} is positive by the
assumption on $p$. For $k=1$ the convention for the empty list
applies.

\begin{proof}
Suppose $w\ne0$, put $u=w/\|w\|$, $W=H+\R u$ and $J=F+\R u$.
Denote by $V_W$ mixed volume in $W$ and by $\sigma$ half the
mixed area measure in $W$ of the $k$ sets of $P_W\mathcal C$.
Thus for a compact convex set $L\subset W$,
\[
 \int h_L(x)\dd\sigma(x)=\frac{k+1}{2}V_W(P_W\mathcal C,L),
\]
where the integral is over the unit sphere of $W$. Taking the unit
ball of $W$ for $L$ gives the mass $V_k(P_W\mathcal C)\le V_k(\mathcal C)$.
Taking $[-u,u]$ and $[-e,e]$ and using the segment identity
\eqref{eq:remove} gives
\[
 \int|\langle x,u\rangle|\dd\sigma(x)=p,\qquad
 \int|\langle x,e\rangle|\dd\sigma(x)=V_k(P_J\mathcal C).
\]
The Euclidean norm of this pair of integrands is at most one.
The triangle inequality for the integral therefore gives
$p^2+V_k(P_J\mathcal C)^2\le V_k(\mathcal C)^2$. On the other hand
$P_J C_j$ contains a translate of $[0,w]$. By monotonicity and
the segment identity,
\[
 \frac{\|w\|}{k}V_{k-1}(P_F\mathcal D)
 \le V_k(P_J\mathcal C)\le p\rho .
\]

When $v=0$, replace the second integrand by $\|P_H x\|$. The
norm of the pair is now one, so the second integral is again at
most $p\rho$. Since $C_j$ itself contains a translate of $[0,w]$,
we obtain, with $B_H$ the unit ball in $H$,
\begin{align*}
 p\rho&\ge\int\|P_H x\|\dd\sigma(x)
       =\frac{k+1}{2} V_W(P_W\mathcal C,B_H)\\
 &\ge\frac{\|w\|}{2}V_k(P_H\mathcal D,B_H)
       =\frac{\|w\|}{k}V_{k-1}(P_H\mathcal D).
\end{align*}
The last equality is the intrinsic volume normalization in $H$.

For sharpness take as $\mathcal D$ unit segments in the directions
of an orthonormal basis of $F$. For $C_j=[0,e+tu]$, $t>0$, we have
$p=1/k!$, $\rho=t$, and equality in \eqref{eq:dirchord}.
For $C_j=\conv\{\pm e,\pm tu\}$ we have $p=2/k!$, $\rho=t$, and
the chord with difference $2tu$ gives equality in \eqref{eq:perpchord}.
Indeed, repeated use of \eqref{eq:remove} reduces $k!\,V_k(\mathcal C)$
to the first intrinsic volume of $C_j$ in the $(e,u)$-plane. For
the rhombus this is half its perimeter, $2\sqrt{1+t^2}$. In both
examples $(k-1)!\,V_{k-1}(\mathcal D)=1$.
\end{proof}

\subsection*{One repeated set}
For $\mathcal C=K[k]$, let $\ell_e$ be the length of a longest
chord of $P_HK$ parallel to $e$. Fubini's theorem gives
$p\le\ell_e V_{k-1}(P_FK)$. Thus \eqref{eq:dirchord} gives Ma's
bound $\|w\|\le k\rho\ell_e$. For
$h=\max\{\|w\|:w\in(K-K)\cap H^\perp\}$, \eqref{eq:perpchord}
and Lemma~\ref{le:lift} give
\begin{equation}\label{eq:vertical}
 h\le\frac{k p\rho}{V_{k-1}(P_HK)}
   =\frac{2k |P_HK|_k}{S(P_HK)}\rho\le 2k\,r_k(K)\rho .
\end{equation}
The estimate $h V_{k-1}(P_HK)\le k p\rho$ also follows from
Ma's double cone construction. The gain from $2k^2$ to $2k$
comes in passing to $r_k(K)$ by Lemma~\ref{le:lift}.
The bound in \cite[Lemma~3]{Ma} is understood with a non-strict
inequality, as is necessary already for $\rho=0$. For $k=1$
the rhombus above with $0<t\le1$ has $r_1(K)=1$ and $h=2t$,
so equality occurs also in the last bound.

The order $k$ in \eqref{eq:vertical} is necessary. For the
zonotopes in \eqref{eq:limits} take $k=n-1$, $H=e_n^\perp$ and
denote the small parameter by $t$. The segment formula shows that
$\eta$ is the deficit $\delta_t$ in that construction. Thus
$\rho^2=(2\eta-\eta^2)/(1-\eta)^2$ gives
$\limsup_{t\downarrow0}\rho/t\le\sqrt{252}/n$.
An inscribed $n$-ball gives $h\ge2r_n(K_t)$. By \eqref{eq:limits},
$\liminf_{t\downarrow0} r_n(K_t)/t\ge1$ and
$\limsup_{t\downarrow0} r_k(K_t)\le2$. Consequently
\[
             \liminf_{t\downarrow0}\frac{h}{r_k(K_t)\rho}
                        \ge \frac{n}{\sqrt{252}} .
\]

\end{document}